\documentclass[11pt,a4paper]{article}
\usepackage[reqno]{amsmath}
\usepackage{amssymb,amsthm,amsfonts,mathrsfs,bm,upref,amscd}
\usepackage[usenames,dvipsnames]{color}
\usepackage[colorlinks=true,linkcolor=blue,citecolor=blue,urlcolor=blue]{hyperref}

\theoremstyle{plain}
\newtheorem{Thm}{Theorem}[section]
\newtheorem{Lem}[Thm]{Lemma}
\newtheorem{Prop}[Thm]{Proposition}

\theoremstyle{definition}
\newtheorem{Def}{Definition}[section]
\theoremstyle{remark}

\numberwithin{equation}{section}
\newcommand{\R}{\mathbb R}

\newcommand{\pr}{\par\medskip\noindent}
\definecolor{ink}{rgb}{.04,.17,.27}
\definecolor{outer}{rgb}{.68,.19,.09}
\newcommand{\JLLpath}[1]{%
  \ifdefined\pdfextension
    \pdfextension literal{q 1 J 1 j #1 Q}%
  \else\ifdefined\pdfliteral
    \pdfliteral{q 1 J 1 j #1 Q}%
  \else
  \fi\fi}
\begin{document}

\title{\bfseries Nonradial bound states to \\$-\Delta u=g(u)$ in $\R^N$, $N\geq2$}
\author{Yongtao Jing\thanks{School of Mathematics and Statistics,
Beijing Technology and Business University, Beijing, China.
Email: {jing@btbu.edu.cn}}%
\ ,\quad Haidong Liu\thanks{Institute of Mathematics, Jiaxing University,
Zhejiang, China. Email: {liuhaidong@zjxu.edu.cn}}%
\ ,\quad Zhaoli Liu\thanks{School of Mathematical Sciences,
Capital Normal University, Beijing, China.
Email: {zliu@cnu.edu.cn}}}
\date{}
\maketitle
\thispagestyle{empty}

\begin{abstract}
We consider the nonlinear scalar field equation
$$
 -\Delta u=g(u)\ \ \text{in }\R^N,\quad N\ge2.
$$
In 1983, Berestycki and Lions posed two open problems for
$N\ge3$ in Section~10.8 of their celebrated papers [Arch. Rational Mech. Anal., 82 (1983), 313--345, 347--375].
The first was whether this equation
admits infinitely many bound states when $g$ is continuous
but not odd and satisfies the following positive mass assumptions.
\begin{itemize}
\item[$(g_1)$] $\displaystyle
 -\infty<\varliminf_{s\to0}\frac{g(s)}s
 \le\varlimsup_{s\to0}\frac{g(s)}s<0$.
\item[$(g_2)$] $\displaystyle
 \varlimsup_{|s|\to\infty}\frac{sg(s)}{|s|^{2^*}}\le0$,
 where $2^*=2N/(N-2)$.
\item[$(g_3)$] There exist $\zeta_-<0<\zeta_+$ such that
 $\displaystyle\int_0^{\zeta_\pm}g(s)\,ds>0$.
\end{itemize}
The second was whether nonradial bound states exist and how
many there are up to rotations.
We resolve both problems simultaneously. Under $(g_1)$--$(g_3)$,
we construct infinitely many geometrically distinct nonradial
sign-changing bound states whose actions tend to infinity.
The same conclusion holds in dimension two if we replace
$(g_2)$ by
$$
 \varlimsup_{|s|\to\infty}\frac{sg(s)}{|s|e^{\alpha s^2}}\le0
 \qquad\text{for every }\alpha>0.
$$
Neither oddness nor differentiability of $g$ is required.
Without assuming uniqueness or nondegeneracy of the ground
states, we develop a new variational method for constructing
multipeak solutions with dihedral symmetry.
A key idea in our approach is to determine the relative
positions of the peaks solely by balancing their exponentially
small interactions.


\end{abstract}

\newpage
\tableofcontents

\section{Introduction and the main result}\label{sec:1}

Consider the nonlinear scalar field equation
\begin{equation}\label{eq:1.1}
 -\Delta u=g(u)\ \ \text{in }\R^N,\quad u\in H^1(\R^N),\quad N\ge2.
\end{equation}
Set $2^*=2N/(N-2)$ for $N\ge3$ and $2^*=\infty$ for $N=2$.
We assume that $g:\R\to\R$ is continuous and satisfies the
following conditions.
\begin{itemize}
\item[$(g_1)$]
$\displaystyle -\infty<\varliminf_{s\to0}\frac{g(s)}s
 \le\varlimsup_{s\to0}\frac{g(s)}s<0$.
\item[$(g_2)$]
$
 \begin{cases}
 \displaystyle
 \varlimsup_{|s|\to\infty}\frac{sg(s)}{|s|^{2^*}}\le0,
 & N\ge3,\\[12pt]
 \displaystyle
 \varlimsup_{|s|\to\infty}\frac{sg(s)}{|s|e^{\alpha s^2}}\le0
 \quad\text{for every }\alpha>0,
 & N=2.
 \end{cases}
$
\item[$(g_3)$]
There exist $\zeta_-<0<\zeta_+$ such that $G(\zeta_\pm)>0$,
where $G(s):=\int_0^s g(t)\,dt$.
\end{itemize}
For $N\ge3$, these are the positive mass assumptions of
Berestycki and Lions \cite{BL1,BL2}.
In dimension two, we follow Berestycki, Gallou\"et and
Kavian \cite{BGK} and Hirata, Ikoma and Tanaka \cite{HIT}.

We call $u\in H^1(\R^N)$ a solution of \eqref{eq:1.1} if
$g(u)\in L^1_{\rm loc}(\R^N)$ and
$$
 \int_{\R^N}\nabla u\cdot\nabla\varphi\,dx
 =\int_{\R^N}g(u)\varphi\,dx,\ \
 \forall\varphi\in C_c^\infty(\R^N).
$$
Whenever $G(u)\in L^1(\R^N)$, we define its action by
\begin{equation}\label{eq:1.2}
 J(u):=\frac12\int_{\R^N}|\nabla u|^2\,dx-\int_{\R^N}G(u)\,dx.
\end{equation}
A \emph{ground state} is a nontrivial solution of least action.
We call a solution of higher action a \emph{bound state}.

A basic question in the study of \eqref{eq:1.1} is how many
solutions one can obtain under the above general assumptions.
For $N\ge3$, Berestycki and Lions \cite{BL1,BL2} proved the existence
of a ground state and, when $g$ is odd, of infinitely many
radial bound states whose actions tend to infinity.
Their proof of this multiplicity result exploits two symmetries.
Radial symmetry ensures the compactness of the embedding
$$
 H^1_{\rm rad}(\R^N)\hookrightarrow L^p(\R^N)
 \quad(2<p<2^*),
$$
as shown by Strauss \cite{Strauss} and Lions \cite{Lions}.
The oddness of $g$ makes the action even and allows the use
of symmetric minimax arguments.
For related variational approaches to the existence of ground
states and the multiplicity of radial solutions, we refer to
Jeanjean and Tanaka \cite{JT}, Hirata, Ikoma and Tanaka
\cite{HIT}, and Jeanjean and Lu \cite{JL}.
In particular, for odd $g$, Hirata, Ikoma and Tanaka
\cite[Theorem~1.3]{HIT} also obtained infinitely many radial
solutions in the plane.

Berestycki and Lions \cite[p.~348]{BL2} noted that oddness
arises naturally in many physical models and asked to what
extent it is needed for multiplicity. In
\cite[Section~10.8, p.~372]{BL2}, they posed the following
two open problems for $N\ge3$.

\pr\textbf{Open Problem 1.}
\emph{Does \eqref{eq:1.1} admit infinitely many solutions
when $g$ satisfies $(g_1)$--$(g_3)$ but is not odd?}

\pr\textbf{Open Problem 2.}
\emph{Does \eqref{eq:1.1} admit nonradial solutions? If so, how
many such solutions are there up to rotations?}

\medskip
Much of the earlier work on Open~Problem~1 concerned radial
solutions. Jones and K\"upper \cite{JK}, Grillakis \cite{G},
and McLeod, Troy and Weissler \cite{MTW} studied the existence
of nodal solutions by methods for ordinary differential equations.
Under a convexity assumption, Bartsch and Willem \cite{BW1}
used the Nehari manifold technique to construct radial solutions
with any prescribed number of sign changes.
Conti, Merizzi and Terracini \cite{CMT} obtained a similar
result without the convexity assumption, under hypotheses
including an Ambrosetti--Rabinowitz type condition.
Their approach exploits the fact that the number of sign
changes is nonincreasing along the radial heat flow.
For further results on prescribed numbers of sign changes,
see \cite{CGY}.

In dimensions $N\ge3$, Jing and Liu
\cite[Theorem~1.3]{JingLiu} obtained a sign-changing solution
under precisely $(g_1)$--$(g_3)$ by the method of invariant
sets of descending flow.
In a recent manuscript \cite[Theorems~1.1 and~1.2]{Zero},
they resolved Open~Problem~1 by constructing, for each
integer $j\ge1$, two radial solutions with exactly $j$ sign
changes. In fact, their results
also allow more general behavior of $g$ near zero.

In the aforementioned works, multiplicity is achieved primarily
by prescribing the number of sign changes of radial solutions.
A natural question is whether
one can also obtain infinitely many \emph{nonradial} solutions
under $(g_1)$--$(g_3)$.
This brings us to Open~Problem~2.

For odd $g$, Bartsch and Willem \cite{BW2} obtained infinitely
many nonradial solutions for $N=4$ and $N\ge6$ under additional
growth assumptions. Their idea was to work in a subspace of
$H^1(\R^N)$ containing no nonzero radial functions.
For $N=4$, one considers $O(2)\times O(2)$-invariant functions
satisfying
$$
 u(x',x'')=-u(x'',x'),\ \ x',x''\in\R^2.
$$
For $N\ge6$, the same construction applies by writing
$$
 \R^N=\R^2\times\R^2\times\R^{N-4}
$$
and seeking $O(2)\times O(2)\times O(N-4)$-invariant functions
satisfying
$$
 u(x',x'',z)=-u(x'',x',z),\ \ x',x''\in\R^2,\ z\in\R^{N-4}.
$$
In both cases, the resulting subspace embeds
compactly into $L^p(\R^N)$ for $2<p<2^*$.

Assuming only that $g$ is odd and satisfies $(g_1)$--$(g_3)$,
Mederski \cite[Theorems~1.2 and~1.3]{Med} obtained a nonradial
solution for every $N\ge4$ and infinitely many for $N=4$ and
$N\ge6$. In the latter dimensions, Jeanjean and Lu
\cite[Theorem~1.4]{JL} used the same symmetries to construct
a sequence of nonradial solutions whose actions tend to infinity.
See also \cite{LU,sharp} for related results.

The above construction does not extend directly to $N=5$.
Indeed, $O(1)$-invariance amounts to evenness in $x_5$,
and the corresponding embedding is no longer compact.
Ji and Luo \cite[Theorem~1.1]{JiLuo} recently overcame
this difficulty and obtained infinitely many nonradial
solutions in $\R^5$ under the same assumptions on $g$.
They identified $\R^5$ with the space of real symmetric
traceless $3\times3$ matrices and applied Ikoma's symmetric
mountain pass theorem \cite{Ikoma} to the action functional
restricted to the subspace of odd functions invariant
under conjugation by $SO(3)$.

In dimension three, however, the existence of even one
nonradial solution remained open under $(g_1)$--$(g_3)$,
even when $g$ is odd (see \cite[Section~1]{Med}).
To the best of our knowledge, the analogous problem in
dimension two also remained open.

Under additional assumptions on $g$, Musso, Pacard and Wei
\cite[Theorem~1.1]{MPW} constructed infinitely many nonradial
sign-changing solutions with \mbox{$D_k\times O(N-2)$} symmetry
for each $N\ge2$ and each fixed $k\ge7$. Here $D_k$ is the
dihedral group of order $2k$.
For the pure power problem, see also Ao, Musso and Wei
\cite{AMW} on nondegeneracy and Ao, Musso, Pacard and Wei
\cite{AMPW} on solutions without symmetry in the plane.

Musso, Pacard and Wei \cite{MPW} do not require $g$ to be odd. They assume
that $g\in C^{1,\mu}$ for some $\mu\in(0,1)$, that $g'(0)<0$
and that each of the equations
$$
 -\Delta u=\pm g(\pm u)\quad\text{in }\R^N
$$
admits a unique positive radial solution that decays
exponentially at infinity. Both solutions are assumed to be
nondegenerate up to translations.
We note that the uniqueness assumption can fail even for the classical
double-power nonlinearity
$$
 g(s)=-s+|s|^{p-1}s+\lambda|s|^{q-1}s,\qquad
 1<q<p<5,\quad \lambda>0.
$$
Indeed, in dimension three, D\'avila, del Pino and Guerra
\cite[Theorem~1.1]{DPG2013} proved that if $1<q<3$ and
$\lambda$ is fixed sufficiently large, then \eqref{eq:1.1}
admits at least three positive radial solutions for all
$p<5$ sufficiently close to $5$.
Therefore the result of Musso, Pacard and Wei
\cite[Theorem~1.1]{MPW} does not apply in this parameter range.

We address both problems simultaneously and extend the
multiplicity result to the plane.
We call a solution
\emph{nonradial} if it is not radially symmetric about any point
of $\R^N$.
Let $\operatorname{Isom}(\R^N)$ denote the group of Euclidean
isometries of $\R^N$, namely,
$$
 \operatorname{Isom}(\R^N)
 =\{x\mapsto Ax+b:A\in O(N),\ b\in\R^N\}.
$$
We call two solutions $u_1$ and $u_2$
\emph{geometrically distinct} if $u_1\ne u_2\circ T$ for every
$T\in\operatorname{Isom}(\R^N)$.

For each integer $k\ge3$, let $D_k\subset O(2)$ be the
dihedral group of order $2k$ generated by the rotation
through $2\pi/k$ about the origin and the reflection
across the $x_1$-axis.
The group $D_k\times O(N-2)$ acts on
$\R^N=\R^2\times\R^{N-2}$ by
$$
 (R,S)(x',x'')=(Rx',Sx'')
 \quad\text{for }(R,S)\in D_k\times O(N-2).
$$
When $N=2$, we interpret $D_k\times O(N-2)$ as $D_k$
acting on $\R^2$ and omit the trailing zeros in vectors.
Throughout the paper, we write
$$
 A(u):=\int_{\R^N}|\nabla u|^2\,dx,\qquad
 u^\pm:=\max\{\pm u,0\}.
$$

\par\medskip\noindent\begin{minipage}{\textwidth}
\begin{Thm}\label{thm:1.1}
Let $N\ge2$ and let $g\in C(\R)$ satisfy $(g_1)$--$(g_3)$.
Then \eqref{eq:1.1} admits a sequence of geometrically distinct
nonradial sign-changing bound states $u_j$ with the following
properties.
\begin{itemize}
\item[{\rm (i)}] There exist integers $k_j\ge3$ with $k_j\to\infty$
such that
$$
 \{T\in\operatorname{Isom}(\R^N):u_j\circ T=u_j\}
 =D_{k_j}\times O(N-2),\ \ j\ge1.
$$
\item[{\rm (ii)}] Both $u_j$ and $|\nabla u_j|$ decay exponentially as
$|x|\to\infty$. Moreover, $G(u_j)\in L^1(\R^N)$ and
$$
 0<J(u_j)<J(u_{j+1}),\qquad \lim_{j\to\infty}J(u_j)=+\infty .
$$
\item[{\rm (iii)}] As $j\to\infty$, we have
$$
 \min\{A(u_j^+),A(u_j^-)\}\to\infty,\quad
 \frac{\min\{A(u_j^+),A(u_j^-)\}}
      {\max\{A(u_j^+),A(u_j^-)\}}\to0.
$$
\end{itemize}
\end{Thm}
\end{minipage}\par\medskip

Theorem~\ref{thm:1.1} answers
Open~Problem~1 in the affirmative even within the class of nonradial solutions.
It also resolves Open~Problem~2 by establishing the existence
of infinitely many geometrically distinct nonradial solutions
in every dimension $N\ge2$, without requiring $g$ to be odd.

Note that the nonradial solutions constructed in \cite{BW2,JL,JiLuo,Med}
satisfy $u\circ T=-u$ for some $T\in O(N)$.
Even when $g$ is odd, our solutions satisfy
$$
 u_j\circ T\ne -u_j\qquad\text{for every }T\in\operatorname{Isom}(\R^N)
$$
for all sufficiently large $j$. Indeed, equality would imply
$A(u_j^+)=A(u_j^-)$, contrary to Theorem~\ref{thm:1.1}(iii).

As pointed out by Berestycki and Lions
\cite[Section~2.2]{BL1}, their assumptions are almost optimal
for the existence of nontrivial $H^1(\R^N)$ solutions when $N\ge3$.
In particular, we emphasize the importance of
condition $(g_3)$ for the existence of nonradial solutions.
Indeed, if $G(s)>0$ only for $s>0$,
all nontrivial solutions may be radially symmetric.
For instance, consider
$$
 g(s)=-s+(s^+)^p,\qquad 1<p<2^*-1.
$$
Testing \eqref{eq:1.1} with $-u^-$ yields
$$
 \int_{\R^N}\big(|\nabla u^-|^2+|u^-|^2\big)\,dx=0.
$$
Every nontrivial solution is therefore positive by the
strong maximum principle \cite{PS} and radially symmetric
about some point by Gidas, Ni and Nirenberg \cite{GNN}.

\subsection*{Outline of the proof}

Motivated by the polygonal configuration of Musso, Pacard and
Wei \cite{MPW}, we seek sign-changing solutions with an
increasing number of peaks. In their Lyapunov--Schmidt
reduction, Musso, Pacard and Wei first fix the centers and
approximate the solution by a sum of translates of positive
and negative radial solutions. They use nondegeneracy to solve
a projected equation for a small correction to this sum
\cite[Propositions~3.2 and~4.1]{MPW}. They then determine
the centers by balancing the interactions between the peaks.

Under $(g_1)$--$(g_3)$, we can assume neither uniqueness nor
nondegeneracy of the ground states. In fact, $g$ need not
even be differentiable.

In the semiclassical setting, Byeon and Tanaka \cite{BT2014}
overcame the difficulty posed by possible degeneracy of the
ground states of the limiting equation. They developed a local
variational method to construct standing waves with multiple
peaks clustering near a local maximum of the external potential.

In \eqref{eq:1.1}, however, there is no external potential to
localize the peaks. We must therefore determine their relative
positions solely by balancing their exponentially small
interactions. The difficulty is that compactness alone provides
no rate of convergence near the centers. The error in
approximating a solution by a sum of translates of ground
states may thus be much larger than the interactions themselves.

To address this difficulty, we develop a new variational gluing
method in which we vary $u$ and the centers simultaneously.
A distinctive feature of our method is the role of the
projected equation.

For fixed centers, we can decrease the action $J$ by varying
$u$ alone unless $u$ satisfies the projected equation
\eqref{eq:3.24}. In that case, we use this equation to
estimate the interactions and determine how to move the
centers to decrease $J$. We thus avoid solving a projected
equation for each configuration and work directly with the
continuous nonlinearity $g$.

In Section~\ref{sec:2} we study the least action solutions of
the two auxiliary equations in \eqref{eq:2.1}. To control each
peak, we need a variation along which the action has a strict
local maximum at every ground state. In dimension two, the
Pohozaev identity implies that the action is constant under
dilations of a ground state. Moreover, minimizing the Dirichlet
integral under the Pohozaev constraint leaves the scale
undetermined.

To overcome both difficulties, we deform the space near
each center by the flow of a compactly supported radial
vector field. We choose the same field for both equations
so that the second derivative of the action is uniformly
negative at every centered ground state. The first derivative
then provides a local constraint that also fixes the scale
in dimension two. Together with compactness, this allows us
to keep each peak close to the set of ground states of the
corresponding sign in every dimension $N\ge2$.

A further difficulty arises from the generality of $(g_1)$.
Although the ground states of the two auxiliary equations
decay exponentially at infinity, their decay rates may differ.
Moreover, $g(s)/s$ need not have a limit at zero, so we
cannot rely on a precise asymptotic formula for their decay.

To compare a positive function $v$ with a decreasing radial
solution $w$, we write $v=w(s)$ and work with
$$
 h(s)=s^{1-N}e^{-as}
$$
for a small constant $a>0$. The equation for $h(s)$ involves
no derivative of $g$. We first use this observation to compare
two radial solutions of \eqref{eq:2.11} (Lemma~\ref{lem:2.3}).
This allows us to use a single ground state for all peaks of
the same sign.

In Section~\ref{sec:3} we consider a regular polygon with
$k$ sides centered at the origin, where $k$ tends to infinity
along a suitable sequence. Replacing $g(s)$ by $-g(-s)$ if
necessary, we arrange positive peaks along each of the $k$
rays joining the origin to the vertices of the polygon and
place a single negative peak near the midpoint of each side.

To match neighboring peaks even when they decay at different
rates, we choose the distances between their centers so that,
to leading order, the level surfaces of the two comparison
functions at the common height $e^{-T}$ are externally tangent.

In Section~\ref{sec:4}, we adapt the balancing argument of
Musso, Pacard and Wei \cite[Appendix]{MPW} to solutions of
\eqref{eq:3.24}. For neighboring centers $P$ and $Q$, we
study the rescaled solution near the surface on which the
two comparison functions agree. To compute
the interaction $F_{PQ}$, we integrate over an $(N-1)$-dimensional disk in the hyperplane
tangent to this surface at its intersection with $PQ$
(see Figure~\ref{fig:2}).

Near each center $P$ we choose a ground state $w_P$ that
approximates the peak. Starting near the point of tangency,
we compare $\sigma_Pu(x)$ with $w_P(|x-P|)$ as we move toward
$P$, where $\sigma_P$ is the sign of the peak.
The same transformation $h$ and Harnack's
inequality yield a relative error estimate
(Lemma~\ref{lem:4.5}). This estimate determines the behavior
of the rescaled limit in both directions along $PQ$, even
though we have no rate of convergence near the centers
(Lemma~\ref{lem:4.6}).

The rescaled nonlinearities need not converge pointwise.
We use their primitives to identify the limiting equation.
For peaks of the same sign, a two-point comparison yields
a strict gradient bound. For peaks of opposite signs, we
show that the limit is one-dimensional and strictly monotone
(Lemma~\ref{lem:4.7}). In the balancing formula of
Lemma~\ref{lem:4.8}, the component of $F_{PQ}$ along $PQ$
is therefore positive in the first case and negative in
the second.

To locate the negative peak near the midpoint of a side,
we also need to control the component of the interaction
perpendicular to $PQ$. A local Bernstein estimate
(Lemma~\ref{lem:4.9}) bounds the derivatives of $u$ in
these directions in terms of its derivative along $PQ$.
Integrating over the disk, we obtain
$$
 \bigl|F_{PQ}-(F_{PQ}\cdot e)e\bigr|
 \le CT^{-1/2}|F_{PQ}\cdot e|,
 \qquad e=\frac{Q-P}{|Q-P|}
$$
uniformly in the number of peaks (Lemma~\ref{lem:4.10}).

In Section~\ref{sec:5}, we use these estimates to determine
how to move the centers to decrease the action. If there
were no critical point, we could construct a flow along
which the action decreases at a uniform rate as long as the
parameters remain in the prescribed box. By homotopy invariance
of the Brouwer degree, some trajectories would remain in the
box for arbitrarily long times, contradicting the lower bound
for the action. The location and number of peaks of each
sign then determine the full symmetry group and account for
the difference in size between the Dirichlet integrals of
the positive and negative parts.

We expect that the variational gluing method developed here
will also be useful in the study of other nonlinear elliptic
problems. In particular, it is natural
to ask whether this method can be adapted to construct
sign-changing solutions of \eqref{eq:1.1} with no nontrivial
Euclidean symmetries under $(g_1)$--$(g_3)$.
Another interesting problem is to establish the existence
of infinitely many positive solutions of nonlinear
Schr\"odinger equations with asymptotically constant potentials without assuming symmetry
of the potential or nondegeneracy of the ground states of
the limiting equation.

\section{Least action solutions and local deformations}\label{sec:2}

Consider the two auxiliary equations
\begin{equation}\label{eq:2.1}
 -\Delta u=g(u)\quad\text{and}\quad
 -\Delta u=-g(-u)\quad\text{in }\R^N.
\end{equation}
For each equation we extend the nonlinearity from $(0,\infty)$
to an odd function on $\R$. We use positive least action
solutions of the resulting equations to construct the positive
and negative peaks, respectively.

Throughout the remainder of the paper, unless otherwise
stated, all integrals are taken over $\R^N$, and $c,C>0$
denote constants that may vary from line to line.

\subsection{Compactness up to translations}\label{subsec:2.1}

Following \cite{BL1} and \cite[Section~2.1]{HIT}, we first
reduce the proof of Theorem~\ref{thm:1.1} to the case where
\begin{equation}\label{eq:2.2}
 \begin{cases}
 \displaystyle\lim_{|s|\to\infty}\frac{|g(s)|}{|s|^{2^*-1}}=0
      &\text{if }N\ge3,\\[8pt]
 \displaystyle\lim_{|s|\to\infty}|g(s)|e^{-\alpha s^2}=0
      \quad\text{for every }\alpha>0&\text{if }N=2.
 \end{cases}
\end{equation}
By $(g_3)$ and the mean value theorem, we may choose
$\zeta_-<0<\zeta_+$ such that
$$
 G(\zeta_\pm)>0,\qquad \pm g(\zeta_\pm)>0.
$$
Set
$$
 b_\pm:=\inf\{s>|\zeta_\pm|:g(\pm s)=0\},
 \qquad \inf\emptyset=\infty,
$$
and define
$$
 \widetilde g(s):=
 \begin{cases}
 g(s),&-b_-\le s\le b_+,\\[3pt]
 0,&\text{otherwise}.
 \end{cases}
$$
If $b_\pm=\infty$, then $\pm g(\pm s)>0$ for $s\ge|\zeta_\pm|$.
Thus $(g_2)$ implies that $\widetilde g$ satisfies \eqref{eq:2.2}.
Clearly, $\widetilde g$ also satisfies $(g_1)$ and $(g_3)$.

Let $u\in H^1(\R^N)$ solve $-\Delta u=\widetilde g(u)$ in $\R^N$.
Whenever $b_\pm<\infty$, testing this equation with
$\pm(\pm u-b_\pm)^+$ yields
$$
 A\bigl((\pm u-b_\pm)^+\bigr)
 =\int \pm\widetilde g(u)(\pm u-b_\pm)^+=0.
$$
Consequently, $-b_-\le u\le b_+$ a.e. in $\R^N$.
Thus $u$ solves \eqref{eq:1.1} with the same action.

Hence there is no loss of generality in replacing $(g_2)$
by \eqref{eq:2.2}. In what follows, we continue to write
$g$ for the modified nonlinearity.

By $(g_1)$, there exist $0<l<M$ and $\delta_0>0$ such that
\begin{equation}\label{eq:2.3}
 l\le-\frac{g(s)}s\le M\qquad(0<|s|\le\delta_0).
\end{equation}
For the two equations in \eqref{eq:2.1}, let
$$
 g_+(s):=
 \begin{cases}
  g(s),&s\ge0,\\
  -g(-s),&s<0,
 \end{cases}
 \qquad
 g_-(s):=
 \begin{cases}
  -g(-s),&s\ge0,\\
  g(s),&s<0.
 \end{cases}
$$
For $u\ge0$, the equations in \eqref{eq:2.1} take the form
\begin{equation}\label{eq:2.4}
 -\Delta u=g_\pm(u)\quad\text{in }\R^N.
\end{equation}
As in \eqref{eq:1.2}, the associated action functionals are
\begin{equation}\label{eq:2.5}
 J_\pm(u):=\frac12 A(u)-\int G_\pm(u),\ \ u\in H^1(\R^N),
\end{equation}
where $G_\pm(s):=\int_0^s g_\pm(t)\,dt$.

By \eqref{eq:2.2} and \eqref{eq:2.3}, for every $\alpha>0$,
\begin{equation}\label{eq:2.6}
 \begin{aligned}
 G_\pm(s)&\le -cs^2+
 \begin{cases}
 C|s|^{2^*}&(N\ge3),\\
 C_\alpha |s|^4 e^{\alpha s^2}&(N=2),
 \end{cases}\\[4pt]
 |g_\pm(s)|&\le C|s|+
 \begin{cases}
 C|s|^{2^*-1}&(N\ge3),\\
 C_\alpha |s|^3 e^{\alpha s^2}&(N=2).
 \end{cases}
 \end{aligned}
\end{equation}
The same estimates hold for $G$ and $g$.
Integrating the estimates for $|g_\pm|$ and $|g|$, we obtain
$$
 |G_\pm(s)|+|G(s)|\le Cs^2+
 \begin{cases}
 C|s|^{2^*},&N\ge3,\\[4pt]
 C_\alpha |s|^4e^{\alpha s^2},&N=2.
 \end{cases}
$$
For $N=2$, the Trudinger--Moser inequality of Adachi and Tanaka
\cite{AT} reads
$$
 \int_{\R^2}(e^{\beta u^2}-1)\,dx\le C_\beta\|u\|_2^2
 \qquad(A(u)\le1,\ 0<\beta<4\pi).
$$
In particular, for $K>0$ and $0<\alpha K<4\pi$,
\begin{equation}\label{eq:2.7}
 \int_{\R^2}|u|^4e^{\alpha u^2}
 \le C_{\alpha,K} A(u)\|u\|_2^2
 \qquad(A(u)\le K).
\end{equation}
Indeed, for $u\ne0$ apply the preceding inequality to
$u/\sqrt{A(u)}$ with $\alpha K<\beta<4\pi$, using
$s^4e^{\alpha Ks^2}\le C(e^{\beta s^2}-1)$.
Taking $\alpha$ sufficiently small in \eqref{eq:2.6}, we see
in the same way that $g_\pm(u)$ and $g(u)$ are bounded in
$L^p(\R^2)$ on bounded subsets of $H^1(\R^2)$ for each
$2\le p<\infty$.

It follows from \eqref{eq:2.6}--\eqref{eq:2.7} that
$J$ and $J_\pm$ are of class $C^1$ on $H^1(\R^N)$
for every $N\ge2$.
We use the Pohozaev functionals
$$
 \mathcal P_\pm(u):=\frac{N-2}{2}A(u)-N\int G_\pm(u),\qquad
 \mathcal P(u):=\frac{N-2}{2}A(u)-N\int G(u).
$$
Set
\begin{equation}\label{eq:2.8}
 a_\pm:=\inf\bigl\{A(u):u\in H^1(\R^N)\setminus\{0\},
                    \ \mathcal P_\pm(u)\le0\bigr\}.
\end{equation}
By $(g_3)$ and the argument in \cite[pp.~324--325]{BL1},
the admissible set in \eqref{eq:2.8} is nonempty.
Combining \eqref{eq:2.6} with the Sobolev
inequality for $N\ge3$ and with \eqref{eq:2.7} for $N=2$,
we find $\delta>0$ such that
$$
 \mathcal P_\pm(u)\ge \frac{N-2}{4}A(u)+c\|u\|_2^2
 \qquad(A(u)\le\delta).
$$
Thus $a_\pm>0$. If $\mathcal P_\pm(u)<0$, then by continuity
there exists $t\in(0,1)$ such that
$$
 \mathcal P_\pm(tu)=0,\qquad A(tu)=t^2A(u)<A(u).
$$
Hence
$$
 a_\pm=\inf\bigl\{A(u):u\in H^1(\R^N)\setminus\{0\},
                   \ \mathcal P_\pm(u)=0\bigr\}.
$$
In dimension two, $A(u(\cdot/t))=A(u)$ and
$\mathcal P_\pm(u(\cdot/t))=t^2\mathcal P_\pm(u)$.
We shall therefore fix the $L^2$ norm when choosing a
minimizing sequence in this case.

Let $\mathcal K_\pm$ denote the set of positive radial least
action solutions of \eqref{eq:2.4}.
The following lemma relates the minimizers in \eqref{eq:2.8}
to these solutions and establishes the compactness needed
near each peak.

\begin{Lem}\label{lem:2.1}
Suppose that
$$
 u_j\rightharpoonup u\ne0\quad\text{in }H^1(\R^N),\qquad
 A(u_j)\to a_\pm,\qquad \mathcal P_\pm(u_j)\to0.
$$
Then $u_j\to u$ in $H^1(\R^N)$ and $u$ is a minimizer
in \eqref{eq:2.8}. Every minimizer has the form
$$
 u(x)=W\bigl((x-y)/t\bigr),\qquad
 W\in\mathcal K_\pm\cup(-\mathcal K_\pm),\quad y\in\R^N,
$$
where $t=1$ for $N\ge3$ and $t>0$ for $N=2$.
The sets $\mathcal K_\pm$ are nonempty and compact in $H^1(\R^N)$,
and
$$
 A(W)=a_\pm,\qquad J_\pm(W)=a_\pm/N
 \qquad(W\in\mathcal K_\pm).
$$
\end{Lem}

\begin{proof}
Set $z_j=u_j-u$. We first prove the splitting formula
$$
 \mathcal P_\pm(u_j)=\mathcal P_\pm(u)+\mathcal P_\pm(z_j)+o(1).
$$
Since $A(u_j)=A(u)+A(z_j)+o(1)$, it suffices to show that
$$
 \int\bigl(G_\pm(u_j)-G_\pm(z_j)-G_\pm(u)\bigr)\to0.
$$
On each ball, $u_j\to u$ and $z_j\to0$ in $L^2$. For $N=2$,
the uniform $L^2$ bounds for $g_\pm(u+s z_j)$ and
$g_\pm(s z_j)$, $0\le s\le1$, imply that
$G_\pm(u_j)\to G_\pm(u)$ and $G_\pm(z_j)\to0$ in $L^1$
on the ball. For $N\ge3$, the same conclusion follows from
uniform integrability, since $G_\pm(s)=o(|s|^{2^*})$ at
infinity by \eqref{eq:2.2}.
To estimate the integral outside $B_R$, write
$$
 G_\pm(u_j)-G_\pm(z_j)=\int_0^1 g_\pm(z_j+su)u\,ds.
$$
By \eqref{eq:2.6} and H\"older's inequality, its $L^1$ norm
there is bounded by $C\|u\|_{L^2(\R^N\setminus B_R)}$ for
$N=2$, with the additional term
$C\|u\|_{L^{2^*}(\R^N\setminus B_R)}$ for $N\ge3$.
This proves the splitting formula, as in \cite{BLieb}.

Since $A(u)>0$, for large $j$ we have
$$
 A(z_j)=a_\pm-A(u)+o(1)<a_\pm.
$$
Thus $\mathcal P_\pm(z_j)\ge0$ by \eqref{eq:2.8}, and
the splitting formula implies $\mathcal P_\pm(u)\le0$.
Consequently
$$
 a_\pm\le A(u)\le\liminf_{j\to\infty} A(u_j)=a_\pm.
$$
It follows that $\mathcal P_\pm(u)=0$, $A(z_j)\to0$ and
$\mathcal P_\pm(z_j)\to0$. The estimate for small $A(z_j)$
now implies $\|z_j\|_2\to0$.

We next show that any sequence with $A(u_j)\to a_\pm$ and
$\mathcal P_\pm(u_j)=0$ is compact up to translations
after imposing $\|u_j\|_2=1$ when $N=2$.
For $N\ge3$, the sequence is bounded in $H^1$ by
\eqref{eq:2.6} and the Sobolev inequality, since
$$
 \int G_\pm(u_j)=\frac{N-2}{2N}A(u_j)
 \longrightarrow\frac{N-2}{2N}a_\pm>0.
$$
For $2<p<2^*$ and any $\epsilon>0$,
$$
 G_\pm(s)\le\epsilon|s|^{2^*}+C_\epsilon |s|^p
$$
by \eqref{eq:2.2} and \eqref{eq:2.3}. Hence
$$\liminf_{j\to\infty}\|u_j\|_p>0.$$
For $N=2$, choose $\alpha>0$ so small that
$2\alpha\sup_j A(u_j)<4\pi$. Since $\int G_\pm(u_j)=0$,
we infer from \eqref{eq:2.6} and \eqref{eq:2.7} that
$$
 0<c\le C_\alpha\int |u_j|^4 e^{\alpha u_j^2}
 \le C_\alpha\|u_j\|_4^2
      \left(\int |u_j|^4e^{2\alpha u_j^2}\right)^{1/2}
 \le C\|u_j\|_4^2.
$$
In either case, the concentration-compactness lemma of Lions
\cite{CC} (see also \cite[Lemma~1.21]{Willem}) yields,
after translations and passage to
a subsequence, a nonzero weak limit in $H^1$. The first part
of the proof then yields strong convergence.Applying this argument to a minimizing sequence, we conclude
that the infimum in \eqref{eq:2.8} is attained.

Let $u$ be a minimizer. Since $G_\pm$ is even,
$$
 0=\mathcal P_\pm(u)=\mathcal P_\pm(u^+)+\mathcal P_\pm(u^-).
$$
If both parts were nonzero, their Dirichlet integrals would
be strictly less than $a_\pm$ and both terms on the right
would be positive. Thus, up to a change of sign, $u\ge0$.
Moreover, $g_\pm(u)\not\equiv0$. Otherwise, by \eqref{eq:2.3},
$\min\{u,\delta_0\}$ would have zero weak gradient and hence
would be zero.

The function $u$ also minimizes $A(v)$ over $v\ne0$ satisfying
$$
 \int G_\pm(v)\ge\int G_\pm(u)=\frac{N-2}{2N}a_\pm.
$$
Indeed, any such $v$ with $A(v)<a_\pm$ would satisfy
$\mathcal P_\pm(v)\le0$. Since the derivative of the
constraint is nonzero, the Lagrange multiplier rule yields
$$
 -\Delta u=\lambda g_\pm(u),\qquad \lambda\ge0.
$$
Here $\lambda>0$ since $u$ is nonzero in $H^1$.
For $N\ge3$, \eqref{eq:2.6} implies
$$
 g_\pm(u)/u\in L^\infty(\R^N)+L^{N/2}(\R^N),
$$
with the quotient set equal to zero where $u=0$.
The Brezis--Kato estimate \cite{BK} and local elliptic
regularity yield $u\in W^{2,p}_{\rm loc}$ for all $1<p<\infty$.
For $N=2$ this follows directly from the integrability
proved above. Thus $u>0$ by the strong maximum principle \cite{PS}.
For any $H^1$ solution of $-\Delta u=\lambda g_\pm(u)$,
the Pohozaev identity \cite{BL1,HIT} reads
$$
 \frac{N-2}{2}A(u)=N\lambda\int G_\pm(u).
$$
For our minimizer this yields $\lambda=1$ when $N\ge3$.
If $N=2$, the function
$u(\cdot/\sqrt{\lambda})$ solves \eqref{eq:2.4} and
has the same Dirichlet integral as $u$.

By \eqref{eq:2.5}, every nontrivial solution $w$ of \eqref{eq:2.4} satisfies
$$
 \mathcal P_\pm(w)=0,\qquad J_\pm(w)=A(w)/N\ge a_\pm/N.
$$
The solution constructed above attains the lower bound
$a_\pm/N$ and is therefore a least action solution.

For $N\ge3$, set
$$
 \rho_\pm=\left(\frac{N-2}{2N}a_\pm\right)^{1/N}.
$$
Then $u$ is a minimizer in \eqref{eq:2.8} if and only if
$v(x)=u(\rho_\pm x)$ is a minimizer of
$$
 \inf\left\{A(v):v\in H^1(\R^N),\ \int G_\pm(v)=1\right\}.
$$
For $N=2$, every nontrivial solution $w$
of \eqref{eq:2.4} satisfies $g_\pm(w)\in L^2(\R^2)$ by
\eqref{eq:2.6}--\eqref{eq:2.7}. Consequently $w\in H^2(\R^2)$
and $w(x)\to0$ as $|x|\to\infty$.
By the symmetry results
of Byeon, Jeanjean and Mari\c{s} \cite[Propositions~3 and~4]{BJM},
every least action solution is radial up to translation.
Here $G_\pm(s)<0$ for $0<|s|\le\delta_0$, as required in
dimension two. See also \cite[Theorem~1.1]{sharp} for $N\ge3$.
This proves the characterization of the minimizers, with
$t=1/\sqrt{\lambda}$.

Finally, let $W_j\in\mathcal K_\pm$. Set
$$
 r_j=
 \begin{cases}
  1 &(N\ge3),\\
  \|W_j\|_2 &(N=2),
 \end{cases}
 \qquad v_j(x)=W_j(r_j x).
$$
By the compactness proved above, there exist $y_j\in\R^N$
such that, along a subsequence,
$$
 v_j(\cdot+y_j)\to w\ne0\quad\text{strongly in }H^1(\R^N).
$$
We claim that $(y_j)$ is bounded. Otherwise, we may assume
that $|y_j|\to\infty$. For each fixed $R>0$, radial symmetry yields
$$
 \int_{B_R(y_j)}v_j^2
 =\int_{B_R(-y_j)}v_j^2
 =\int_{B_R(-2y_j)}v_j(x+y_j)^2\,dx.
$$
By strong convergence in $L^2$, the first integral tends to
$\int_{B_R}w^2$, while the last tends to zero. Thus $w=0$,
a contradiction.

Passing to a further subsequence, we obtain
$v_j\to v$ in $H^1$ for some nonnegative radial minimizer $v$.
For $N=2$, write $-\Delta v=\lambda g_\pm(v)$ as above and
choose $\varphi\in C_c^\infty(\R^2)$ with
$\int g_\pm(v)\varphi\ne0$. Since $-\Delta v_j=r_j^2g_\pm(v_j)$,
$$
 r_j^2=\frac{\int\nabla v_j\cdot\nabla\varphi}
               {\int g_\pm(v_j)\varphi}
 \longrightarrow\lambda>0.
$$
Thus $W_j=v_j(\cdot/r_j)$ converges in $H^1$ to a member of
$\mathcal K_\pm$, as desired.
\end{proof}

In Section~\ref{subsec:3.3} we shall need a local estimate
independent of the number of peaks. For $M_0>0$, let
$\mathcal U(M_0)$ consist of all $u\in H^1(\R^N)$ that solve
\begin{equation}\label{eq:2.9}
 -\Delta u=g(u)+f(x)\quad\text{in }\R^N
\end{equation}
weakly for some $f\in L^\infty(\R^N)$ with
$$
 \|f\|_\infty+\sup_{y\in\R^N}\|u\|_{H^1(B_1(y))}\le M_0.
$$

\begin{Lem}\label{lem:2.2}
The set $\mathcal U(M_0)$ is bounded in $L^\infty(\R^N)$
and relatively compact in $C^1_{\rm loc}(\R^N)$.
\end{Lem}

\begin{proof}
Since $\mathcal U(M_0)$ is invariant under translations, it
suffices to bound $\|u\|_{W^{2,2N}(B_{1/2})}$ uniformly.
By interior elliptic estimates \cite[Theorem~9.11]{GT}, it
is enough to show that
$$
 \|u\|_{L^{2N}(B_{3/4})}+\|g(u)\|_{L^{2N}(B_{3/4})}\le C.
$$

For $N=2$, choose $\eta\in C_c^\infty(B_1)$ with $\eta=1$
on $B_{3/4}$. Since $\|\eta u\|_{H^1(\R^2)}\le CM_0$, the
Sobolev embedding and the estimate following \eqref{eq:2.7}
bound $\eta u$ and $g(\eta u)$ in $L^4(\R^2)$.

For $N\ge3$, we use the argument of Brezis and Kato \cite{BK}
to bound $u$ in $L^p(B_{3/4})$ for every finite $p\ge2$.
Set
$$
 v=(1+u^2)^{1/2},\qquad v_L=\min\{v,L\},\qquad
 w=v v_L^{(p-2)/2}\qquad(L>1).
$$
For $\eta\in C_c^\infty(B_1)$, we test \eqref{eq:2.9}
with $\eta^2u v_L^{p-2}$. Since
$$
 u\nabla u\cdot\nabla v_L\ge0,\qquad
 |\nabla w|\le\tfrac p2 v_L^{(p-2)/2}|\nabla u|,
$$
Young's inequality yields
$$
 \int\eta^2|\nabla w|^2
 \le C_p\int\bigl((\eta^2+|\nabla\eta|^2)w^2
      +\eta^2|g(u)u|v_L^{p-2}\bigr).
$$
By \eqref{eq:2.2} and \eqref{eq:2.3}, for every $\epsilon>0$,
$$
 |g(s)|\le C_\epsilon|s|+\epsilon |s|^{2^*-1}.
$$
The Sobolev and H\"older inequalities now imply
$$
 \begin{aligned}
 \|\eta w\|_{2^*}^2
 &\le C_{p,\epsilon}\int(\eta^2+|\nabla\eta|^2)w^2\\
 &\quad+C_p\epsilon\|u\|_{L^{2^*}(B_1)}^{2^*-2}
                     \|\eta w\|_{2^*}^2.
 \end{aligned}
$$
For each $p$ we can absorb the last term by choosing
$\epsilon$ small, since $\|u\|_{H^1(B_1)}\le M_0$.
Taking $\eta=1$ on $B_r$ with support in $B_s$ and letting
$L\to\infty$, we obtain
$$
 \|v\|_{L^{pN/(N-2)}(B_r)}
 \le C_{p,r,s}\|v\|_{L^p(B_s)}
 \qquad(3/4\le r<s\le1).
$$
Starting with $p=2$, finitely many iterations bound $u$ in
$L^{2N(2^*-1)}(B_{3/4})$. The estimate for $g(u)$ follows
from \eqref{eq:2.6}.
\end{proof}

\subsection{Comparison of radial solutions at infinity}\label{subsec:2.2}

For $u\in\mathcal K_\pm$, the function $\pm u$ solves
\eqref{eq:1.1}. Hence the compactness of $\mathcal K_\pm$
in $H^1(\R^N)$ and Lemma~\ref{lem:2.2} imply that
$\mathcal K_+\cup\mathcal K_-$ is compact in
$C^1_{\rm loc}(\R^N)$. By Strauss's radial lemma \cite{Strauss},
we can fix $R>0$ such that
$$
 0<u(r)\le\delta_0\qquad(r\ge R,\ u\in\mathcal K_+\cup\mathcal K_-).
$$
For $u\in\mathcal K_\pm$, set $z(r)=r^{(N-1)/2}u(r)$.
The radial equation yields
$$
 z''=\left(-\frac{g_\pm(u)}{u}
 +\frac{(N-1)(N-3)}{4r^2}\right)z
 \qquad(r\ge R).
$$
Increasing $R$ if necessary, we obtain from \eqref{eq:2.3}
$$
 \frac l2 z\le z''\le 2Mz\qquad(r\ge R).
$$
Since $z\in L^2(R,\infty)$ is positive and convex, $z(r)\to0$
as $r\to\infty$. For each $r\ge R$, comparison on $[r,\infty)$
yields
$$
 e^{-\sqrt{2M}\,(t-r)}
 \le\frac{z(t)}{z(r)}\le e^{-\sqrt{l/2}\,(t-r)}
 \qquad(t\ge r).
$$
All three functions equal one at $t=r$. Comparing their
right derivatives there, we obtain
$$
 \sqrt{l/2}\le-\frac{z'(r)}{z(r)}\le\sqrt{2M}
 \qquad(r\ge R).
$$
It follows that
\begin{equation}\label{eq:2.10}
 c\le\frac{-u'}u\le C,\qquad
 \frac{u''}{-u'}=\frac{g_\pm(u)}{u'}+\frac{N-1}{r}\in[c,C].
\end{equation}

We shall compare positive solutions of $-\Delta u=g_\pm(u)$
with a radial solution $w$ of
\begin{equation}\label{eq:2.11}
 \begin{cases}
 \displaystyle w''+\frac{N-1}{r}w'+g_\pm(w)=0
 \quad(r>R),\\[6pt]
 \displaystyle \lim_{r\to\infty}w(r)=0.
 \end{cases}
\end{equation}
If $0<w\le\delta_0$ on $[R,\infty)$, then \eqref{eq:2.10}
also holds for $w$. Indeed, $z=r^{(N-1)/2}w$ satisfies
$z''\ge(l/2)z$. If $z'(r_0)\ge0$ at some $r_0\ge R$, then
$$
 z(r)\ge z(r_0)\cosh\bigl(\sqrt{l/2}\,(r-r_0)\bigr)
 \qquad(r\ge r_0),
$$
contrary to $w(r)\to0$. Thus $z$ decreases to zero and the
preceding comparison applies.

Set
$$
 h(s)=s^{1-N}e^{-as},\qquad
 \beta(s)=-\frac{h'(s)}{h(s)}=a+\frac{N-1}{s},\qquad
 q(s)=\frac{w''(s)}{-w'(s)}.
$$
By \eqref{eq:2.10} and $h''/(-h')\to a$, we can fix $a>0$
small and increase $R$ so that $h''+qh'<0$ on $[R,\infty)$,
uniformly in $w$. The function
$$
 H(s):=\frac{h''(s)+(N-1)h'(s)/s}{h(s)}
      =a\beta(s)+\frac{N-1}{s^2}
$$
is positive and strictly decreasing. For $0<u<w(R)$, write
$v=w^{-1}(u)$. If $-\Delta u=g_\pm(u)$, the chain rule
and \eqref{eq:2.11} yield
\begin{equation}\label{eq:2.12}
 \Delta h(v)-H(v)h(v)=(h''+qh')(v)(|\nabla v|^2-1).
\end{equation}

\begin{Lem}\label{lem:2.3}
Let $w$ solve \eqref{eq:2.11} with $0<w\le\delta_0$ on
$[R,\infty)$. For a nonempty finite set $\mathcal S\subset\R^N$, set
$$
 r_P=|x-P|,\qquad r=\min_{P\in\mathcal S}r_P,\qquad
 S=\sum_{P\in\mathcal S}h(r_P).
$$
Let $D\subset\{r>R\}$ be open and let
$u\in C(\overline D)\cap W^{2,p}_{\rm loc}(D)$, $p>N$, satisfy
$$
 -\Delta u=g_\pm(u),\qquad 0<u<w(R)\quad\text{in }D,
 \qquad u(x)\to0\quad\text{as }|x|\to\infty.
$$
Write $v=w^{-1}(u)$, with $h(v)=0$ wherever $u=0$.
If $h(v)\le CS$ on $\partial D$ for some $C\ge1$, then
$h(v)\le CS$ in $D$.
\end{Lem}

\begin{proof}
If the conclusion fails, for some $\epsilon>0$ the quotient
$h(v)/(S+\epsilon)$ attains a maximum $K>C$ in $D$.
At this point $h(v)>h(r)$, so $v<r$ and
$$
 \beta(v)|\nabla v|=\frac{|\nabla S|}{S+\epsilon}
 \le\beta(r)<\beta(v).
$$
By \eqref{eq:2.12},
$$
 \Delta h(v)\ge H(v)h(v)>K H(r)S
 \ge K\sum_{P\in\mathcal S}H(r_P)h(r_P)=K\Delta S.
$$
Since \eqref{eq:2.12} provides a continuous representative of
$\Delta h(v)$, the strict inequality holds in a neighborhood
of this point, contrary to the maximum principle for
$h(v)-K(S+\epsilon)$.
\end{proof}

Fix $W_\pm\in\mathcal K_\pm$. We claim that
\begin{equation}\label{eq:2.13}
 cW_\pm(r)\le u(r)\le CW_\pm(r)
 \qquad(r\ge R,\ u\in\mathcal K_\pm).
\end{equation}
Indeed, by compactness and uniform decay, we can choose $R_1>R$
such that
$$
 \sup_{u\in\mathcal K_\pm}u(R_1)
 <\inf_{w\in\mathcal K_\pm}w(R).
$$
For $u,w\in\mathcal K_\pm$, applying Lemma~\ref{lem:2.3}
outside $B_{R_1}$ with
$$
 \mathcal S=\{0\},\qquad C=\frac{h(R)}{h(R_1)},
$$
we obtain
$$
 h(w^{-1}(u(r)))\le Ch(r)\qquad(r\ge R_1).
$$
Since $\beta\ge a$, it follows that
$$
 w^{-1}(u(r))\ge r-\frac{\log C}{a}.
$$
Thus, by \eqref{eq:2.10},
$$
 u(r)\le C'w(r)\qquad(r\ge R_1).
$$
Interchanging $u$ and $w$, we obtain the reverse inequality.
On $[R,R_1]$, both bounds follow from compactness and strict
positivity. This proves \eqref{eq:2.13}.

Integrating \eqref{eq:2.10}, we obtain
\begin{equation}\label{eq:2.14}
 e^{-C(t-r)}\le\frac{W_\pm(t)}{W_\pm(r)}
 \le e^{-c(t-r)}\qquad(t\ge r\ge R).
\end{equation}
The two solutions may decay at different exponential rates.
To choose the distances between neighboring peaks in
Section~\ref{sec:3}, we compare them at the same level $e^{-T}$.

Choose
$$
 0<b_0<\min\{u(r):u\in\mathcal K_+\cup\mathcal K_-,\ 0\le r\le R\}.
$$
Since $W_\pm$ decreases strictly to zero on $[R,\infty)$,
there is a unique $R_\pm(T)>R$ such that
\begin{equation}\label{eq:2.15}
 W_\pm(R_\pm(T))=e^{-T}\quad(T\ge-\log b_0).
\end{equation}
By \eqref{eq:2.10}, $-\log W_\pm$ has first derivative
between two positive constants and bounded second derivative.
Thus its inverse $R_\pm$ is of class $C^2$ and satisfies,
for all sufficiently large $T$,
\begin{equation}\label{eq:2.16}
 cT\le R_\pm(T)\le CT,\qquad
 c\le R_\pm'(T)\le C,\qquad
 |R_\pm''(T)|\le C.
\end{equation}

\subsection{A local variation of the ground states}\label{subsec:2.3}

To vary the peaks independently, we need a deformation along
which the action has a strict local maximum at each ground state.
When $N=2$, the usual dilation does not serve this purpose.
Indeed, if $W\in\mathcal K_\pm$, then $\int G_\pm(W)=0$ and
$$
 J_\pm(W(\cdot/t))=\tfrac12 A(W)\qquad(t>0).
$$
We shall use a compactly supported radial deformation for
both equations in every dimension $N\ge2$.

Let $Z(x)=\zeta(|x|)x$ be a smooth vector field of compact support.
Denote its flow by $\varphi_t$, that is,
$$
 \frac{d}{dt}\varphi_t(x)=Z(\varphi_t(x)),\qquad \varphi_0(x)=x.
$$
For $v\in H^1(\R^N)$, set
$$
 v_t=v\circ\varphi_{-t},\qquad
 \mathcal H(v)=\left.\frac{d}{dt}J(v_t)\right|_{t=0},\qquad
 \mathcal Q(v)=\left.\frac{d^2}{dt^2}J(v_t)\right|_{t=0}.
$$
Changing variables by $x=\varphi_t(y)$, we obtain
$$
 J(v_t)=\int\left(\tfrac12|(D\varphi_t)^{-T}\nabla v|^2-G(v)\right)
             \det D\varphi_t .
$$
Thus both derivatives exist even when $g$ is only continuous, and
\begin{equation}\label{eq:2.17}
 \mathcal H(v)=\int\left[
 \left(\tfrac12|\nabla v|^2-G(v)\right)\operatorname{div}Z
 -\nabla v\cdot DZ\,\nabla v\right].
\end{equation}
In particular, $\mathcal H$ is of class $C^1$ and $\mathcal Q$
is continuous on $H^1(\R^N)$. Both depend only on the restriction
of $v$ to $\operatorname{supp}Z$. By the flow property,
$$
 \frac{d}{dt}J(v_t)=\mathcal H(v_t),\qquad
 \frac{d}{dt}\mathcal H(v_t)=\mathcal Q(v_t).
$$
If in addition $v\in H^2_{\rm loc}(\R^N)$, then
$$
 \mathcal H(v)=-J'(v)(Z\cdot\nabla v),\qquad
 \mathcal Q(v)=-\mathcal H'(v)(Z\cdot\nabla v).
$$

In this subsection $\sigma=1$ or $-1$, with the corresponding
subscript $+$ or $-$.

\begin{Lem}\label{lem:2.4}
There exist a vector field $Z$ as above and a constant $c>0$
such that, for every $W\in\sigma\mathcal K_\sigma$,
\begin{equation}\label{eq:2.18}
 \mathcal H(W)=0,\qquad \mathcal Q(W)\le-c,\qquad
 \left.\frac{d}{dt}\mathcal P(W_t)\right|_{t=0}\le-c.
\end{equation}
\end{Lem}

\begin{proof}
Since $J'(W)=0$, we have $\mathcal H(W)=0$. Write
$r=|x|$ and $b=(r\zeta)'$. By radial symmetry, \eqref{eq:2.17}
reduces to
\begin{equation}\label{eq:2.19}
 \tfrac12\int\bigl((N-1)\zeta-b\bigr)|\nabla W|^2
 =\int\bigl((N-1)\zeta+b\bigr)G(W).
\end{equation}
Since $\mathcal P(v)=NJ(v)-A(v)$, it follows that
$$
 \left.\frac{d}{dt}\mathcal P(W_t)\right|_{t=0}
 =-\int\bigl((N-2)\zeta-r\zeta'\bigr)|\nabla W|^2.
$$

To compute $\mathcal Q(W)$, we may replace $\varphi_t$ by
$\psi_t(x)=x+tZ(x)$ in the second derivative at $t=0$.
Indeed, in $C^1$ we have
$$
 \varphi_t=\psi_t+\tfrac12 t^2(DZ)Z+o(t^2).
$$
By the change of variables formula, the difference between
the two second derivatives is the first variation in
\eqref{eq:2.17} with vector field $(DZ)Z$. This is zero
since $J'(W)=0$.
The radial and tangential eigenvalues of $D\psi_t$ are
$1+tb$ and $1+t\zeta$, respectively. Hence
$$
 J(W\circ\psi_t^{-1})
 =\int\left(\frac{|\nabla W|^2}{2(1+tb)}
            -(1+tb)G(W)\right)(1+t\zeta)^{N-1}.
$$
Differentiating twice at zero, we obtain
$$
 \begin{aligned}
 \mathcal Q(W)
 &=\int\left(b^2-(N-1)b\zeta
              +\frac{(N-1)(N-2)}2\zeta^2\right)|\nabla W|^2\\
 &\quad-(N-1)\int\bigl(2b\zeta+(N-2)\zeta^2\bigr)G(W).
 \end{aligned}
$$
Applying \eqref{eq:2.19} with $\zeta^2$ in place of $\zeta$
and using $(r\zeta^2)'=2b\zeta-\zeta^2$, we conclude that
$$
 \mathcal Q(W)=\int\bigl(b^2-(N-1)\zeta^2\bigr)|\nabla W|^2.
$$
For $C^1$ nonlinearities, Cabr\'e and Capella
\cite[Lemma~2.2]{CC2004} obtained a related identity in
their study of the stability of radial solutions. Here we
derive the formula by a change of variables, without
differentiating $g$.

Choose a smooth cutoff $0\le\theta\le1$ equal to one on $[0,1]$
and zero on $[2,\infty)$, and set
$$
 \zeta(r)=\frac{\theta(r/R_Z)}{1+r^2}.
$$
As $R_Z\to\infty$, $\zeta$ and $b$ converge uniformly to
$(1+r^2)^{-1}$ and $(1-r^2)/(1+r^2)^2$, respectively.
In particular,
$$
 \mathcal Q(W)\longrightarrow
 -\int\left(\frac{N-2}{(1+r^2)^2}+\frac{4r^2}{(1+r^2)^4}\right)
 |\nabla W|^2<0.
$$
The second term ensures strict negativity even for $N=2$.
Similarly,
$$
 \left.\frac{d}{dt}\mathcal P(W_t)\right|_{t=0}
 \longrightarrow
 -\int\left(\frac{N-2}{1+r^2}+\frac{2r^2}{(1+r^2)^2}\right)
 |\nabla W|^2<0.
$$
Both limits are uniform in $W$. By compactness of $\mathcal K_+\cup\mathcal K_-$,
\eqref{eq:2.18} holds for a fixed sufficiently large $R_Z$.
\end{proof}

We fix this choice of $Z$. The next lemma relates the action
near a ground state to the single quantity $\mathcal H(v)$.

\begin{Lem}\label{lem:2.5}
There exist $\epsilon_Z,t_0,c,C>0$ such that, whenever
$$
 \operatorname{dist}_{H^1}(v,\sigma\mathcal K_\sigma)\le\epsilon_Z,
$$
there is a unique $s=s(v)\in(-t_0,t_0)$ satisfying
$\mathcal P(v_s)=0$. Moreover,
\begin{equation}\label{eq:2.20}
 J(v)-\frac{a_\sigma}{N}+C\mathcal H(v)^2
 \ge c\bigl(s(v)^2+A((\sigma v)^-)\bigr).
\end{equation}
If $(v_j)$ satisfies the same distance bound and
$$
 J(v_j)\to a_\sigma/N,\qquad \mathcal H(v_j)\to0,
$$
then, along a subsequence, $v_j\to\sigma W(\cdot-y)$ in
$H^1(\R^N)$ for some $W\in\mathcal K_\sigma$ and $y\in\R^N$.
\end{Lem}

\begin{proof}
The map $(v,t)\mapsto v_t$ is continuous in $H^1$ by density
of smooth functions and the uniform bounds on $D\varphi_t$
for bounded $t$. By \eqref{eq:2.18}, \eqref{eq:2.19} and
compactness, for $\epsilon_Z$ and $t_0$ sufficiently small,
\begin{equation}\label{eq:2.21}
 \mathcal Q(v_t)\le-c,\qquad
 \frac{d}{dt}\mathcal P(v_t)\le-c,\qquad
 \int G(v_t)\operatorname{div}Z\ge c
 \quad(|t|\le t_0).
\end{equation}
Indeed, at a ground state the last integral equals
$-\tfrac12\left.\frac{d}{dt}\mathcal P(W_t)\right|_{t=0}$.
Decreasing $\epsilon_Z$ further, we have
$|\mathcal P(v)|<ct_0$. This proves existence and uniqueness
of $s$. By Taylor's formula and \eqref{eq:2.21},
\begin{equation}\label{eq:2.22}
 J(v_s)\le J(v)+s\mathcal H(v)-\tfrac c2s^2
 \le J(v)+C\mathcal H(v)^2-\tfrac c4s^2.
\end{equation}

Set $w=\sigma v_s$. Then $w^+\ne0$ and $\|w^-\|_{H^1}$
is uniformly small by continuity of the negative part in
$H^1$ and compactness of $\mathcal K_\sigma$. Thus the estimate
for small Dirichlet integrals following \eqref{eq:2.8} yields
\begin{equation}\label{eq:2.23}
 \mathcal P_{-\sigma}(w^-)
 \ge c\bigl((N-2)A(w^-)+\|w^-\|_2^2\bigr).
\end{equation}
Since
$$
 0=\mathcal P(v_s)=\mathcal P_\sigma(w^+)+\mathcal P_{-\sigma}(w^-),
$$
we have $\mathcal P_\sigma(w^+)\le0$ and hence
$A(w^+)\ge a_\sigma$ by \eqref{eq:2.8}.
Consequently,
$$
 NJ(v_s)=A(w)\ge a_\sigma+A(w^-)
 \ge a_\sigma+c A((\sigma v)^-).
$$
The last inequality follows by changing variables under
$\varphi_s$. Together with \eqref{eq:2.22}, this proves
\eqref{eq:2.20}.

Now let $s_j=s(v_j)$ and $w_j=\sigma(v_j)_{s_j}$.
By \eqref{eq:2.20}, \eqref{eq:2.22} and the preceding bounds,
$$
 s_j\to0,\qquad A(w_j^+)\to a_\sigma,\qquad A(w_j^-)\to0.
$$
Choose $\theta_j\in(0,1)$ tending to one with
$A(\theta_jw_j^+)<a_\sigma$. By \eqref{eq:2.8},
$$
 0\le-\mathcal P_\sigma(w_j^+)
 <\mathcal P_\sigma(\theta_jw_j^+)-\mathcal P_\sigma(w_j^+)
 \le C(1-\theta_j),
$$
where we used the boundedness of $\mathcal P_\sigma'$ on bounded
subsets of $H^1$ by \eqref{eq:2.6} and \eqref{eq:2.7}.
It follows from \eqref{eq:2.23} that $w_j^-\to0$ in $H^1$.
For $\epsilon_Z$ small, compactness of $\mathcal K_\sigma$ ensures
that any weak limit of $w_j^+$ is nonzero. Indeed, $\sigma v_j$
has a uniformly positive $L^2$ norm on a fixed ball containing
$\operatorname{supp}Z$. The same holds for $w_j$ by a change
of variables and thus for $w_j^+$ for large $j$.
By local compactness in $L^2$ and Lemma~\ref{lem:2.1} applied
to $w_j^+$, along a subsequence,
$$
 w_j\to w\quad\text{in }H^1(\R^N),\qquad
 -\Delta w=\lambda g_\sigma(w)
$$
for a minimizer $w$ with $A(w)=a_\sigma$.

Since $v_j=\sigma(w_j)_{-s_j}\to\sigma w$ in $H^1$, we have
$\mathcal H(\sigma w)=0$. Testing the equation for $w$ with
$-Z\cdot\nabla w$ and using \eqref{eq:2.17}, we obtain
$$
 0=\mathcal H(\sigma w)
 =(\lambda-1)\int G_\sigma(w)\operatorname{div}Z.
$$
By \eqref{eq:2.21}, the integral is positive. Thus $\lambda=1$
and $w$ is a translate of a member of $\mathcal K_\sigma$.
\end{proof}

\section{Localization and the projected equation}\label{sec:3}

In this section we describe the polygonal configuration
of the peaks and specify the range of admissible positions
of their centers. At each center we impose the local constraint
from Section~\ref{subsec:2.3}. We then derive the
projected equation \eqref{eq:3.24} by considering variations
of $u$ that leave the centers fixed.

\subsection{The polygonal configuration}\label{subsec:3.1}

Consider a regular $k$-gon centered at the origin.
Along each of the $k$ rays from the origin through the
vertices, we place $m+1$ positive peaks, with the outermost
one at the corresponding vertex. A single negative peak
is placed near the midpoint of each side.

We choose $m$ and the spacing along each ray so that the
two functions $W_+$ and $W_-$ in \eqref{eq:2.15} are comparable
where neighboring peaks of opposite signs interact.
For integers $k\ge3$ and $m\ge1$, set
$$
 D(T)=R_-(T)-2m\sin\frac{\pi}{k}\,R_+(T).
$$

\begin{Lem}\label{lem:3.1}
After interchanging $R_+$ and $R_-$ if necessary, there exist
constants $0<c<C$ with the following property.
For every $0<c_0<C_0$, there exists a subsequence $(k_j)$ of
the positive integers with $k_1\ge3$ such that, for each $k=k_j$,
we can choose an integer $m=m(k)$ and an interval $[T_1,T_2]$
satisfying
$$
 ck\le m\le Ck,\qquad c\le 2m\sin\frac{\pi}{k}\le C,
$$
and
\begin{equation}\label{eq:3.1}
 D(T_1)=c_0\log k\le D(T)\le C_0\log k=D(T_2)
 \qquad(T_1\le T\le T_2).
\end{equation}
Moreover, along this subsequence,
$$
 \frac{T_1}{k\log k}\to\infty.
$$
\end{Lem}
\begin{proof}
We set
$$
 F(T)=\frac{R_-(T)}{R_+(T)},\quad
 \lambda=\limsup_{T\to\infty}F(T).
$$
By \eqref{eq:2.16}, $0<\lambda<\infty$. After interchanging
$R_+$ and $R_-$ if necessary, we may assume that
$$
 F(U)\le\lambda\qquad\text{for arbitrarily large }U.
$$
Indeed, otherwise $F(T)$ tends to $\lambda$ from above, and
interchanging $R_+$ and $R_-$ replaces $F$ by $1/F$.

We first approximate $\lambda$ from below by $2m\sin(\pi/k)$.
Fix an integer $j\ge1$. For all sufficiently large $U$ with
$F(U)\le\lambda$, we can find positive integers $k$ and $m$ such that
$$
 \frac{U}{2j\log U}\le k\le\frac{U}{j\log U},\qquad
 0\le\frac{k\lambda}{2\pi}-m<\frac1{j^2}.
$$
If $\lambda/(2\pi)$ is rational, we take $k$ to be a multiple
of its denominator. Otherwise, by density and compactness,
there exists an integer $H=H(j)$ such that
$$
 \R/\mathbb Z=\bigcup_{h=0}^H
 \left(\left(0,\frac1{j^2}\right)-\frac{h\lambda}{2\pi}\right).
$$
Let $K$ be the least integer in the prescribed interval for $k$.
For large $U$, this interval contains $[K,K+H]$.
Applying the cover to $K\lambda/(2\pi)$ modulo one, we obtain
the desired integer $k=K+h$ for some $0\le h\le H$.

Taking $U=U_j$ sufficiently large at each stage, we may arrange that
$$
 3\le k_1<k_2<\cdots,\qquad k=k_j\ge\max\{j^2,\sqrt{U_j}\}.
$$
Since $0<x-\sin x\le x^3/6$ for $x>0$, we obtain
$$
 0<\lambda-2m\sin\frac{\pi}{k}
 \le\frac{2\pi}{j^2k}+\frac{m\pi^3}{3k^3}
 \le\frac{C}{j^2k}.
$$
Moreover,
$$
 \frac{m}{k}\to\frac{\lambda}{2\pi},\qquad
 2m\sin\frac{\pi}{k}\to\lambda,
$$
so the bounds on $m/k$ and $2m\sin(\pi/k)$ are independent
of $c_0$ and $C_0$.

We now fix $0<c_0<C_0$. Using $F(U)\le\lambda$,
\eqref{eq:2.16} and the bounds on $k$, we obtain for all large $j$
$$
 \begin{aligned}
 D(U)\le\left(\lambda-2m\sin\frac{\pi}{k}\right)R_+(U)\le\frac{CU}{j^2k}\le\frac{4C\log k}{j}<c_0\log k.
 \end{aligned}
$$
On the other hand, for each such $k$,
$$
 \limsup_{T\to\infty}\frac{D(T)}{R_+(T)}
 =\lambda-2m\sin\frac{\pi}{k}>0.
$$
Since $R_+(T)\to\infty$, $D(T)$ exceeds $C_0\log k$ for
arbitrarily large $T$. We may therefore set
$$
 T_2=\min\{T>U:D(T)=C_0\log k\},
$$
and
$$
 T_1=\max\{T\in(U,T_2):D(T)=c_0\log k\}.
$$
Then \eqref{eq:3.1} follows by continuity. Finally, since
$T_1>U>k$ and $T/\log T$ is increasing for $T>e$, we obtain
\begin{equation}\label{eq:3.2}
 \frac{T_1}{k\log k}
 \ge \inf_{T\in[T_1,T_2]}\frac{T}{k\log T}
 \ge \frac{U}{k\log U}\ge j\longrightarrow\infty.
\end{equation}
\end{proof}

If Lemma~\ref{lem:3.1} requires interchanging $R_+$ and $R_-$,
we replace $g(s)$ by $-g(-s)$ and interchange the corresponding
least action solutions. From now on, $k$ runs through the
subsequence in Lemma~\ref{lem:3.1}, with $m$, $T_1$ and $T_2$
chosen accordingly.

\begin{figure}[htbp]
\centering
\setlength{\unitlength}{1bp}
\small
\newcommand{\Octant}[1]{\put(94,109){\JLLpath{%
  #1 cm
  .66 .71 .75 RG .48 w 0 0 m 24 0 l S
  .04 .17 .27 RG .84 w 24 0 m 84 0 l S
  1.32 w 24 0 m 16.971 16.971 l S
  .68 .19 .09 RG .92 w 83.57 1.96 m 77.052 31.917 l 60.48 57.70 l S
  .04 .17 .27 rg
  26.35 0 m 26.35 3.13 21.65 3.13 21.65 0 c
  21.65 -3.13 26.35 -3.13 26.35 0 c f
  46.35 0 m 46.35 3.13 41.65 3.13 41.65 0 c
  41.65 -3.13 46.35 -3.13 46.35 0 c f
  66.35 0 m 66.35 3.13 61.65 3.13 61.65 0 c
  61.65 -3.13 66.35 -3.13 66.35 0 c f
  86.35 0 m 86.35 3.13 81.65 3.13 81.65 0 c
  81.65 -3.13 86.35 -3.13 86.35 0 c f
  .68 .19 .09 rg 79.95 31.917 m
  79.95 35.78 74.15 35.78 74.15 31.917 c
  74.15 28.05 79.95 28.05 79.95 31.917 c f}}}
\begin{picture}(450,203)
\put(94,109){\JLLpath{%
  .89 .94 .97 rg 0 0 m 84 0 l 77.052 31.917 l 59.397 59.397 l h f
  .14 .41 .54 RG .82 w [3 2.4] 0 d
  44 0 m 44 24.301 24.301 44 0 44 c -24.301 44 -44 24.301 -44 0 c
  -44 -24.301 -24.301 -44 0 -44 c 24.301 -44 44 -24.301 44 0 c S}}
\Octant{1 0 0 1 0 0}
\Octant{.707107 .707107 -.707107 .707107 0 0}
\Octant{0 1 -1 0 0 0}
\Octant{-.707107 .707107 -.707107 -.707107 0 0}
\Octant{-1 0 0 -1 0 0}
\Octant{-.707107 -.707107 .707107 -.707107 0 0}
\Octant{0 -1 1 0 0 0}
\Octant{.707107 -.707107 .707107 .707107 0 0}
\put(94,109){\circle*{2.6}}
\put(94,5){\makebox(0,0){(a) $k=8$, $m=3$}}
\put(209,109){\JLLpath{%
  .89 .94 .97 rg 0 0 m 185 76.63 l 198.80 0 l 185 -76.63 l h f
  .47 .54 .60 RG .52 w 52.86 21.89 m 0 0 l 52.86 -21.89 l S
  [2.6 2.4] 0 d 0 0 m 185 0 l S 185 -76.63 m 185 76.63 l S
  [] 0 d .04 .17 .27 RG 1.45 w 52.86 -21.89 m 52.86 21.89 l S
  .04 .17 .27 rg .85 w 90 0 m 124 0 l S
  127 0 m 121 2.1 l 121 -2.1 l h f
  .92 w 52.86 21.89 m 185 76.63 l S 52.86 -21.89 m 185 -76.63 l S
  .68 .19 .09 RG 1.12 w 185 76.63 m 198.80 0 l 185 -76.63 l S
  .68 w 185 0 m 198.80 0 l S 185 -2 m 185 2 l S}}
\put(209,109){\circle*{3}}
\put(203,109){\makebox(0,0)[r]{$0$}}
{\color{ink}
\multiput(261.86,130.89)(44.047,18.247){4}{\circle*{5.4}}
\multiput(261.86,87.11)(44.047,-18.247){4}{\circle*{5.4}}
\put(258,142){\makebox(0,0){$P_{0,j+1}$}}
\put(258,76){\makebox(0,0){$P_{0j}$}}
\put(350,39){\makebox(0,0){$P_{ij}$}}
\put(394,196){\makebox(0,0){$P_{m,j+1}$}}
\put(394,22){\makebox(0,0){$P_{mj}$}}
\put(251,116){\makebox(0,0){$\ell_0$}}
\put(317,118){\makebox(0,0){$v_j$}}
\put(329,70){\makebox(0,0){$\ell_i$}}
\put(385,147){\makebox(0,0){$y$}}}
{\color{outer}
\put(407.80,109){\circle*{6.4}}
\put(415,109){\makebox(0,0)[l]{$P_{*j}$}}
\put(411,148){\makebox(0,0){$d_*$}}
\put(400,99){\makebox(0,0){$b$}}}
\put(323,5){\makebox(0,0){(b) One sector}}
\end{picture}
\caption{Blue and red dots mark positive and negative centers,
respectively. The eight blue dots on the dashed circle form
one orbit. Panel (b) shows the shaded sector ($b>0$, $i=2$).}\label{fig:1}
\end{figure}
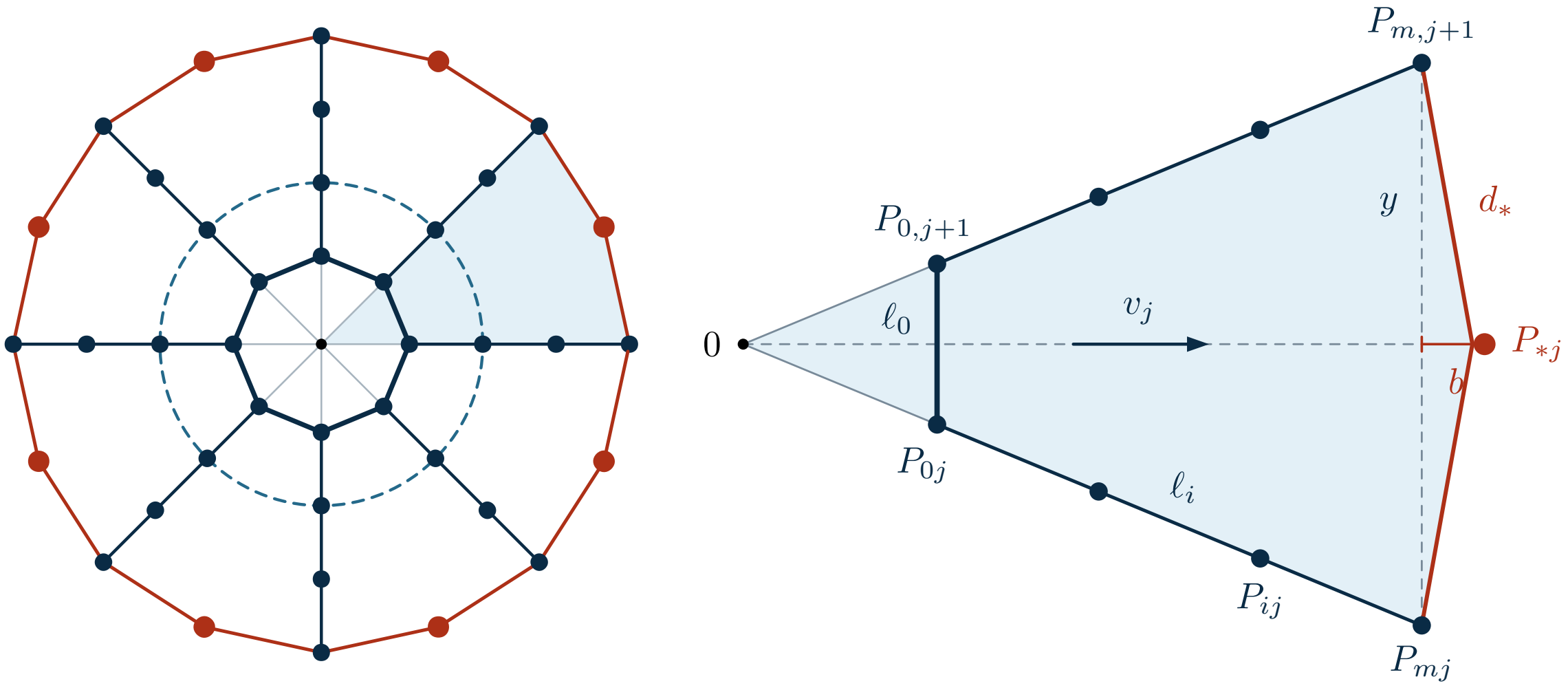

For nonzero vectors $v,w\in\R^N$, we define the angle between
them by
$$
 \angle(v,w):=\arccos\!\left(\frac{v\cdot w}{|v|\,|w|}\right)
 \in[0,\pi].
$$
For $j\in\mathbb Z$, set
$$
 e_j=\left(\cos\frac{2j\pi}{k},\sin\frac{2j\pi}{k},
 0,\ldots,0\right)\in\R^N,\qquad
 v_j=\frac{e_j+e_{j+1}}{2\cos(\pi/k)}.
$$
Then
$$
 |e_j|=|v_j|=1,\qquad
 \angle(e_j,v_j)=\angle(v_j,e_{j+1})=\frac{\pi}{k}.
$$
Let $0<R_0<\cdots<R_m$ and $b\in\R$. For $0\le j\le k-1$,
we define the centers of the positive and negative peaks,
respectively, by
\begin{equation}\label{eq:3.3}
 \begin{aligned}
 P_{ij}&=R_i e_j\qquad(0\le i\le m),\\[5pt]
 P_{*j}&=\frac{P_{mj}+P_{m,j+1}}{2}+b v_j
        =\left(R_m\cos\frac{\pi}{k}+b\right)v_j.
 \end{aligned}
\end{equation}
The parameter $b$ is independent of $j$. When $b=0$, the negative
center $P_{*j}$ lies at the midpoint of the side joining $P_{mj}$
and $P_{m,j+1}$.
For $b>0$ or $b<0$, all negative centers are displaced
outward or inward, respectively (see Figure~\ref{fig:1}(b)).

For each center $P$, let $\sigma_P$ denote the sign of the
corresponding peak. In subscripts, we use the convention
$$
 \sigma_P=
 \begin{cases}
 +,&P=P_{ij},\\[3pt]
 -,&P=P_{*j}.
 \end{cases}
$$

Let $\ell_0$ and $2y$ denote the side lengths of the inner and
outer regular $k$-gons, respectively. Along each ray, we set
$$
 \ell_i=|P_{ij}-P_{i-1,j}|=R_i-R_{i-1}\qquad(1\le i\le m).
$$
By \eqref{eq:3.3},
$$
 \ell_0=|P_{0,j+1}-P_{0j}|=2R_0\sin\frac{\pi}{k}.
$$
Since $R_m=R_0+\sum_{i=1}^m\ell_i$, we obtain
$$
 2y=2R_m\sin\frac{\pi}{k}
    =\ell_0+2\sin\frac{\pi}{k}\sum_{i=1}^m\ell_i.
$$

We first choose $0<c_1<C_1$ using only the bounds in
\eqref{eq:2.16} and then choose $0<c_0<C_0$ as in
Section~\ref{subsec:5.1}.
Let $\xi=(\ell_0,t_1,\ldots,t_m,\beta)$ range over the box
in $\R^{m+2}$ defined by
\begin{equation}\label{eq:3.4}
 \begin{cases}
 2R_+(T_1)\le\ell_0\le 2R_+(T_2),\\[5pt]
 c_1\log k\le t_i\le C_1\log k\quad(1\le i\le m),\\[5pt]
 |\beta|\le1.
 \end{cases}
\end{equation}
Unless otherwise stated, $c,C$ are independent of $k$ and $\xi$,
and the estimates as $k\to\infty$ are uniform in $\xi$.

For each such $\xi$, set
$$
 \ell_i=\ell_0+t_i\quad(1\le i\le m),\qquad
 b=\sqrt{\ell_0}\,(\log k)^{1/4}\beta.
$$
By \eqref{eq:2.16} and \eqref{eq:3.4}, $\ell_0=2R_+(T)$
determines a unique $T\in[T_1,T_2]$.

Substituting $\ell_i=\ell_0+t_i$ into the expression for $y$
and using the definition of $D(T)$, we obtain
$$
 y=R_+(T)+R_-(T)+\sin\frac{\pi}{k}\sum_{i=1}^m t_i-D(T).
$$

By \eqref{eq:3.3},
$$
 d_*:=|P_{*j}-P_{mj}|=|P_{*j}-P_{m,j+1}|=\sqrt{y^2+b^2}.
$$
Since $d_*+y\ge 2y\ge\ell_0$, we have
$$
 0\le d_*-y=\frac{b^2}{d_*+y}
 \le\frac{b^2}{\ell_0}\le\sqrt{\log k}.
$$
It follows that
\begin{equation}\label{eq:3.5}
 d_*-R_+(T)-R_-(T)
 =\sin\frac{\pi}{k}\sum_{i=1}^m t_i-D(T)+O(\sqrt{\log k}).
\end{equation}

\begin{Def}[Orbits and edges]\label{def:3.1}
For each center $P$ in \eqref{eq:3.3}, let
$$
 \mathcal O_P:=\{\gamma P:\gamma\in D_k\times O(N-2)\}
$$
denote the \emph{orbit} of $P$. The $m+2$ distinct orbits are
$$
 \mathcal O_{P_{i0}}=\{P_{ij}:0\le j\le k-1\}\quad(0\le i\le m),\qquad
 \mathcal O_{P_{*0}}=\{P_{*j}:0\le j\le k-1\}.
$$
Each orbit consists of the $k$ vertices of a regular
$k$-gon centered at the origin (see Figure~\ref{fig:1}(a)).

Two centers $P$ and $Q$ are \emph{neighbors} if $PQ$ is one
of the following \emph{edges}.

\begin{center}
\renewcommand{\arraystretch}{1.3}
\begin{tabular}{lcc}
\hline
Type of edge & Segment $PQ$ & Length $d=|P-Q|$ \\
\hline
Inner edges
& $P_{0j}P_{0,j+1}$ & $\ell_0$ \\
Radial edges
& $P_{i-1,j}P_{ij}\quad(1\le i\le m)$ & $\ell_i$ \\
Outer edges
& $P_{*j}P_{mj}$ or $P_{*j}P_{m,j+1}$ & $d_*$ \\
\hline
\end{tabular}
\end{center}
\end{Def}

In Section~\ref{sec:4}, we use the following estimates to study
the interaction along each edge.

\begin{Lem}\label{lem:3.2}
There exists a constant $c>0$ such that the following
estimates hold uniformly for all sufficiently large
$k$ and all $\xi$ satisfying \eqref{eq:3.4}.
\begin{itemize}
\item[{\rm (i)}] If $P$ and $Q$ are neighbors, then
$$
 |P-Q|=R_{\sigma_P}(T)+R_{\sigma_Q}(T)+O(\log k).
$$
\item[{\rm (ii)}] If $P$ and $Q$ are distinct centers
not joined by an edge, then
\begin{equation}\label{eq:3.6}
 |P-Q|\ge R_{\sigma_P}(T)+R_{\sigma_Q}(T)+c\frac{T}{k}.
\end{equation}
\item[{\rm (iii)}] If $Q$ and $Q'$ are distinct neighbors of $P$, then
$$
 \angle(Q-P,Q'-P)\ge c.
$$
\end{itemize}
\end{Lem}

\begin{proof}
For the inner and radial edges, (i) follows from
$$
 \ell_0=2R_+(T),\qquad
 \ell_i=\ell_0+O(\log k)\quad(1\le i\le m).
$$
For the outer edges, Lemma~\ref{lem:3.1} and
\eqref{eq:3.4}--\eqref{eq:3.5} imply
$$
 d_*=R_+(T)+R_-(T)+O(\log k).
$$

To prove (ii), note first that by \eqref{eq:2.16} and (i),
$$
 cT\le\ell_0\le CT,\qquad cT\le y\le d_*\le CT.
$$
Moreover, by \eqref{eq:3.2},
$$
 \log k\le\log T=o(T/k).
$$
First let $P_{ij}$ and $P_{lh}$ be distinct positive centers
not joined by an edge.
If $j=h$, then $|i-l|\ge2$ and hence
$$
 |P_{ij}-P_{lh}|=|R_i-R_l|\ge2\ell_0.
$$
If $j\ne h$ and $i\ne l$, then
$$
 \angle(e_j,e_h)\ge\frac{2\pi}{k},\qquad |R_i-R_l|\ge\ell_0.
$$
Hence, by \eqref{eq:3.3},
$$
 \begin{aligned}
 |P_{ij}-P_{lh}|^2
 &=(R_i-R_l)^2+4R_iR_l\sin^2\frac{\angle(e_j,e_h)}{2}\\
 &\ge\ell_0^2+4R_0^2\sin^2\frac{\pi}{k}
 =2\ell_0^2.
 \end{aligned}
$$
If $i=l$, then
$$
 \angle(e_j,e_h)\ge
 \begin{cases}
 4\pi/k,&i=0,\\[3pt]
 2\pi/k,&i\ge1.
 \end{cases}
$$
Hence
$$
 |P_{ij}-P_{ih}|=2R_i\sin\frac{\angle(e_j,e_h)}{2}\ge
 \begin{cases}
 2\ell_0\cos(\pi/k),&i=0,\\[3pt]
 \ell_0+2\ell_1\sin(\pi/k),&i\ge1.
 \end{cases}
$$
Since $\ell_1\ge\ell_0\ge cT$, in all three cases we obtain
$$
 |P_{ij}-P_{lh}|\ge\ell_0+cT/k.
$$

Next suppose that $P_{*j}$ and $P_{ih}$ are not neighbors.
Since
$$
 b=o(T),\qquad y=R_m\sin\frac{\pi}{k},
$$
we obtain from \eqref{eq:3.3} that
$$
 |P_{*j}|\cos\frac{\pi}{k}=R_m+o(T),\qquad
 |P_{*j}|\sin\frac{\pi}{k}=y+o(T).
$$
If $i<m$, then
$$
 \angle(v_j,e_h)\ge\frac{\pi}{k},\qquad R_m-R_i\ge\ell_0.
$$
By \eqref{eq:3.3},
$$
 \begin{aligned}
 |P_{*j}-P_{ih}|^2
 &\ge\left(|P_{*j}|\cos\frac{\pi}{k}-R_i\right)^2
   +|P_{*j}|^2\sin^2\frac{\pi}{k}\\
 &\ge\ell_0^2+y^2-o(T^2).
 \end{aligned}
$$
If $i=m$, then
$$
 e_h\notin\{e_j,e_{j+1}\},\qquad \angle(v_j,e_h)\ge\frac{3\pi}{k}.
$$
It follows that
$$
 |P_{*j}-P_{mh}|
 \ge 2\sqrt{|P_{*j}|R_m}\sin\frac{3\pi}{2k}=3y+o(T).
$$
In either case, since $\ell_0\ge cT$ and $cT\le y\le CT$,
$$
 |P_{*j}-P_{ih}|\ge y+cT.
$$
Thus \eqref{eq:3.6} follows from
$$
 y=R_+(T)+R_-(T)+O(\log k).
$$

Finally, if $h\ne j$, then $\angle(v_j,v_h)\ge 2\pi/k$ and hence
$$
 |P_{*j}-P_{*h}|\ge 2|P_{*j}|\sin\frac{\pi}{k}
 =2y+o(T)=2R_-(T)+\ell_0+o(T).
$$
Since $\ell_0\ge cT$, this proves \eqref{eq:3.6} for two negative
centers and completes the proof of (ii).

For (iii), let $Q$ and $Q'$ be distinct neighbors of $P$.
By (i), (ii) and \eqref{eq:2.16},
$$
 |P-Q|+|Q-Q'|-|P-Q'|
 \ge 2R_{\sigma_Q}(T)-C\log k\ge cT.
$$
Interchanging $Q$ and $Q'$ and multiplying the two inequalities,
we obtain
$$
 |Q-Q'|^2-\bigl(|P-Q|-|P-Q'|\bigr)^2\ge cT^2.
$$
Since $|P-Q|,|P-Q'|\le CT$, it follows that
$$
 \sin^2\frac{\angle(Q-P,Q'-P)}{2}
 =\frac{|Q-Q'|^2-\bigl(|P-Q|-|P-Q'|\bigr)^2}
        {4|P-Q|\,|P-Q'|}\ge c.
$$
\end{proof}

\subsection{Localization near the centers}\label{subsec:3.2}

We work in the space
$$
 X=\{u\in H^1(\R^N):u\circ T=u\text{ for all }T\in D_k\times O(N-2)\}.
$$
Fix $R>2R_Z$ sufficiently large, so that
$\operatorname{supp}Z\subset B_R$. Choose a nonnegative radial
function $\eta\in C_c^\infty(\R^N)$ such that
$$
 \eta'(r)<0\quad(R<r<2R),\qquad
 \eta'(r)=0\quad\text{otherwise}.
$$
For each center $P$ in \eqref{eq:3.3}, set
$$
 e_P:=\frac{P}{|P|},\qquad
 \eta_P(x):=\eta(x-P),\qquad
 \partial_{e_P}\eta_P:=e_P\cdot\nabla\eta_P.
$$

We seek pairs $(u,\xi)$ with $u\in X$ and $\xi$ in
\eqref{eq:3.4} satisfying one condition per orbit,
\begin{equation}\label{eq:3.7}
 \int u\,\partial_{e_P}\eta_P=0
 \qquad\bigl(P\in\{P_{00},\ldots,P_{m0},P_{*0}\}\bigr).
\end{equation}
Set $R_*:=|P_{*0}|=R_m\cos(\pi/k)+b$. For fixed $u\in X$,
each integral in \eqref{eq:3.7} depends only on the distance
of the corresponding center from the origin. We write
$$
 \Phi_i(R_i):=\int u\,\partial_{e_{P_{i0}}}\eta_{P_{i0}}
 \qquad(i=0,\ldots,m,*).
$$

To see how these conditions determine the centers, we first
consider a translate of $W\in\mathcal K_+\cup\mathcal K_-$.
Set
$$
 M_W(y):=\int W(x-y)\nabla\eta(x)\,dx.
$$
By \eqref{eq:2.10}, $W'<0$ on the annulus where $\eta'<0$.
Thus, by radial symmetry and the compactness of
$\mathcal K_+\cup\mathcal K_-$,
\begin{equation}\label{eq:3.8}
 M_W(0)=0,\qquad DM_W(0)=-c_W I,\qquad
 c_W:=\int\partial_1 W\,\partial_1\eta\ge c>0.
\end{equation}
By Taylor's formula, there exists $\rho>0$, independent of $W$,
such that
$$
 |M_W(y)|\ge \tfrac c2|y|\qquad(|y|\le\rho).
$$

\begin{Lem}\label{lem:3.3}
Let $u\in X$ and let $\xi$ satisfy \eqref{eq:3.4}.
\begin{itemize}
\item[{\rm (i)}] The conditions in \eqref{eq:3.7} are equivalent to
$$
 \int u\nabla\eta_P=0\qquad\text{for every center }P.
$$
\item[{\rm (ii)}] There exists $\epsilon_0>0$, independent of $k$,
$\xi$ and $u$, such that if
$$
 \max_P\operatorname{dist}_{L^2(\operatorname{supp}\eta)}
 \bigl(\sigma_Pu(P+\cdot),\mathcal K_{\sigma_P}\bigr)<\epsilon_0,
$$
then
$$
 \sigma_P\Phi_i'(R_i)
 =\sigma_P\int\partial_{e_P}u\,\partial_{e_P}\eta_P\ge c/2
 \quad(P=P_{i0},\ i=0,\ldots,m,*).
$$
In particular, for fixed $u$, the centers satisfying \eqref{eq:3.7}
are locally unique.
\end{itemize}
\end{Lem}

\begin{proof}
For (i), the integral in \eqref{eq:3.7} is constant on each
orbit by symmetry. Since $u$ is invariant under $O(N-2)$ and
reflection across the line $\R e_P$ in the $(x_1,x_2)$-plane,
$$
 \int u\nabla\eta_P=\left(\int u\,\partial_{e_P}\eta_P\right)e_P.
$$
This proves (i).

For (ii), fix $P=P_{i0}$. Since $P$ moves along a fixed ray,
$$
 \Phi_i'(R_i)=-\int u\,\partial_{e_P}^2\eta_P
 =\int\partial_{e_P}u\,\partial_{e_P}\eta_P.
$$
For $W\in\mathcal K_{\sigma_P}$, \eqref{eq:3.8} implies
$$
 \bigl|\sigma_P\Phi_i'(R_i)-c_W\bigr|
 \le \|\partial_{e_P}^2\eta\|_2
     \|\sigma_Pu(P+\cdot)-W\|_{L^2(\operatorname{supp}\eta)}.
$$
Since $c_W\ge c$ and $\|\partial_{e_P}^2\eta\|_2=\|\partial_1^2\eta\|_2$,
the asserted bound follows for sufficiently small $\epsilon_0$.
The Jacobian of \eqref{eq:3.7} with respect to $R_0,\ldots,R_m,R_*$
is diagonal with nonzero entries $\Phi_i'(R_i)$. Local uniqueness
now follows from the implicit function theorem.
\end{proof}

We next localize the action near each center.
By \eqref{eq:2.16} and Lemma~\ref{lem:3.2}(i)--(ii),
$$
 |P-Q|\ge cT\ge cT_1\qquad(P\ne Q).
$$
Thus we may choose $c_*>0$ so small that, with $L=c_*T_1$,
the balls $B_{4L}(P)$ are pairwise disjoint for every $\xi$
satisfying \eqref{eq:3.4}.
Choose a smooth function $0\le\psi\le1$ with $\psi=0$ on
$[0,1]$ and $\psi=1$ on $[2,\infty)$. Set
$$
 \theta(r)=\frac{\pi}{2}\psi(r/L)^{10}.
$$
For $x\in\R^N$, set
$$
 \chi_P(x)=\cos\theta(|x-P|),\qquad
 \chi_0(x)=\left(1-\sum_P\chi_P(x)^2\right)^{1/2}.
$$
Unless otherwise specified, $\sum_P$ denotes summation over
all centers in \eqref{eq:3.3}, namely
$$
 P_{ij}\quad(0\le i\le m,\ 0\le j\le k-1),\qquad
 P_{*j}\quad(0\le j\le k-1).
$$
By Definition~\ref{def:3.1} and Lemma~\ref{lem:3.1},
$$
 \sum_P 1=k(m+2)\le Ck^2.
$$
Since $\chi_Q=0$ on $B_{4L}(P)$ for every $Q\ne P$, we have
$$
 \chi_0(x)=\sin\theta(|x-P|)\qquad(x\in B_{4L}(P)).
$$
Since $\sin\theta(r)\ge\psi(r/L)^{10}$, Young's inequality
yields, for every $\epsilon_1>0$,
\begin{equation}\label{eq:3.9}
 |\theta'|\le \frac{C}{L}(\sin\theta)^{9/10}
 \le\epsilon_1\sin\theta+C_{\epsilon_1}L^{-10},\qquad
 |\theta''|\le CL^{-2}.
\end{equation}

For each center $P$, put
\begin{equation}\label{eq:3.10}
 v_P=(\chi_Pu)(P+\cdot),\qquad
 a_P=a_{\sigma_P},\qquad \mathcal H_P(u)=\mathcal H(v_P).
\end{equation}
Since $\chi_P=1$ on $P+\operatorname{supp}Z$, we have
$\mathcal H_P(u)=\mathcal H(u(P+\cdot))$. In \eqref{eq:2.17}
this amounts to replacing $Z$ by $Z(\cdot-P)$.
Thus $\mathcal H_P(u)$ is of class $C^1$ in $(u,\xi)$
and has the same value at all centers in $\mathcal O_P$.

With $C_*$ sufficiently large in \eqref{eq:2.20} and
\eqref{eq:2.22}, set
\begin{equation}\label{eq:3.11}
 \mathcal D_P=J(v_P)-a_P/N+C_*\mathcal H_P(u)^2.
\end{equation}
Let $\delta_k=k^{-5}$. At each peak we impose the constraint
\begin{equation}\label{eq:3.12}
 |\mathcal H_P(u)|\le\delta_k.
\end{equation}
Fix $\epsilon<\min\{\epsilon_Z,\epsilon_0\}$ sufficiently small,
with $\epsilon_Z$ and $\epsilon_0$ as in Lemmas~\ref{lem:2.5}
and~\ref{lem:3.3}. We also require
\begin{equation}\label{eq:3.13}
 \|\chi_0u\|_{H^1}\le\epsilon,\qquad
 \max_P\operatorname{dist}_{H^1}
 \bigl(\sigma_Pv_P,\mathcal K_{\sigma_P}\bigr)\le\epsilon.
\end{equation}
In particular, Lemmas~\ref{lem:2.5} and~\ref{lem:3.3} apply
and $\mathcal D_P\ge0$. Set
$$
 \mathcal E=\frac1N\sum_P a_P,\qquad \varepsilon_k=k^{-15}.
$$
The next lemma shows that an upper bound on the action
improves both estimates in \eqref{eq:3.13}.

\begin{Lem}\label{lem:3.4}
Let $(u,\xi)\in X\times\R^{m+2}$ satisfy \eqref{eq:3.4},
\eqref{eq:3.7}, \eqref{eq:3.12} and \eqref{eq:3.13}.
If $J(u)\le\mathcal E+\varepsilon_k$, then
\begin{equation}\label{eq:3.14}
 \sum_P\mathcal D_P+c\|\chi_0u\|_{H^1}^2
 \le C(k^2\delta_k^2+\varepsilon_k)=o(\delta_k)
\end{equation}
and
$$
 J(u)\ge\mathcal E-C(k^2\delta_k^2+\varepsilon_k).
$$
Moreover, uniformly over all such pairs, as $k\to\infty$,
$$
 \max_P\operatorname{dist}_{H^1}(\sigma_Pv_P,\mathcal K_{\sigma_P})
 \to0
$$
and
\begin{equation}\label{eq:3.15}
 \sum_P\left(\big|A(v_P)-a_P\big|+A((\sigma_Pv_P)^-)\right)\to0.
\end{equation}
\end{Lem}

\begin{proof}
Summing over $i=0$ and all centers, we have
$$
 \sum_i\chi_i^2=1,\qquad \sum_i\chi_i\nabla\chi_i=0.
$$
Hence
\begin{equation}\label{eq:3.16}
 \sum_i A(\chi_i u)= A(u)+\int\sum_i|\nabla\chi_i|^2 u^2.
\end{equation}
By \eqref{eq:3.13},
$$
 \|u\|_2^2=\sum_i\|\chi_i u\|_2^2\le Ck^2.
$$
Thus \eqref{eq:3.9} yields
$$
 \int\sum_i|\nabla\chi_i|^2u^2
 \le 2\epsilon_1^2\|\chi_0u\|_2^2+C_{\epsilon_1}k^2 L^{-20}.
$$
To estimate the potential term, write
$$
 B(s)=
 \begin{cases}
 |s|^{2^*-2}&(N\ge3),\\
 |s|^2e^{s^2}&(N=2).
 \end{cases}
$$
By \eqref{eq:2.3} and \eqref{eq:2.6},
$g(s)s\le-ls^2+Cs^2 B(s)$. Integration yields
$$
 G(tu)-G(u)\ge(1-t^2)u^2\bigl(l/2-C B(u)\bigr)
 \qquad(0\le t\le1).
$$
Take $t=\chi_P$ on $B_{2L}(P)$ and $t=0$ elsewhere, so that
$1-t^2=\chi_0^2$.

Partition $\R^N$ into unit cubes. Each cube $Q$ meeting
$\operatorname{supp}\chi_0$ intersects at most one $B_{2L}(P)$,
and then $\operatorname{dist}(Q,P)\ge L-\sqrt N$.
By \eqref{eq:3.9}, \eqref{eq:3.13} and compactness of
$\mathcal K_+\cup\mathcal K_-$,
$$
 \|u\|_{H^1(Q)}
 =\Big\|\chi_0(\chi_0u)+\sum_P\chi_P(\chi_Pu)\Big\|_{H^1(Q)}
 \le C\epsilon+o(1).
$$
Set $q=N/2$ for $N\ge3$ and $q=2$ for $N=2$.
For such cubes, the Sobolev inequality and \eqref{eq:2.7} yield
$$
 \|B(u)\|_{L^q(Q)}\le
 \begin{cases}
 C\|u\|_{H^1(Q)}^{2^*-2}&(N\ge3),\\
 C\|u\|_{H^1(Q)}^2&(N=2).
 \end{cases}
$$
In dimension two we use a bounded extension from $H^1(Q)$
to $H^1(\R^2)$ and apply \eqref{eq:2.7} with $\alpha=2$
and $K=1$. Hence
$$
 \int B(u)|\chi_0u|^2
 \le C\sup_Q\|B(u)\|_{L^q(Q)}
       \sum_Q\|\chi_0u\|_{H^1(Q)}^2,
$$
where the supremum and sum are over these cubes. Taking
$\epsilon_1$ and $\epsilon$ sufficiently small, we obtain
\begin{equation}\label{eq:3.17}
 J(u)\ge\sum_P J(v_P)+c\|\chi_0u\|_{H^1}^2-Ck^2L^{-20}.
\end{equation}
Combining \eqref{eq:3.10}--\eqref{eq:3.12} with \eqref{eq:3.17},
we find
$$
 \sum_P\mathcal D_P+c\|\chi_0u\|_{H^1}^2
 \le J(u)-\mathcal E+Ck^2(\delta_k^2+L^{-20}).
$$
Since $L=c_*T_1$, \eqref{eq:3.2} implies
$k^2L^{-20}=o(\varepsilon_k)$. This proves \eqref{eq:3.14}
and the lower bound on $J(u)$.

If the maximum distance does not tend to zero, we may
choose a sequence of pairs and centers $P=P(k)$ such that,
along a subsequence, $\sigma_P$ is fixed and
$$
 v_k:=\sigma_Pv_P,\qquad
 \liminf_{k\to\infty}\operatorname{dist}_{H^1}
 (v_k,\mathcal K_{\sigma_P})>0.
$$
By \eqref{eq:3.11}--\eqref{eq:3.14},
$J(v_P)\to a_P/N$ and $\mathcal H(v_P)\to0$.
Lemma~\ref{lem:2.5} therefore yields, along a subsequence,
$$
 v_k\to W(\cdot-y)\quad\text{in }H^1(\R^N)
 \qquad(W\in\mathcal K_{\sigma_P},\ y\in\R^N).
$$
For $\rho$ as chosen after \eqref{eq:3.8},
$$
 \inf_{\substack{V,W\in\mathcal K_{\sigma_P}\\ |z|\ge\rho}}
 \|V-W(\cdot-z)\|_{H^1}>0.
$$
For bounded $z$ this follows from compactness and uniqueness
of the center of radial symmetry. For $|z|\to\infty$, use
compactness and $W(\cdot-z)\rightharpoonup0$ in $H^1$.
Thus $|y|<\rho$ by \eqref{eq:3.13} for small $\epsilon$.
By Lemma~\ref{lem:3.3}(i),
$$
 \tfrac c2|y|\le|M_W(y)|
 =\lim_{k\to\infty}\left|\int v_k\nabla\eta\right|=0,
$$
a contradiction.

Finally, let $s_P=s(v_P)$ be as in Lemma~\ref{lem:2.5}.
By \eqref{eq:2.20} and \eqref{eq:2.22},
$$
 |s_P|^2+A((\sigma_Pv_P)^-)\le C\mathcal D_P,\qquad
 0\le A((v_P)_{s_P})-a_P\le N\mathcal D_P.
$$
Changing variables under $\varphi_{s_P}$ yields
$$
 \big|A(v_P)-A((v_P)_{s_P})\big|\le C|s_P|A(v_P)\le C|s_P|.
$$
By \eqref{eq:3.14} and the Cauchy--Schwarz inequality,
$$
 \sum_P|s_P|\le Ck\left(\sum_P\mathcal D_P\right)^{1/2}
 =O(k^{-3}).
$$
This proves \eqref{eq:3.15}.
\end{proof}

For the deformation in Section~\ref{subsec:5.2}, we need
to prescribe the positions of the centers and the values of
$\mathcal H_P$ simultaneously. Let $\xi$ vary in \eqref{eq:3.4}.
For the $m+2$ representatives in \eqref{eq:3.7}, choose
$\alpha_P\in[-\delta_k,\delta_k]$ independently and set
$\alpha_Q=\alpha_P$ for $Q\in\mathcal O_P$.

\begin{Lem}\label{lem:3.5}
For all sufficiently large $k$, there is a continuous map
$(\xi,(\alpha_P)_P)\mapsto u\in X$ satisfying \eqref{eq:3.7},
\eqref{eq:3.13} and
$$
 \mathcal H_P(u)=\alpha_P\qquad\text{for every center }P.
$$
Moreover,
\begin{equation}\label{eq:3.18}
 J(u)\le\mathcal E+Ck^2e^{-cL}<\mathcal E+\varepsilon_k.
\end{equation}
\end{Lem}

\begin{proof}
With $W_\pm$ as in Section~\ref{subsec:2.2}, set
$W_P=\sigma_P W_{\sigma_P}$. By \eqref{eq:2.18} and
\eqref{eq:2.21}, there exists a unique small $t_P$ such that
$$
 \mathcal H((W_P)_{t_P})=\alpha_P,\qquad
 |t_P|\le C\delta_k.
$$
Here $(W_P)_t=W_P\circ\varphi_{-t}$ and $t_P$ depends
continuously on $\alpha_P$. Since $\mathcal H(W_P)=0$
and $\mathcal Q((W_P)_t)<0$ for small $|t|$,
$$
 J((W_P)_{t_P})\le J(W_P)=a_P/N.
$$
Let $\omega$ be a smooth radial cutoff equal to one on
$B_{1/4}$ and zero outside $B_{1/3}$. Set
$$
 u(x)=\sum_P\omega\bigl((x-P)/L\bigr)(W_P)_{t_P}(x-P).
$$
The summands have disjoint supports and are radial about
their respective centers. Since the choice of $t_P$ is
constant on each orbit, $u\in X$ and \eqref{eq:3.7} holds.
Continuity follows from that of translations and the
deformations in $H^1$. For large $k$,
$$
 \mathcal H_P(u)=\mathcal H((W_P)_{t_P})=\alpha_P,
 \qquad \chi_0u=0.
$$
Indeed, $B_{L/4}$ contains $\operatorname{supp}Z$. Outside this
ball $(W_P)_{t_P}=W_P$. By \eqref{eq:2.10} and $t_P\to0$,
$$
 \max_P\|v_P-W_P\|_{H^1}\to0,\qquad
 J(v_P)\le a_P/N+Ce^{-cL}.
$$
Thus \eqref{eq:3.13} holds, and summation yields \eqref{eq:3.18}.
\end{proof}

\subsection{Variations at fixed centers}\label{subsec:3.3}

Let $(u,\xi)$ satisfy the hypotheses of Lemma~\ref{lem:3.4}.
Write $h_P=\partial_{e_P}\eta_P$. With $\xi$ fixed, a variation
$v\in X$ preserves \eqref{eq:3.7} if and only if
\begin{equation}\label{eq:3.19}
 \int v h_P=0\qquad\text{for every center }P.
\end{equation}
The variations that also preserve the values of $\mathcal H_P$
to first order form the subspace
$$
 Y(u,\xi)=\left\{v\in X:\int v h_P=\mathcal H_P'(u)v=0
                    \quad\text{for every }P\right\}.
$$
A face of a box is \emph{active} at a point if it contains that point.
For the deformation in Section~\ref{sec:5} we need a descent
direction pointing strictly outwards on every active face of
\eqref{eq:3.12}.

\begin{Lem}\label{lem:3.6}
Suppose that at least one face of \eqref{eq:3.12} is active.
For all sufficiently large $k$, there exists $v\in X$
satisfying \eqref{eq:3.19} such that $J'(u)v<0$ and
$$
 \mathcal H_P(u)\mathcal H_P'(u)v>0
 \qquad\text{whenever }|\mathcal H_P(u)|=\delta_k.
$$
\end{Lem}

\begin{proof}
By Lemma~\ref{lem:3.4}, we can choose
$W_P\in\sigma_P\mathcal K_{\sigma_P}$, constant on each orbit,
such that
$$
 \max_P\|v_P-W_P\|_{H^1}=o(1).
$$
For each $P$, put
$$
 \psi_P(x)=-Z(x-P)\cdot\nabla W_P(x-P).
$$
The functions $\psi_P$ are radial about $P$ and supported in
$B_R(P)$. Their $H^1$ norms are uniformly bounded by
Lemma~\ref{lem:2.2} and interior elliptic estimates.
Since $h_P$ is supported in $\overline B_{2R}(P)\setminus B_R(P)$,
\eqref{eq:2.17} and \eqref{eq:2.18} imply
\begin{equation}\label{eq:3.20}
 \begin{aligned}
 \mathcal H_P'(u)\psi_P&=\mathcal Q(W_P)+o(1)\le-c,\\
 \mathcal H_P'(u)h_P&=\int\psi_P h_P=0,\qquad \int h_P^2\ge c.
 \end{aligned}
\end{equation}
The error is uniform by compactness of $\mathcal K_+\cup\mathcal K_-$
and continuity of $\mathcal H'$. Set
$$
 w=\sum_{P:\,|\mathcal H_P(u)|=\delta_k}
       \frac{\mathcal H_P(u)}{\mathcal H_P'(u)\psi_P}\,\psi_P.
$$
Then $w\in X$ satisfies \eqref{eq:3.19}, and
$$
 \mathcal H_P'(u)w=
 \begin{cases}
 \mathcal H_P(u)&\text{if }|\mathcal H_P(u)|=\delta_k,\\
 0&\text{otherwise}.
 \end{cases}
$$
If $J'(u)$ does not vanish on $Y(u,\xi)$, we can add to $w$
a suitable multiple of a vector in $Y(u,\xi)$ to obtain $v$.

Suppose now that $J'(u)$ vanishes on $Y(u,\xi)$.
Representing $J'(u)|_X$ by the defining functionals of
$Y(u,\xi)$ and averaging over $D_k\times O(N-2)$ as in
\cite{Palais}, we obtain
\begin{equation}\label{eq:3.21}
 J'(u)-\sum_P\lambda_P\mathcal H_P'(u)
 =\sum_P\gamma_P h_P\quad\text{in }H^{-1}(\R^N),
\end{equation}
where the multipliers are constant on each orbit.
Since $J'(W_P)=0$ and $\chi_P=1$ on $B_{2R}(P)$, we have
$$
 \max_P\bigl(|J'(u)\psi_P|+|J'(u)h_P|\bigr)=o(1).
$$
Testing \eqref{eq:3.21} with $\psi_P$ and $h_P$, we infer
from \eqref{eq:3.20} that
$$
 \max_P\bigl(|\lambda_P|+|\gamma_P|\bigr)=o(1).
$$

To determine the sign of $\lambda_P$, we use the same
deformation as in Lemma~\ref{lem:2.4}. First, set
$$
 \mathsf M=(\operatorname{div}Z)I-DZ-DZ^{\mathsf T},\qquad
 \mathsf A=I-\sum_P\lambda_P\mathsf M(\cdot-P).
$$
By \eqref{eq:2.17}, equation \eqref{eq:3.21} reads
\begin{equation}\label{eq:3.22}
 -\operatorname{div}(\mathsf A\nabla u)
 =\left(1-\sum_P\lambda_P(\operatorname{div}Z)(\cdot-P)\right)g(u)
  +\sum_P\gamma_P h_P .
\end{equation}
Since the supports of the translated vector fields are
disjoint, $\mathsf A$ is smooth and $\mathsf A\ge I/2$
for large $k$. For $N=2$, $g(u)\in L^2$ by \eqref{eq:2.7}
and the estimate following it. For $N\ge3$, the proof of
Lemma~\ref{lem:2.2} applies to \eqref{eq:3.22}. Indeed, the
same test function yields the estimate for $\eta\nabla w$
by uniform ellipticity, since
$u\mathsf A\nabla u\cdot\nabla v_L\ge0$ in that proof.
Thus $g(u)\in L^2_{\rm loc}$ in both cases and
$u\in H^2_{\rm loc}$ by interior regularity \cite{GT}.

We may now test \eqref{eq:3.21} with $-Z(\cdot-P)\cdot\nabla u$.
Its support is disjoint from those of all $h_Q$ and of
$Z(\cdot-Q)$ for $Q\ne P$. By the identities following
\eqref{eq:2.17},
\begin{equation}\label{eq:3.23}
 \mathcal H_P(u)=\lambda_P\mathcal Q(v_P).
\end{equation}
Since $\mathcal Q(v_P)\le-c$ by \eqref{eq:2.21},
\eqref{eq:3.21} and \eqref{eq:3.23} yield
$$
 J'(u)w=\sum_{P:\,|\mathcal H_P(u)|=\delta_k}
       \frac{\mathcal H_P(u)^2}{\mathcal Q(v_P)}<0.
$$
Hence we may take $v=w$.
\end{proof}

If $J'(u)v=0$ for every $v\in X$ satisfying \eqref{eq:3.19},
the same averaging argument yields the \emph{projected equation}
\begin{equation}\label{eq:3.24}
 -\Delta u-g(u)=\sum_P\gamma_P\partial_{e_P}\eta_P.
\end{equation}
Testing with $h_P$ as above, we obtain
$\max_P|\gamma_P|=o(1)$. In particular, the right-hand side
is uniformly bounded.
Since $u=\chi_0(\chi_0u)+\sum_P\chi_P(\chi_Pu)$ and each
unit ball meets at most one $\operatorname{supp}\chi_P$,
\eqref{eq:3.9} and \eqref{eq:3.13} yield
$$
 \sup_{x\in\R^N}\|u\|_{H^1(B_1(x))}\le C.
$$
Lemma~\ref{lem:2.2} now implies that $\|u\|_\infty\le C$ and
the translates of these solutions are relatively compact in
$C^1_{\rm loc}(\R^N)$. By Lemma~\ref{lem:3.4}, if
$\min_P|x-P|\to\infty$, then
$$
 \|u\|_{L^2(B_1(x))}\to0,\qquad u(x)\to0.
$$
Outside balls of a fixed large radius about the centers,
$|u|\le\delta_0$ and $-\Delta u=g(u)$. There the coefficient
$-g(u)/u$, set equal to $l$ at zeros of $u$, is at least $l$
by \eqref{eq:2.3}. Hence $e^{-c|x-P|}$ is a supersolution
of the resulting linear equation for $0<c<\sqrt l$.
For fixed $k$, $u(x)\to0$ as
$|x|\to\infty$ since $u\in L^2$ is uniformly continuous.
Comparison for $\pm u$ and interior estimates
\cite[Chapter~9]{GT} yield
\begin{equation}\label{eq:3.25}
 |u(x)|+|\nabla u(x)|\le C\sum_P e^{-c|x-P|}.
\end{equation}
The balls $B_1(P)$ are disjoint, so
$$
 \sum_P e^{-c|x-P|/2}\le C\int e^{-c|x-y|/2}\,dy\le C'.
$$
Thus the right side of \eqref{eq:3.25} is bounded by
$Ce^{-(c/2)\min_P|x-P|}$.
By Lemmas~\ref{lem:2.2} and~\ref{lem:3.4}, every sequence of
centers has a subsequence with fixed sign $\sigma_P$ along which
\begin{equation}\label{eq:3.26}
 \sigma_P u(P+\cdot)\to W
 \quad\text{in }C^1_{\rm loc}(\R^N),\qquad
 W\in\mathcal K_{\sigma_P}.
\end{equation}

\section{Interaction estimates}\label{sec:4}

Throughout this section, $u$ solves \eqref{eq:3.24} and satisfies
the hypotheses of Lemma~\ref{lem:3.4}. We estimate the interaction
of two neighboring peaks without assuming any rate of convergence
in \eqref{eq:3.26}.

For each center $P$, choose $w_P\in\mathcal K_{\sigma_P}$ such that
$$
 \begin{aligned}
 \|\sigma_P(\chi_Pu)(P+\cdot)-w_P\|_{H^1}=\operatorname{dist}_{H^1}
 \bigl(\sigma_P(\chi_Pu)(P+\cdot),\mathcal K_{\sigma_P}\bigr).
 \end{aligned}
$$
Such a choice is possible by the compactness of
$\mathcal K_{\sigma_P}$. By Lemma~\ref{lem:3.4}, the distance
tends to zero uniformly in $P$. Since $\chi_P=1$ on $B_L(P)$
and $L\to\infty$, Lemma~\ref{lem:2.2} and \eqref{eq:3.26} imply
$$
 \sup_P\|\sigma_Pu(P+\cdot)-w_P\|_{C^1(\overline B_D)}\to0
 \qquad\text{for every fixed }D>0.
$$
We use $w_P$ only to estimate $u$ for a given configuration.

Choose $R'$ so large that
$$
 \operatorname{supp}\eta\subset B_{R'},\quad
 R'>\max\{R_+(-\log b_0),R_-(-\log b_0)\}.
$$
By \eqref{eq:2.13},
\begin{equation}\label{eq:4.1}
 c W_{\sigma_P}(r)\le w_P(r)\le C W_{\sigma_P}(r)
 \qquad(r\ge R').
\end{equation}

\subsection{Pointwise estimates and rescaling}\label{subsec:4.1}

To refine \eqref{eq:3.25}, we estimate $u^+$ and $u^-$ separately.
Set
$$
 r_\pm(x)=\min_{\sigma_P=\pm1}|x-P|.
$$

\begin{Lem}\label{lem:4.1}
There exist $R,C>0$ such that, for all sufficiently large $k$,
if $\min\{r_+,r_-\}\ge R$, then
\begin{equation}\label{eq:4.2}
 |u(x)|+|\nabla u(x)|
 \le C\bigl(W_+(r_+)+W_-(r_-)+e^{-3T}\bigr).
\end{equation}
Moreover,
\begin{equation}\label{eq:4.3}
 u^\pm(x)\le C\bigl(W_\pm(r_\pm)+e^{-3T}\bigr)
 \qquad(r_\pm\ge R).
\end{equation}
\end{Lem}

\begin{proof}
Fix $R_1>R'$ sufficiently large. By \eqref{eq:3.26},
$u<0$ on $\{r_-\le R_1\}$ for large $k$. Thus in
$D=\{u>0,\ r_+>R_1\}$, \eqref{eq:3.25} and \eqref{eq:3.24} imply
$$
 -\Delta u=g_+(u),\qquad 0<u<W_+(R').
$$
On $\partial D$ either $u=0$ or $r_+=R_1$. Applying
Lemma~\ref{lem:2.3} with $w=W_+$ and the positive centers,
we obtain
$$
 h(W_+^{-1}(u))\le C\sum_{\sigma_P=1} h(|x-P|)
 \qquad\text{in }D,
$$
where we may take $C=h(R')/h(R_1)$.

Set $s=\min\{r_+,R_+(3T)\}$. By \eqref{eq:2.16} and
Lemma~\ref{lem:3.2}(i)--(ii), $s\le CT$ and distinct centers
are at least $cT$ apart. Hence at most $C$ centers lie in
$B_{s+T}(x)$, and the sum above is bounded by
$$
 Ch(s)+Ck^2h(s+T)\le C'h(s).
$$
As in the proof of \eqref{eq:2.13}, we obtain
$u\le C W_+(s)$ in $D$. Since $W_+(R_+(3T))=e^{-3T}$, we
obtain \eqref{eq:4.3} for $u^+$, and the same argument with
$-u$ and $g_-$ yields the estimate for $u^-$.

If $\min\{r_+,r_-\}\ge R_1+1$, interior estimates
\cite[Chapter~9]{GT} yield $|\nabla u(x)|\le C\sup_{B_1(x)}|u|$
by \eqref{eq:2.3} and \eqref{eq:3.24}. Since $r_\pm$ are
$1$-Lipschitz, \eqref{eq:2.14} and the two estimates just
proved imply \eqref{eq:4.2} with $R=R_1+1$.
\end{proof}

We next study the limits of $u$ and $w_P$ after rescaling
far from the centers. Since $(g_1)$ does not ensure pointwise
convergence of the rescaled nonlinearities, we work with their
primitives. Let $a_i\to0^+$ and set
$$
 f_i(t)=-\frac{g(a_i t)}{a_i},\qquad
 F_i(t)=\int_0^t f_i(s)\,ds=-\frac{G(a_i t)}{a_i^2}.
$$
By \eqref{eq:2.3}, $l\le f_i(s)/s\le M$ for $0<|s|\le\delta_0/a_i$.
Thus, along a subsequence,
$$
 F_i\to F\quad\text{locally uniformly on }\R,\qquad
 F\in W^{1,\infty}_{\rm loc}(\R).
$$
For fixed $0\le s<t$ and all sufficiently large $i$, we have
$l\tau\le\pm f_i(\pm\tau)\le M\tau$ on $[s,t]$.
Integrating and letting $i\to\infty$, we obtain
$$
 \frac l2(t^2-s^2)\le F(\pm t)-F(\pm s)
 \le\frac M2(t^2-s^2).
$$
Set
$$
 f(s):=
 \begin{cases}
  F'(s),&\text{if }F'(s)\text{ exists},\\[3pt]
  ls,&\text{otherwise}.
 \end{cases}
$$
Then $f$ is Borel measurable and
\begin{equation}\label{eq:4.4}
 F(0)=f(0)=0,\qquad f=F'\ \text{a.e.},\qquad
 l\le\frac{f(s)}s\le M\quad(s\ne0).
\end{equation}

\begin{Lem}\phantomsection\label{lem:4.2}
\begin{itemize}
\item[{\rm (i)}] Let $(Y_i)$ be a locally uniformly bounded sequence
of solutions of
$$
 \Delta Y_i=f_i(Y_i)\quad\text{in }B_{R_i},\qquad R_i\to\infty.
$$
Then, along a subsequence,
$$
 Y_i\to Y\quad\text{in }C^1_{\rm loc}(\R^N),
$$
where $Y\in W^{2,q}_{\rm loc}(\R^N)$ for every $1<q<\infty$ and
\begin{equation}\label{eq:4.5}
 \Delta Y=f(Y)\quad\text{a.e. in }\R^N.
\end{equation}
The same conclusion holds for any locally uniformly bounded
sequence of translates of $Y$.

\item[{\rm (ii)}] Let $u_i$ solve \eqref{eq:2.11} with
$0<u_i\le\delta_0$ on $[R,\infty)$.
Suppose that
$$
 r_i\to\infty,\qquad \frac{u_i(r_i)}{a_i}\to U_0>0.
$$
Write $x=(x_1,x')\in\R\times\R^{N-1}$ and
$e=(1,0,\ldots,0)$. Then, along a subsequence,
$$
 \frac{u_i(|r_i e+x|)}{a_i}\to U(x_1)
 \quad\text{in }C^1_{\rm loc}(\R^N),
$$
where $U$ is a positive solution of
\begin{equation}\label{eq:4.6}
 U'=-p(\pm U),\qquad U(0)=U_0,\qquad p(s)=\sqrt{2F(s)}.
\end{equation}
The sign in $p(\pm U)$ agrees with that in $g_{\pm}$.
\end{itemize}
\end{Lem}

\begin{proof}
For (i), fix $R>0$. By the local uniform bound on $Y_i$
and \eqref{eq:2.3}, for all sufficiently large $i$ we have
\begin{equation}\label{eq:4.7}
 |\Delta Y_i|\le M|Y_i|,\qquad
 Y_i\Delta Y_i\ge lY_i^2\quad\text{in }B_R.
\end{equation}
By the interior estimates \cite[Theorem~9.11]{GT} and the
Sobolev embedding theorem, we may pass to a subsequence such that
$$
 \begin{gathered}
  Y_i\rightharpoonup Y\ \ \text{in }W^{2,q}_{\rm loc}(\R^N)
  \quad(1<q<\infty),\\[4pt]
  Y_i\to Y\quad\text{in }C^1_{\rm loc}(\R^N).
 \end{gathered}
$$

To prove \eqref{eq:4.5}, we use the identity
$$
 (\Delta Y_i)\nabla Y_i=f_i(Y_i)\nabla Y_i=\nabla F_i(Y_i).
$$
Since $F_i(Y_i)\to F(Y)$ locally uniformly, we can pass to
the limit in the sense of distributions to obtain
$$
 (\Delta Y)\nabla Y=\nabla F(Y).
$$
Let $E$ be the set of points where $F$ is not differentiable.
Since $F$ is locally Lipschitz, $E$ has measure zero.
By the coarea formula \cite[Chapter~3]{EG},
$$
 \int_{\{Y\in E\}}|\nabla Y|\,dx=0.
$$
Thus the chain rule yields
\begin{equation}\label{eq:4.8}
 (\Delta Y)\nabla Y=\nabla F(Y)=f(Y)\nabla Y\quad\text{a.e. in }\R^N.
\end{equation}
This proves \eqref{eq:4.5} on $\{\nabla Y\ne0\}$.

It remains to consider $\{\nabla Y=0\}$. The gradient of a
Sobolev function is zero almost everywhere on each of its
level sets \cite[Chapter~4]{EG}. Applying this fact to each
first derivative of $Y$, we obtain
$$
 D^2Y=0\quad\text{a.e. on }\{\nabla Y=0\}.
$$
For any nonnegative $\varphi\in C_c^\infty(\R^N)$, we choose $R$
so that $\operatorname{supp}\varphi\subset B_R$. By \eqref{eq:4.7},
$$
 \int\varphi Y\Delta Y
 =\lim_{i\to\infty}\int\varphi Y_i\Delta Y_i
 \ge l\int\varphi Y^2.
$$
Thus $Y\Delta Y\ge lY^2$ a.e., so $Y=0$ a.e. on
$\{\nabla Y=0\}$. Since $f(0)=0$,
\eqref{eq:4.5} holds there as well.
By \eqref{eq:4.4} and \eqref{eq:4.8}, the same argument
applies to translates of $Y$ with $F_i=F$ and $f_i=f$.

For (ii), set
$$
 V_i(x_1)=\frac{u_i(r_i+x_1)}{a_i}\qquad(x_1>R-r_i).
$$
By \eqref{eq:2.10},
\begin{equation}\label{eq:4.9}
 c\le-\frac{V_i'}{V_i}\le C,\qquad 0<V_i''\le C V_i.
\end{equation}
Integrating the first inequality in \eqref{eq:4.9} between $0$
and $x_1$, we obtain
$$
 e^{-C|x_1|}\le\frac{V_i(x_1)}{V_i(0)}\le e^{C|x_1|}.
$$
Since $V_i(0)\to U_0>0$, the Arzel\`a--Ascoli theorem yields,
along a subsequence,
$$
 V_i\to U>0\quad\text{in }C^1_{\rm loc}(\R),\qquad U(0)=U_0.
$$
Since
$$
 |r_i e+x|-r_i
 =\sqrt{(r_i+x_1)^2+|x'|^2}-r_i
 \to x_1\quad\text{in }C^1_{\rm loc}(\R^N),
$$
we conclude that
$$
 \frac{u_i(|r_i e+x|)}{a_i}
 =V_i(|r_i e+x|-r_i)\to U(x_1)
 \quad\text{in }C^1_{\rm loc}(\R^N).
$$

It remains to prove \eqref{eq:4.6}. By \eqref{eq:2.11},
$$
 V_i''+\frac{N-1}{r_i+x_1}V_i'=\pm f_i(\pm V_i).
$$
Multiplying by $2V_i'$ and integrating from $x_1$ to $\infty$,
we obtain
\begin{equation}\label{eq:4.10}
 V_i'(x_1)^2-2F_i(\pm V_i(x_1))
 =2(N-1)\int_{x_1}^\infty\frac{V_i'(s)^2}{r_i+s}\,ds.
\end{equation}
By \eqref{eq:4.9}, $0<-V_i'\le C V_i$. Hence
$$
 \int_{x_1}^\infty\frac{V_i'(s)^2}{r_i+s}\,ds
 \le\frac{C}{r_i+x_1}\int_{x_1}^\infty V_i(s)(-V_i'(s))\,ds
 =\frac{C V_i(x_1)^2}{2(r_i+x_1)}\to0.
$$
Since $V_i\to U$ in $C^1_{\rm loc}(\R)$ and $F_i\to F$ locally
uniformly, we can now pass to the limit in \eqref{eq:4.10}.
Recalling that $V_i'<0$, we obtain
$$
 (U')^2=2F(\pm U),\qquad U'\le0.
$$
This proves \eqref{eq:4.6}.
\end{proof}

\subsection{Comparison with radial solutions}\label{subsec:4.2}

We first locate the surface on which the comparison functions
of two neighboring peaks agree. For each center $P$, set
$$
 W_P^0(r):=\min\{b_0,W_{\sigma_P}(r)\},\qquad
 R_P^0(T):=R_{\sigma_P}(T).
$$
Then, by \eqref{eq:2.15},
$$
 W_P^0(R_P^0(T))=e^{-T}.
$$

Fix an edge $PQ$ of length $d=|P-Q|$.
By Lemma~\ref{lem:3.2}(i),
$$
 d=R_P^0(T)+R_Q^0(T)+O(\log k).
$$
By the lower bound on $R_{\pm}'$ in \eqref{eq:2.16},
there is a unique $T_e$ such that
\begin{equation}\label{eq:4.11}
 R_P^0(T_e)+R_Q^0(T_e)=d,\qquad T_e=T+O(\log k).
\end{equation}
For $x\in\R^N$, we use the coordinates $(t,\rho)$ defined by
\begin{equation}\label{eq:4.12}
 x=P+\bigl(R_P^0(T_e)+t\bigr)e+\rho,\qquad
 e=e_{PQ}=\frac{Q-P}{d},\qquad \rho\in e^\perp.
\end{equation}
By \eqref{eq:4.11}, both comparison functions equal
$e^{-T_e}$ at $(t,\rho)=(0,0)$.

\begin{Lem}\label{lem:4.3}
Fix $A>0$. For all sufficiently large $k$, the equation
$$
 W_P^0(|x-P|)=W_Q^0(|x-Q|)
$$
defines a unique graph $t=\tau(\rho)$ in the cylinder
$$
 -R_P^0(T_e)<t<R_Q^0(T_e),\qquad |\rho|\le A\sqrt{T\log T}.
$$
On this graph, define $U(\rho)$ by
$$
 W_P^0(|x-P|)=W_Q^0(|x-Q|)=e^{-U(\rho)}.
$$
Then $U$ and $\tau$ are of class $C^2$ and satisfy
\begin{equation}\label{eq:4.13}
 c\frac{|\rho|^2}{T}\le U(\rho)-T_e\le C\frac{|\rho|^2}{T},
 \qquad |\tau(\rho)|\le C\frac{|\rho|^2}{T},
\end{equation}
\begin{equation}\label{eq:4.14}
 |\nabla U(\rho)|+|\nabla\tau(\rho)|\le C\frac{|\rho|}{T}.
\end{equation}
If $\sigma_P=\sigma_Q$, then $\tau\equiv0$.
\end{Lem}

\begin{proof}
For fixed $\rho$, the function
$$
 f(t,\rho)=\log W_Q^0(|x-Q|)-\log W_P^0(|x-P|)
$$
is strictly increasing in $t$ in the stated cylinder. Indeed,
the distances from $P$ and $Q$ vary in opposite directions
and cannot both lie in the constant parts of the two functions,
since $d>2R'$. At $t=0$, for $S=P,Q$ we have
$$
 0\le |x-S|-R_S^0(T_e)
 =\frac{|\rho|^2}{|x-S|+R_S^0(T_e)}
 \le C\frac{|\rho|^2}{T}.
$$
Thus $|f(0,\rho)|\le C|\rho|^2/T$ by \eqref{eq:2.10}.
For $|t|\le c_0T$ with $c_0>0$ small, both distances are
between $cT$ and $CT$. Differentiation using \eqref{eq:2.10}
and \eqref{eq:4.12} yields
$$
 f_t\ge c,\qquad |\nabla_\rho f|\le C|\rho|/T.
$$
Hence $f$ has a unique zero $\tau(\rho)$, with the bounds
in \eqref{eq:4.13} and \eqref{eq:4.14} for $\tau$.
The implicit function theorem yields the asserted regularity.
For peaks of the same sign $f(0,\rho)=0$.

At $z=(\tau(\rho),\rho)$ we have $|z-S|=R_S^0(U)$ for $S=P,Q$.
Projecting $z-P$ and $Q-z$ onto $e$ and using \eqref{eq:4.11},
we obtain
$$
 \sum_{S=P,Q}\bigl(R_S^0(U)-R_S^0(T_e)\bigr)
 =\sum_{S=P,Q}
 \frac{|\rho|^2}{|z-S|+\sqrt{|z-S|^2-|\rho|^2}}.
$$
The bounds on $U-T_e$ follow from \eqref{eq:2.16}.
Differentiating $R_P^0(U)=|z-P|$ yields the remaining
estimate in \eqref{eq:4.14}.
\end{proof}

Fix $A>0$ and $z=(\tau(\rho),\rho)$ with $|\rho|\le A\sqrt{T\log T}$.
To compare $u$ with $w_P$ as we move from $z$ toward $P$,
we use the function
\begin{equation}\label{eq:4.15}
 \mu_{P,z}(x)=|z-P|-|x-P|-T^{-1/4}\sqrt{1+|x-z|^2}.
\end{equation}
The last term allows us to control the distances from all
other centers by a single inequality.

\begin{Lem}\label{lem:4.4}
Uniformly in $PQ$ and $z$, we have
\begin{equation}\label{eq:4.16}
 \nabla\mu_{P,z}(x)=-\frac{x-P}{|x-P|}+O(T^{-1/4})
 \qquad(x\ne P).
\end{equation}
For all sufficiently large $k$ and $U=U(\rho)$,
\begin{equation}\label{eq:4.17}
 |x-S|\ge R_S^0(U)+\mu_{P,z}(x)
 \qquad(x\in\R^N,\ S\ne P)
\end{equation}
and, for some $c>0$,
\begin{equation}\label{eq:4.18}
 |z-S|\ge R_S^0(U)+cT/k\qquad(S\notin\{P,Q\}).
\end{equation}
The same estimates hold with $P$ and $Q$ interchanged.
\end{Lem}

\begin{proof}
Differentiation yields \eqref{eq:4.16}. For $S=Q$,
the convex function $f(x)=|x-P|+|x-Q|$ satisfies
$$
 |\nabla f(z)|\le C|\rho|/T\le T^{-1/4}
$$
by \eqref{eq:4.12}--\eqref{eq:4.13}. Hence
$$f(x)\ge f(z)-T^{-1/4}|x-z|,$$
which proves \eqref{eq:4.17}.

Let $S\notin\{P,Q\}$. Recall that $U=T+O(\log T)$ and that
$\log T=o(T/k)$ by \eqref{eq:3.2}.
If $S$ is not a neighbor of $P$, then \eqref{eq:3.6} and
\eqref{eq:2.16} imply
$$
 |P-S|\ge R_P^0(U)+R_S^0(U)+c\frac{T}{k}.
$$
Since $|z-P|=R_P^0(U)$, we obtain
$$
 \begin{aligned}
 |x-S|\ge |P-S|-|x-P|\ge R_S^0(U)+|z-P|-|x-P|+c\frac{T}{k}.
 \end{aligned}
$$
This proves both estimates in this case.

If $S$ is a neighbor of $P$, then by Lemma~\ref{lem:3.2},
$$
 |P-S|-|z-P|=R_S^0(U)+O(\log T),\qquad
 \angle(z-P,S-P)\ge c.
$$
The law of cosines yields
$$
 |z-S|^2\ge (|P-S|-|z-P|)^2+cT^2,
 \qquad |z-S|\ge R_S^0(U)+c'T.
$$
Thus \eqref{eq:4.18} holds. For $2|x-z|\le c'T$,
\eqref{eq:4.17} follows by the triangle inequality since
$|z-P|-|x-P|\le |x-z|$. Otherwise,
$$
 |x-S|\ge R_S^0(U)+|z-P|-|x-P|-C\log T
$$
and $C\log T\le T^{-1/4}|x-z|$ for large $k$.
\end{proof}

We now combine Lemmas~\ref{lem:4.1} and~\ref{lem:4.4} to estimate
the relative error in approximating the peak at $P$ by $w_P$.
Write $r=|x-P|$ and $\mu=\mu_{P,z}$.

\begin{Lem}\phantomsection\label{lem:4.5}
\begin{itemize}
\item[{\rm (i)}] There exist $R>R'+1$ and $L_0,C,\lambda>0$
independent of $P$, $Q$ and $z$ such that, for all sufficiently
large $k$, whenever $r\ge R$ and $\mu(x)\ge L_0$,
\begin{equation}\label{eq:4.19}
 0<\sigma_Pu(x)<w_P(R'),\qquad
 \left|\log\frac{\sigma_Pu(x)}{w_P(r)}\right|
 \le o(1)+Ce^{-\lambda\mu(x)}.
\end{equation}

\item[{\rm (ii)}] If $r=|x-P|\to\infty$ and $\mu(x)\to\infty$, then
$$
 \frac{\sigma_Pu(x+\cdot)-w_P(|x+\cdot-P|)}{w_P(r)}
 \to0\quad\text{in }C^1_{\rm loc}(\R^N).
$$
\end{itemize}
\end{Lem}

\begin{proof}
Set $v=\sigma_Pu$. For $r\ge R$ and $\mu\ge0$, with $R$ large,
we have $$r\le |z-P|=R_P^0(U)$$ and, by \eqref{eq:4.17},
$$
 |x-S|\ge R_S^0(U)+\mu\qquad(S\ne P).
$$
Thus \eqref{eq:3.24} reduces to
\begin{equation}\label{eq:4.20}
 -\Delta u=g(u)\qquad(r\ge R,\ \mu\ge0).
\end{equation}
By \eqref{eq:2.14} and \eqref{eq:4.1}, for every $S\ne P$,
$$
 W_S^0(|x-S|)\le e^{-U-c\mu}\le Ce^{-c\mu}w_P(r).
$$
Since $U=T+O(\log T)$ and $\mu\le CT$, this bound also holds
for $e^{-3T}$ after decreasing $c$. Applying \eqref{eq:4.3}
to the two signs separately, we obtain
\begin{equation}\label{eq:4.21}
 -Ce^{-c\mu}w_P(r)\le v(x)\le Cw_P(r).
\end{equation}

Increase $R$ so that $|u|<\delta_0$ and $v<w_P(R')$ in this
region. Wherever $v>0$, set
$$
 s=w_P^{-1}(v),\qquad Z=\frac{h(s)}{h(r)},
 \qquad h(s)=s^{1-N}e^{-as}
$$
with $a$, $\beta$ and $H$ as in Section~\ref{subsec:2.2}. By \eqref{eq:2.10} and
\eqref{eq:4.21}, $s\ge r-C$ and hence $Z\le C$. On fixed
annuli $R\le r\le R''$, the choice of $w_P$ and compactness
imply $$v=w_P(r)+o(1),\quad\inf w_P(r)>0.$$
Thus $v>0$ and
$Z=1+o(1)$ there.

To apply \eqref{eq:2.12} where $v$ is positive, set
$$
 \mu_0=1+\max\bigl(\{0\}\cup\{\mu(x):r\ge R,\ v(x)\le0\}\bigr).
$$
The maximum exists since $\mu(x)\to-\infty$ as $r\to\infty$.
On $\{r\ge R,\ \mu\ge\mu_0\}$ we claim that
\begin{equation}\label{eq:4.22}
 |Z-1|\le o(1)+C_0 e^{-a(\mu-\mu_0)}.
\end{equation}
This holds on $r=R$ and, for fixed $C_0$ large, on $\mu=\mu_0$.
Consider the function
$$
 B=C_0 h(r)e^{-a(\mu-\mu_0)}
  =C_0 e^{-a(|z-P|-\mu_0)}r^{1-N}
         \exp\!\left(aT^{-1/4}\sqrt{1+|x-z|^2}\right).
$$
The exponential decay in $r$ cancels. In particular,
$$
 \frac{|\nabla B|+|\Delta B|}{B}
 \le C(R^{-1}+T^{-1/4}).
$$
Taking $R$ and then $k$ large, we have
$|\nabla B|<aB$ and $\Delta B<a^2B$.

If the upper bound in \eqref{eq:4.22} fails, then
$Z-1-B/h(r)$ attains a positive maximum $b$ in the interior.
At this point $h(s)$ touches $(1+b)h(r)+B$ from below,
so $s<r$ and
$$
 \beta(s)|\nabla s|
 \le\frac{(1+b)\beta(r)h(r)+|\nabla B|}{h(s)}
 \le\beta(r)<\beta(s).
$$
Since $H$ is strictly decreasing and $H(r)>a^2$,
\eqref{eq:2.12} implies
$$
 \Delta h(s)\ge H(s)h(s)>H(r)h(s)>
 \Delta\bigl((1+b)h(r)+B\bigr),
$$
a contradiction. If the lower bound fails, let $b>0$ be
the interior maximum of $1-Z-B/h(r)$. Now $h(s)$ touches
$(1-b)h(r)-B$ from above. Thus $s>r$ and
$$
 \beta(s)|\nabla s|
 \ge\frac{(1-b)\beta(r)h(r)-|\nabla B|}{h(s)}
 \ge\beta(r)>\beta(s).
$$
It follows that
$$
 \Delta h(s)\le H(s)h(s)<H(r)h(s)<
 \Delta\bigl((1-b)h(r)-B\bigr),
$$
again a contradiction. In both cases \eqref{eq:2.12} makes
the strict inequality valid in a neighborhood of the contact
point, so the weak maximum principle applies.
Since $-h'/h\ge a$, \eqref{eq:4.22} yields
\begin{equation}\label{eq:4.23}
 \min\{|s-r|,1\}\le o(1)+Ce^{-a(\mu-\mu_0)}
 \qquad(r\ge R,\ \mu\ge\mu_0).
\end{equation}

We claim that $\mu_0$ is uniformly bounded. Otherwise,
along a sequence with $\mu_0\to\infty$ there are points $x_*$
such that
$$
 v(x_*)\le0,\qquad \mu(x_*)=\mu_0-1,\qquad r_*:=|x_*-P|\to\infty,
$$
where the last assertion follows from positivity on fixed annuli.
Fix $D>4$. On $B_{2D}(x_*)$, we have $$\mu=\mu_0+O(D)$$
by \eqref{eq:4.16}. Thus \eqref{eq:4.21} and \eqref{eq:2.10}
imply
$$
 v\ge-\epsilon_k w_P(r_*)\quad\text{on }B_{2D}(x_*),
 \qquad \epsilon_k=\epsilon_k(D)\to0^+.
$$
Set $V=v+2\epsilon_k w_P(r_*)$. By \eqref{eq:4.20} and
\eqref{eq:2.3}, $$V>0,\quad|\Delta V|\le M|v|\le MV.$$
Harnack's inequality \cite[Chapter~8]{GT} yields
$$
 \sup_{B_D(x_*)}v\le C_D V(x_*)\le 2C_D\epsilon_k w_P(r_*).
$$
On the other hand, at $y=x_*-\tfrac D2(x_*-P)/r_*$,
\eqref{eq:4.16} implies
$$
 \mu(y)-\mu_0=D/2-1+o(1).
$$
Choosing $D$ large and then $k$ large, \eqref{eq:4.23}
implies $s(y)<r_*-D/2+1$. Hence
$$
 v(y)=w_P(s(y))\ge w_P(r_*),
$$
a contradiction. This proves the claim. Taking $L_0$ sufficiently
large in \eqref{eq:4.23} and applying \eqref{eq:2.10} to
$\log w_P$ proves \eqref{eq:4.19} with $\lambda=a$.

For (ii), fix $L>0$. By \eqref{eq:4.16},
$$\inf_{B_L(x)}\mu\ge\mu(x)-2L\to\infty.$$ Hence
\eqref{eq:4.19} and \eqref{eq:2.10} imply
$$
 \sup_{|y|\le L}
 \frac{|\sigma_Pu(x+y)-w_P(|x+y-P|)|}{w_P(r)}\to0.
$$
By \eqref{eq:4.20}, \eqref{eq:2.11} and \eqref{eq:2.3},
the Laplacian of the normalized difference in (ii) is bounded
on each fixed ball. Interior $W^{2,p}$ estimates with $p>N$
and compactness in $C^1$ therefore prove (ii).
\end{proof}

\subsection{The balancing formula}\label{subsec:4.3}

We first study $u$ near the graph in Lemma~\ref{lem:4.3}.
For each outer edge $PQ$, we let $P$ denote the negative
center and $Q$ the positive center.
For $x=(\tau(\rho),\rho)$
in the coordinates of \eqref{eq:4.12}, set
$$
 S(\rho):=W_P^0(|x-P|)=W_Q^0(|x-Q|)=e^{-U(\rho)}.
$$

Fix $A>0$ and let $k=k_i\to\infty$ along the subsequence
in Lemma~\ref{lem:3.1}. For each $i$, choose any edge
$PQ$ of the polygonal configuration and a point
$$
 x_i=(\tau(\rho_i),\rho_i),\qquad |\rho_i|\le A\sqrt{T\log T}.
$$
For each $i$, take $e=e_{PQ}$ as the first coordinate vector.
In the rescaling about $x_i$, we write $x=te+\rho$ with
$\rho\in e^\perp$. The centers, the parameters and $u$ may
all depend on $i$.

Passing to a subsequence, we may assume that the chosen edges
are all of the same type (see Definition~\ref{def:3.1}).
By \eqref{eq:4.11} and \eqref{eq:4.13},
$$
 0<S(\rho_i)\le e^{-T_e}\to0.
$$
As in Section~\ref{subsec:4.1}, we may further assume that
$$
 F_i(s):=-\frac{G(S(\rho_i)s)}{S(\rho_i)^2}
 \to F(s)\quad\text{locally uniformly on }\R.
$$

\begin{Lem}\label{lem:4.6}
Along a further subsequence,
\begin{equation}\label{eq:4.24}
 \begin{aligned}
 \frac{u(x_i+x)}{S(\rho_i)}&\to Y(t,\rho),\\[5pt]
 \frac{w_P(|x_i+x-P|)}{S(\rho_i)}&\to V_-(t),\\[5pt]
 \frac{w_Q(|x_i+x-Q|)}{S(\rho_i)}&\to V_+(t)
 \end{aligned}
 \qquad\text{in }C^1_{\rm loc}(\R^N).
\end{equation}
The function $Y$ satisfies \eqref{eq:4.5} with $f$ as in
\eqref{eq:4.4}, and
$$
 \sup_{|t|\le L,\,\rho\in\R^{N-1}}(|Y|+|\nabla Y|)<\infty
 \qquad(L>0).
$$
The functions $V_\pm$ are positive, $c\le V_\pm(0)\le C$, and
\begin{equation}\label{eq:4.25}
 V_-'=-\sqrt{2F(\sigma_P V_-)},\qquad
 V_+'=\sqrt{2F(\sigma_Q V_+)}.
\end{equation}
Moreover, uniformly in $\rho\in\R^{N-1}$,
\begin{equation}\label{eq:4.26}
 \begin{aligned}
 \frac{Y(t,\rho)}{\sigma_P V_-(t)}
   &=1+O(e^{\lambda t}) &&(t\to-\infty),\\[4pt]
 \frac{Y(t,\rho)}{\sigma_Q V_+(t)}
   &=1+O(e^{-\lambda t}) &&(t\to+\infty).
 \end{aligned}
\end{equation}
\end{Lem}

\begin{proof}
Fix $L>0$. By \eqref{eq:4.18}, for $y\in B_L(x_i)$ and
$P'\notin\{P,Q\}$,
$$
 |y-P'|\ge R_{P'}^0(U(\rho_i))+cT/k-L.
$$
Thus \eqref{eq:2.14} implies
\begin{equation}\label{eq:4.27}
 \max_{P'\notin\{P,Q\}}\sup_{y\in B_L(x_i)}
 W_{P'}^0(|y-P'|)=o(S(\rho_i)).
\end{equation}
All centers are at distance at least $cT$ from this ball.
Hence $-\Delta u=g(u)$ there by \eqref{eq:3.24}.

For $x=te+\rho$ with $|x|\le L$, by \eqref{eq:2.16} and
\eqref{eq:4.12}--\eqref{eq:4.13},
$$
 \begin{aligned}
 |x_i+x-P|-|x_i-P|&=t+o(1),\\
 |x_i+x-Q|-|x_i-Q|&=-t+o(1)
 \end{aligned}
 \qquad\text{in }C^1(\overline B_L).
$$
Since $U(\rho_i)=T+O(\log T)$, we have $e^{-3T}=o(S(\rho_i))$.
Combining \eqref{eq:4.2} with \eqref{eq:4.27} and
\eqref{eq:2.14}, we obtain
\begin{equation}\label{eq:4.28}
 |u(x_i+x)|+|\nabla u(x_i+x)|
 \le Ce^{C|t|} S(\rho_i)\qquad(|x|\le L),
\end{equation}
with $C$ independent of $L$.

By \eqref{eq:4.1}, along a subsequence,
$$
 \frac{w_P(|x_i-P|)}{S(\rho_i)}\to V_-(0),\qquad
 \frac{w_Q(|x_i-Q|)}{S(\rho_i)}\to V_+(0)
$$
with $c\le V_\pm(0)\le C$.
Applying Lemma~\ref{lem:4.2} with $a_i=S(\rho_i)$, we obtain
\eqref{eq:4.24}. The distance increments above correspond
to $x_1=t$ at $P$ and $x_1=-t$ at $Q$. Thus \eqref{eq:4.25}
follows from \eqref{eq:4.6}. By \eqref{eq:4.28},
$$
 |Y|+|\nabla Y|\le Ce^{C|t|}\quad\text{in }\R^N.
$$

By the distance estimates above and \eqref{eq:4.15},
\begin{equation}\label{eq:4.29}
 \mu_{P,x_i}(x_i+x)\to-t,\qquad \mu_{Q,x_i}(x_i+x)\to t
\end{equation}
locally uniformly in $x$. Fix any $\rho\in e^\perp$ and
$t$ sufficiently negative.
By \eqref{eq:4.19}, for all large $i$,
$$
 \left|\log\frac{\sigma_Pu(x_i+x)}{w_P(|x_i+x-P|)}\right|
 \le o(1)+Ce^{-\lambda\mu_{P,x_i}(x_i+x)}.
$$
Passing to the limit by \eqref{eq:4.24} and \eqref{eq:4.29},
we obtain
$$
 \left|\log\frac{Y(t,\rho)}{\sigma_P V_-(t)}\right|\le Ce^{\lambda t}
$$
with $C$ independent of $\rho$. The same argument at $Q$ for
$t$ sufficiently large completes the proof of \eqref{eq:4.26}.
\end{proof}

To determine the sign of the interaction along $PQ$, we need
$$
 \sigma_P\sigma_Q\left(\tfrac12|\nabla Y|^2+F(Y)-Y_t^2\right)>0
 \qquad\text{in }\R^N.
$$
For peaks of the same sign, we use a two-point comparison
to prove a strict form of Modica's gradient estimate
\cite{Modica} for unbounded $Y$ and locally Lipschitz $F$.
For peaks of opposite signs, we show that $Y$ depends only on $t$.

\begin{Lem}\label{lem:4.7}
Let $Y$ be any limit in Lemma~\ref{lem:4.6}.
\begin{itemize}
\item[{\rm (i)}] If $\sigma_P=\sigma_Q$, then
$$
 \tfrac12|\nabla Y|^2<F(Y)\quad\text{in }\R^N.
$$
\item[{\rm (ii)}] If $\sigma_P=-1$ and $\sigma_Q=1$, then
$Y$ depends only on $t$, $Y_t>0$ and, for some $E>0$,
$$
 \tfrac12Y_t^2-F(Y)=E\quad\text{in }\R^N.
$$
\end{itemize}
\end{Lem}

\begin{proof}
By Lemmas~\ref{lem:4.2}(i) and~\ref{lem:4.6}, for any
sequence $(\rho_i)$ in $e^\perp$ we have, along a subsequence,
\begin{equation}\label{eq:4.30}
 Y(t,\rho+\rho_i)\to Y_*(t,\rho)
 \quad\text{in }C^1_{\rm loc}(\R^N).
\end{equation}
The limit satisfies \eqref{eq:4.5} and inherits
\eqref{eq:4.26} with the same $V_\pm$ by uniformity in $\rho$.

For (i), both peaks are positive. By \eqref{eq:4.4} and
\eqref{eq:4.25}--\eqref{eq:4.26}, $Y\to+\infty$ uniformly in
$\rho$ as $|t|\to\infty$. A minimizing sequence for $Y$ thus
lies in a strip $|t|\le L$. By \eqref{eq:4.30}, some limit
$Y_*$ attains the minimum $\alpha:=\inf_{\R^N}Y$.
Since $Y_*\not\equiv0$ and
$$
 -\Delta Y_*+a(x)Y_*=0,\qquad
 a(x)=
 \begin{cases}
  f(Y_*)/Y_*,&Y_*\ne0,\\
  l,&Y_*=0,
 \end{cases}
 \qquad l\le a(x)\le M,
$$
the strong minimum principle \cite[Theorem~9.6]{GT} yields
$\alpha>0$.

To obtain a strict gradient bound, fix $0<\delta<\alpha F(\alpha)$
and set
$$
 h(s)=\sqrt{2(F(s)-\delta/s)},\qquad
 \Phi(v)=\int_\alpha^v\frac{ds}{h(s)},\qquad Z=\Phi(Y).
$$
By \eqref{eq:4.4}, $h$ is positive and strictly increasing
on a neighborhood of $[\alpha,\infty)$, with $h(s)\ge cs$
for $s\ge\alpha$. Since $\Phi$ is locally $C^{1,1}$ there,
the chain rule as in \eqref{eq:4.8} yields, almost everywhere,
\begin{equation}\label{eq:4.31}
 \Delta Z=\left(\frac{f(Y)}{h(Y)}-B(Y)\right)(1-|\nabla Z|^2)+B(Y),
 \qquad B(s)=-\frac{\delta}{s^2 h(s)}.
\end{equation}
The coefficient of $1-|\nabla Z|^2$ is bounded, and $B$ is
negative and strictly increasing.

With $p$ as in \eqref{eq:4.6}, we have
$$
 \frac{1}{h(s)}-\frac{1}{p(s)}
 =\frac{2\delta}{s h(s)p(s)(h(s)+p(s))}=O(s^{-4})
 \qquad(s\to\infty).
$$
Thus \eqref{eq:4.25} implies that
$$\Phi(V_\pm(t))\mp t$$ has a finite limit $c_\pm$ as
$t\to\pm\infty$. By \eqref{eq:4.26} and $\Phi'(s)\le C/s$,
\begin{equation}\label{eq:4.32}
 Z(t,\rho)=\pm t+c_\pm+o(1)\qquad(t\to\pm\infty)
\end{equation}
uniformly in $\rho$.

We claim that
\begin{equation}\label{eq:4.33}
 Z(t,\rho)\ge\max\{t+c_+,-t+c_-\}.
\end{equation}
Otherwise, by \eqref{eq:4.32}, one of the functions
$Z\mp t-c_\pm$ has a negative infimum approached in a strip.
After translation as in \eqref{eq:4.30}, we may assume that
this infimum is attained, since $\Phi(Y_*)$ satisfies
\eqref{eq:4.31}--\eqref{eq:4.32} with $Y_*$ in place of $Y$.
At the minimum, $\nabla Z=\pm e$. By continuity of $\nabla Z$
and $B(Y)$, \eqref{eq:4.31} implies $\Delta Z<0$ almost
everywhere in a neighborhood of this point, contrary to the
minimum principle.

We now show that $Z$ is $1$-Lipschitz. Suppose that
$$
 \sup_{x,y\in\R^N}H(x,y)>0,\qquad
 H(x,y):=Z(x)-Z(y)-|x-y|.
$$
By \eqref{eq:4.33}, for $x=te+\rho$,
$$
 H(x,y)\le Z(x)-\max\{t+c_+,-t+c_-\}.
$$
Hence $t$ remains bounded along a maximizing sequence by
\eqref{eq:4.32}. Since $Z$ is bounded on strips and $Z\ge0$,
$|x-y|$ also remains bounded. Translating both points by the
same vector in $e^\perp$ and using \eqref{eq:4.30}, we may
therefore assume that $H$ attains a positive maximum at $(x,y)$.
Then
$$
 Y(x)>Y(y),\qquad \nabla Z(x)=\nabla Z(y)=\frac{x-y}{|x-y|}.
$$
Applying \eqref{eq:4.31} at $x+z$ and $y+z$, we obtain for
almost every $z$ near zero,
$$
 \Delta_z H(x+z,y+z)=B(Y(x))-B(Y(y))+o(1)>0.
$$
Here the terms containing $1-|\nabla Z|^2$ tend to zero by
continuity of $\nabla Z$. This contradicts the maximum principle
at $z=0$. Hence $|\nabla Z|\le1$, and
$$
 \tfrac12|\nabla Y|^2\le\tfrac12 h(Y)^2=F(Y)-\frac{\delta}{Y}<F(Y).
$$

For (ii), we compare $Y$ with a one-dimensional solution
on each strip $|t|\le L$. For $E>0$ set
$$
 \Phi_E(v)=\int_0^v\frac{ds}{\sqrt{2(F(s)+E)}}.
$$
For fixed $s_-<0<s_+$, the difference
$$
 \Phi_E(s_+)-\Phi_E(s_-)
 =\int_{s_-}^{s_+}\frac{ds}{\sqrt{2(F(s)+E)}}
$$
decreases continuously and strictly
from infinity to zero as $E$ increases from zero to infinity,
since $0\le 2F(s)\le Ms^2$. Thus for each $L>0$ there is a
unique $E_L>0$ such that
\begin{equation}\label{eq:4.34}
 \Phi_{E_L}(V_+(L))-L=\Phi_{E_L}(-V_-(-L))+L=:c_L.
\end{equation}
Set $$w_L=\Phi_{E_L}(Y)-t-c_L.$$ By \eqref{eq:4.26},
\eqref{eq:4.34} and $\Phi_E'(s)\le1/(\sqrt l\,|s|)$ for
$s\ne0$, we have for all sufficiently large $L$,
\begin{equation}\label{eq:4.35}
 \sup_{\rho\in e^\perp}|w_L(\pm L,\rho)|\le Ce^{-\lambda L}.
\end{equation}
As in \eqref{eq:4.31}, the chain rule yields
\begin{equation}\label{eq:4.36}
 \Delta w_L+\frac{f(Y)}{\sqrt{2(F(Y)+E_L)}}
 (2e+\nabla w_L)\cdot\nabla w_L=0
 \quad\text{a.e. in }\R^N.
\end{equation}
For fixed $L$, the drift is bounded on $|t|\le L$.
If $w_L$ or $-w_L$ exceeded the bound in \eqref{eq:4.35}
inside the strip, \eqref{eq:4.30} would yield a limit
attaining its maximum in the interior. By \eqref{eq:4.36}
for this limit and the strong maximum principle, it would
be constant, contradicting \eqref{eq:4.35}. Hence
$$
 \sup_{|t|\le L,\,\rho\in e^\perp}|w_L(t,\rho)|\le Ce^{-\lambda L}.
$$

Fix $a>0$ large enough that $Y(-a,0)<0<Y(a,0)$.
Subtracting the values of $w_L$ at these two points, we obtain
$$
 \Phi_{E_L}(Y(a,0))-\Phi_{E_L}(Y(-a,0))=2a+o(1)
 \qquad(L\to\infty).
$$
Since this difference is a continuous strictly decreasing
function of $E_L$ with range $(0,\infty)$, we have
$E_L\to E$ for some $E>0$. Passing to the limit in
$w_L(t,\rho)-w_L(0,0)$ now yields
$$
 \Phi_E(Y(t,\rho))=t+\Phi_E(Y(0,0)).
$$
Thus $Y$ depends only on $t$ and $Y_t=\sqrt{2(F(Y)+E)}>0$.
\end{proof}

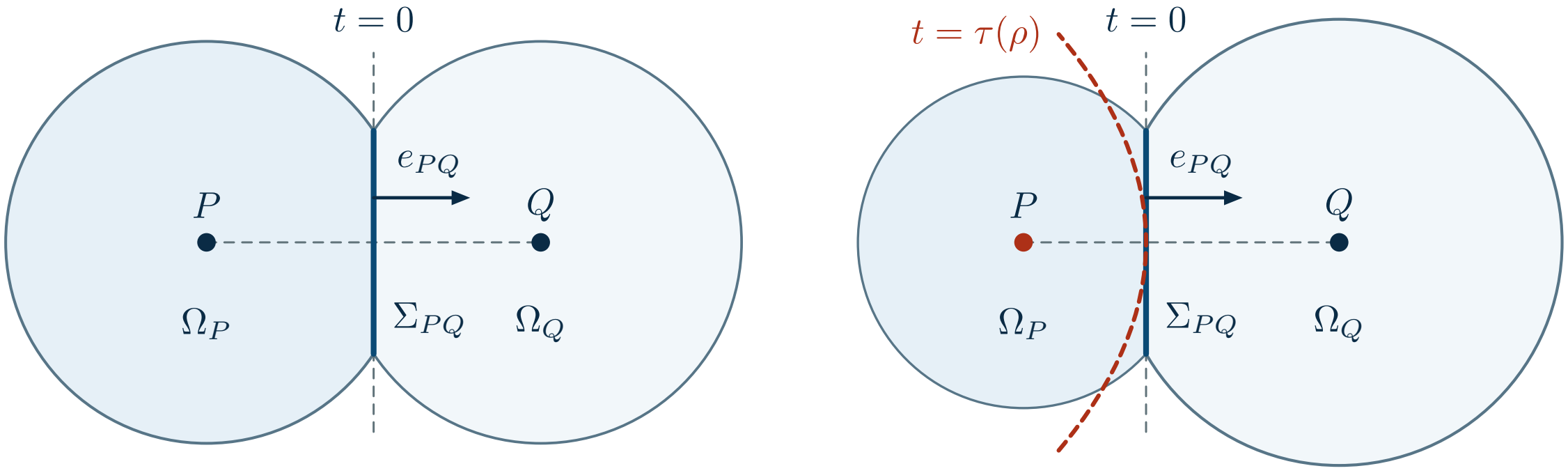
\begin{figure}[htbp]
\centering
\setlength{\unitlength}{1bp}
\small
\begin{picture}(446,162)
\newcommand{\CellPair}[4]{%
  \JLLpath{%
   .34 .46 .53 RG .7 w
   q -125 -75 125 150 re W n
   1 0 0 1 -#1 0 cm
   #3 0 0 #3 0 0 cm .014 w
   .90 .94 .97 rg 1 0 m 1 .5523 .5523 1 0 1 c
   -.5523 1 -1 .5523 -1 0 c -1 -.5523 -.5523 -1 0 -1 c
   .5523 -1 1 -.5523 1 0 c h B Q
   q 0 -75 125 150 re W n 1 0 0 1 #2 0 cm
   #4 0 0 #4 0 0 cm .013 w
   .95 .97 .98 rg 1 0 m 1 .5523 .5523 1 0 1 c
   -.5523 1 -1 .5523 -1 0 c -1 -.5523 -.5523 -1 0 -1 c
   .5523 -1 1 -.5523 1 0 c h B Q
   .38 .45 .48 RG .56 w [2.6 2.2] 0 d
   -#1 0 m #2 0 l S 0 -51 m 0 51 l S [] 0 d
   .04 .29 .46 RG 1.55 w 0 -30 m 0 30 l S
   .04 .17 .27 RG .04 .17 .27 rg .9 w
   0 12 m 23 12 l S 26 12 m 21 14 l 21 10 l h f}%
  \put(15,21){\makebox(0,0){$e_{PQ}$}}%
  \put(5,-21){\makebox(0,0)[l]{$\Sigma_{PQ}$}}%
  \put(0,60){\makebox(0,0){$t=0$}}%
  \put(-#1,10){\makebox(0,0){$P$}}%
  \put(#2,10){\makebox(0,0){$Q$}}%
  \put(-#1,-22){\makebox(0,0){$\Omega_P$}}%
  \put(#2,-22){\makebox(0,0){$\Omega_Q$}}%
  \put(#2,0){\circle*{5.3}}}%
{\color{ink}%
\put(105,89){\CellPair{45}{45}{54.083}{54.083}}%
\put(60,89){\circle*{5.3}}%
\put(313,89){\CellPair{33}{52}{44.598}{60.033}}}%
{\color{outer}%
\put(280,89){\circle*{5.3}}%
\put(313,89){\JLLpath{%
   .68 .19 .09 RG 1.15 w [3 2.1] 0 d
   -23.52 -56 m -7.84 -37.33 0 -18.67 0 0 c
   0 18.67 -7.84 37.33 -23.52 56 c S}}%
\put(285,145){\makebox(0,0)[r]{$t=\tau(\rho)$}}}%
\put(105,8){\makebox(0,0){(a) Peaks of the same sign}}%
\put(327,8){\makebox(0,0){(b) Peaks of opposite signs}}%
\end{picture}
\caption{A section through $P$ and $Q$. We integrate over the
flat face $\Sigma_{PQ}$. In (a) the comparison functions agree on the
whole face. In (b) their values agree along the dashed curve.}
\label{fig:2}
\end{figure}

We now derive the balancing formula by integrating over a
cell around each center. For each edge $PQ$, we choose the
common face of the two cells in the hyperplane $t=0$ of \eqref{eq:4.12}.
This hyperplane is tangent to the graph $t=\tau(\rho)$ at
$\rho=0$ (see Figure~\ref{fig:2}). For $N=2$ the face is a
line segment.

All outer edges have the same length $d_*$ and hence the
same value $T_*^e$ of $T_e$ in \eqref{eq:4.11}. For a large
constant $M_0$, set
$$
 \Lambda=M_0T\log T,\qquad
 D_P(x)=|x-P|^2-R_P^0(T_*^e)^2,\qquad
 s_P=\sqrt{R_P^0(T_*^e)^2+\Lambda}.
$$
We define the \emph{cell} of $P$ and its common face with the cell
of a neighbor $Q$ by
$$
 \Omega_P=\{x:D_P(x)=\min_S D_S(x)\le\Lambda\},\qquad
 \Sigma_{PQ}=\Omega_P\cap\Omega_Q.
$$
Thus $\Omega_P$ is the closed ball $\overline B_{s_P}(P)$
cut by the half-spaces $D_P\le D_S$.

By \eqref{eq:2.16} and \eqref{eq:4.11}, for every center $P$
and every edge, we have
$$
 \bigl|R_P^0(T_e)^2-R_P^0(T_*^e)^2\bigr|\le CT\log k.
$$
The same bound holds with $T$ in place of $T_e$. Hence for
$M_0$ sufficiently large and then $k$ large,
$$
 \tfrac12\Lambda\le s_P^2-R_P^0(T_e)^2\le 2\Lambda,\qquad
 s_P=R_P^0(T)+O(\log T).
$$
Since $\log T=o(T/k)$ by \eqref{eq:3.2}, \eqref{eq:3.6}
allows two balls to intersect only if their centers are neighbors.
In their intersection, the triangle inequality and the law
of cosines yield
$$
 |x-P|=R_P^0(T_e)+O(\log T),\qquad
 \angle(x-P,e_{PQ})=O(\sqrt{\log T/T}).
$$
Thus no three balls intersect by Lemma~\ref{lem:3.2}(iii).

For each edge $PQ$, we have
$$
 s_P^2-R_P^0(T_e)^2=s_Q^2-R_Q^0(T_e)^2.
$$
Indeed, if $\sigma_P=\sigma_Q$, then $R_P^0=R_Q^0$ and
$s_P=s_Q$. Otherwise both sides equal $\Lambda$.
It follows from \eqref{eq:4.12} that
$$
 D_P-D_Q=2|P-Q|t,\qquad
 \Sigma_{PQ}=\{(0,\rho):|\rho|^2\le s_P^2-R_P^0(T_e)^2\}.
$$
In particular, the outward normal to $\Omega_P$ on this
disk is $e_{PQ}$, and $|\rho|\le A\sqrt{T\log T}$ there
with $A=\sqrt{2M_0}$.

Set
$$
 \mathbb T:=\left(\tfrac12|\nabla u|^2-G(u)\right)I
 -\nabla u\otimes\nabla u,
$$
where $I$ is the $N\times N$ identity matrix and
$$
 \nabla u\otimes\nabla u
 :=\bigl(\partial_{x_i}u\,\partial_{x_j}u\bigr)_{1\le i,j\le N}.
$$
We then define
\begin{equation}\label{eq:4.37}
 F_P:=\gamma_P\int\partial_{e_P}\eta_P\,\nabla u,\qquad
 F_{PQ}:=\int_{\Sigma_{PQ}}\mathbb T e_{PQ}\,d\rho=-F_{QP}.
\end{equation}
For each edge $PQ$, let
$$
 B_{PQ}:=\sigma_P\sigma_Q\,e_{PQ}\cdot F_{PQ}=B_{QP},
 \qquad B_{\min}:=\min_{PQ}B_{PQ},
$$
where the minimum is taken over all edges.

\begin{Lem}\label{lem:4.8}
For $M_0$ sufficiently large, the following estimates hold
for all sufficiently large $k$.
\begin{itemize}
\item[{\rm (i)}] At each center $P$, we have the
\emph{balancing formula}
\begin{equation}\label{eq:4.38}
 F_P=\sum_{Q:\,PQ\text{ edge}}F_{PQ}+E_P,
 \qquad |E_P|\le T^{-20}B_{\min}.
\end{equation}
\item[{\rm (ii)}] For every edge $PQ$, with $T_e$ as in
\eqref{eq:4.11},
\begin{equation}\label{eq:4.39}
 cT^{(N-1)/2}e^{-2T_e}\le B_{PQ}\le CT^{(N-1)/2}e^{-2T_e}.
\end{equation}
\item[{\rm (iii)}] For every inner or radial edge $PQ$,
$$
 F_{PQ}=B_{PQ}e_{PQ}.
$$
\end{itemize}
\end{Lem}

\begin{proof}
The cell $\Omega_P$ contains $\operatorname{supp}\eta_P$ and
meets no other $\operatorname{supp}\eta_Q$. Hence by
\eqref{eq:3.24},
$$
 \operatorname{div}\mathbb T=(-\Delta u-g(u))\nabla u
 =\gamma_P\partial_{e_P}\eta_P\,\nabla u\quad\text{in }\Omega_P.
$$
Since $u\in W^{2,q}_{\rm loc}(\R^N)$ for $q>N$, the divergence
theorem yields the identity in \eqref{eq:4.38} with
$$
 E_P=\int_{\partial\Omega_P\cap\partial B_{s_P}(P)}
         \mathbb T\nu\,dA,
$$
where $\nu$ is the outward unit normal. On this spherical
part, $D_S(x)\ge\Lambda$ for every center $S$, so
$$
 |x-S|\ge s_S\ge R_S^0(T)+cM_0\log T
$$
with $c$ independent of $M_0$. Since $|G(u)|\le Cu^2$ near
zero, \eqref{eq:2.14} and \eqref{eq:4.2} imply
\begin{equation}\label{eq:4.40}
 |E_P|\le CT^{N-1-cM_0}e^{-2T}.
\end{equation}

On $\Sigma_{PQ}$, we have
$$
 |x-S|^2-R_S^0(T_e)^2
 \begin{cases}
 =|\rho|^2 & (S=P,Q),\\
 \ge\Lambda/2 & (S\ne P,Q),
 \end{cases}
$$
since no third ball meets the disk. Since $$|\rho|^2\le2\Lambda,\quad R_S^0(T_e)\le CT,$$ we have
$$
 |x-S|\ge\sqrt{R_S^0(T_e)^2+\tfrac14|\rho|^2}
 \ge R_S^0(T_e)+c\frac{|\rho|^2}{T}
$$
for every center $S$. As
$$
 T_e+c\frac{|\rho|^2}{T}=T+O(\log T),
$$
the term $e^{-3T}$ in \eqref{eq:4.2} is negligible.
Thus \eqref{eq:2.14} and \eqref{eq:4.2} yield
\begin{equation}\label{eq:4.41}
 |u(0,\rho)|+|\nabla u(0,\rho)|
 \le Ce^{-T_e-c|\rho|^2/T}
 \qquad((0,\rho)\in\Sigma_{PQ}).
\end{equation}

Write $e=e_{PQ}$. For each fixed $L\ge1$, we claim that
for all sufficiently large $k$,
$$
 \sigma_P\sigma_Q\,e\cdot\mathbb T(0,\rho)e
 \ge c_L e^{-2T_e}\qquad(|\rho|\le L\sqrt T).
$$
Indeed, take any sequence $|\rho_i|\le L\sqrt T$ as
$k_i\to\infty$. By \eqref{eq:4.13},
$$
 |\tau(\rho_i)|\le CL^2,\qquad
 e^{-CL^2}\le e^{T_e}S(\rho_i)\le1.
$$
Apply Lemma~\ref{lem:4.6} at $(\tau(\rho_i),\rho_i)$ and
pass to a subsequence such that $-\tau(\rho_i)\to s$.
By \eqref{eq:4.24} and the local uniform convergence of $F_i$,
$$
 \frac{e\cdot\mathbb T(0,\rho_i)e}{S(\rho_i)^2}
 \longrightarrow
 \left(\tfrac12|\nabla Y|^2+F(Y)-Y_t^2\right)(s,0).
$$
For peaks of the same sign, this limit is at least
$F(Y(s,0))-\tfrac12|\nabla Y(s,0)|^2>0$ by
Lemma~\ref{lem:4.7}(i). For peaks of opposite signs, it
equals $-E<0$ by Lemma~\ref{lem:4.7}(ii). This proves the
claim by contradiction.

Fix $L>1$. Applying the claim first with $L$ and then with
$L=1$, we obtain
$$
 \begin{aligned}
 \sigma_P\sigma_Q\int_{|\rho|\le L\sqrt T}
       e\cdot\mathbb T(0,\rho)e\,d\rho
 &\ge \sigma_P\sigma_Q\int_{|\rho|\le\sqrt T}
       e\cdot\mathbb T(0,\rho)e\,d\rho\\
 &\ge c_1'T^{(N-1)/2}e^{-2T_e},
 \end{aligned}
$$
where $c_1'>0$ is independent of $L$.
On the other hand, by \eqref{eq:4.41},
$$
 |\mathbb T|\le C\bigl(|\nabla u|^2+u^2\bigr)
 \le Ce^{-2T_e-c|\rho|^2/T}
 \qquad\text{on }\Sigma_{PQ}.
$$
Thus, by \eqref{eq:4.37} and the change of variables
$z=\rho/\sqrt T$,
$$
 \frac{B_{PQ}}{T^{(N-1)/2}e^{-2T_e}}
 \ge c_1'-C\int_{|z|>L}e^{-c|z|^2}\,dz.
$$
Choosing $L$ sufficiently large proves the lower bound
in \eqref{eq:4.39}. The upper bound follows by integrating
the above Gaussian estimate over $\Sigma_{PQ}$.

Finally, by \eqref{eq:4.11},
$$
 |T_e-T|\le C_e\log k,
$$
where $C_e$ is independent of $M_0$.
Combining \eqref{eq:4.39} and \eqref{eq:4.40}, we obtain
$$
 \frac{|E_P|}{B_{\min}}
 \le CT^{(N-1)/2-cM_0}k^{2C_e}
 \le T^{-20}
$$
for sufficiently large $M_0$, since $k\le T$.
This proves (i).

Finally, $F_{PQ}$ lies in the plane of the polygon. This is
automatic for $N=2$ and follows from $O(N-2)$-invariance for
$N\ge3$. For an inner edge, reflection in the perpendicular
bisector sends $F_{PQ}$ to $F_{QP}=-F_{PQ}$. For a radial edge,
reflection in the line through $P$ and $Q$ fixes $F_{PQ}$.
Thus $F_{PQ}$ is parallel to $PQ$ in both cases, proving (iii).
\end{proof}

\subsection{The interaction perpendicular to an outer edge}\label{subsec:4.4}

For an outer edge $PQ$, the component of $\mathbb T e_{PQ}$
perpendicular to $PQ$ is $-u_t\nabla_\rho u$.
To estimate this component, we compare $|\nabla_\rho u|$
with $u_t$.

Motivated by the one-dimensional limit in Lemma~\ref{lem:4.7}(ii),
we introduce the change of variable
$$
 \Phi_a(v):=\int_0^v\frac{d\xi}{\sqrt{a^2-2G(\xi)}}
 \qquad(a>0,\ |v|\le\delta_0).
$$
Indeed, if $u=u(s)$ satisfies
$$
 u'>0,\qquad \tfrac12(u')^2+G(u)=\tfrac12 a^2
$$
on an interval where $|u|\le\delta_0$, then $\Phi_a(u(s))-s$
is constant on that interval.
The following lemma shows how a uniform bound on
$|\Phi_a(u)-s|$ allows us to estimate $|\nabla_y u|/u_s$.

\begin{Lem}\label{lem:4.9}
Let $R\ge1$ and let $u\in W^{2,p}_{\rm loc}(D_R)$, $p>N$, solve
$-\Delta u=g(u)$ in
$$
 D_R:=\left\{(s,y)\in\R\times\R^{N-1}:
          \frac{s^2}{R^4}+\frac{|y|^2}{R^2}<1\right\}.
$$
Suppose $|u|\le\delta_0$ and, for some $a>0$ and $K\ge1$,
\begin{equation}\label{eq:4.42}
 \begin{cases}
 K^{-1}(a+|u|)\le u_s\le K(a+|u|),\\[6pt]
 |\nabla_y u|\le K u_s,\\[6pt]
 |s-\Phi_a(u)|\le K
 \end{cases}
 \qquad\text{in }D_R.
\end{equation}
Then
$$
 |\nabla_y u(s,0)|\le\frac C R u_s(s,0)
 \qquad(|s|\le R^2/2),
$$
where $C$ depends only on $N$, $K$ and the bounds in \eqref{eq:2.3}.
\end{Lem}

\begin{proof}
Set
$$
 \psi=u_s,\qquad q=\frac{\nabla_y u}{\psi},\qquad
 \mathcal L=\psi^{-2}\operatorname{div}(\psi^2\nabla\,\cdot\,)
           =\Delta+2\nabla\log\psi\cdot\nabla.
$$
We use the divergence form after multiplication by $\psi^2$.
For each component $q_i$ we have, in distributions,
$$
 \begin{aligned}
 \operatorname{div}(\psi^2\nabla q_i)
 &=\operatorname{div}(\psi\nabla u_{y_i}-u_{y_i}\nabla\psi)\\
 &=\partial_{y_i}(\psi\Delta u)-\partial_s(u_{y_i}\Delta u)\\
 &=-\partial_{y_i}\partial_s G(u)+\partial_s\partial_{y_i}G(u)=0.
 \end{aligned}
$$
The second equality follows by smooth approximation in
$W^{2,p}_{\rm loc}$. Since $q\in W^{1,p}_{\rm loc}$, it follows that
\begin{equation}\label{eq:4.43}
 \mathcal L |q|^2=2|Dq|^2.
\end{equation}

Write $v=\Phi_a(u)$, $w=s-v$, $\alpha=v_s$ and $h=g(u)\Phi_a'(u)$.
By \eqref{eq:2.3} and \eqref{eq:4.42},
$$
 c\le\alpha\le C,\qquad |h|\le C,\qquad
 \nabla v=\alpha(1,q).
$$
Since $\Phi_a''(\xi)=g(\xi)\Phi_a'(\xi)^3$, we have
$$
 \Delta v=h(|\nabla v|^2-1),\qquad
 \nabla\log\psi=\nabla\log\alpha-h\nabla v.
$$
Substituting into $\mathcal Lw$, we obtain
\begin{equation}\label{eq:4.44}
 \mathcal Lw=h|\nabla w|^2+2\nabla\log\alpha\cdot\nabla w.
\end{equation}
Moreover,
$$
 \nabla_y\alpha=q\alpha_s+\alpha q_s,\qquad
 \Delta v=(1+|q|^2)\alpha_s+\alpha(q\cdot q_s+\operatorname{div}_y q).
$$
As $|\Delta v|\le C|\nabla w|$, these identities imply
$$|\nabla\log\alpha|\le C(|\nabla w|+|Dq|).$$
Thus by \eqref{eq:4.44} and Young's inequality, for a fixed
sufficiently large $\lambda$ the bounded function
$\varphi=e^{\lambda w}$ satisfies
\begin{equation}\label{eq:4.45}
 \mathcal L\varphi
 =\lambda\varphi(\lambda|\nabla w|^2+\mathcal Lw)
 \ge c|\nabla w|^2-C|Dq|^2\ge c'|q|^2-C|Dq|^2.
\end{equation}
Here we used $|w|\le K$ and $\nabla_y w=-\alpha q$.

Set $\eta=1-s^2/R^4-|y|^2/R^2$. Since
$$
 |\partial_s\log\psi|\le C(1+|Dq|),\qquad
 |\nabla_y\log\psi|=|q_s+q\,\partial_s\log\psi|
 \le C(|Dq|+|q|),
$$
we have $$|\mathcal L\eta|\le C(R^{-2}+(|Dq|+|q|)/R).$$
By \eqref{eq:4.43},
$$
 \begin{aligned}
 \mathcal L(\eta^2|q|^2)
 =2\eta^2|Dq|^2+2|q|^2(\eta\mathcal L\eta+|\nabla\eta|^2)+4\eta\nabla\eta\cdot\nabla|q|^2.
 \end{aligned}
$$
Since $|\nabla\eta|\le C/R$ and $|q|\le K$, Young's inequality yields
\begin{equation}\label{eq:4.46}
 \mathcal L(\eta^2|q|^2)\ge
 \eta^2|Dq|^2-C|q|^2\left(R^{-2}+\frac{\eta|q|}{R}\right).
\end{equation}

Choose $\delta>0$ small enough that $\delta\varphi\le1/4$ and set
$$
 \mathcal M=\sup_{D_R}\frac{\eta^2|q|^2}{1-\delta\varphi},\qquad
 V=\eta^2|q|^2+\delta\mathcal M\varphi.
$$
We may assume $\mathcal M>0$. Since $q$ is bounded and $\eta$ vanishes
on $\partial D_R$, the supremum is attained in $D_R$ and
$\max V=\mathcal M$. Since $\delta\varphi\le1/4$, we have
$$
 \frac{\mathcal M}{4}<\eta^2|q|^2\le\mathcal M
 \qquad\text{on }\{V>\mathcal M/2\}.
$$
As $|q|\le K$ and $\eta=0$ on $\partial D_R$, it follows that
$$
 \overline{\{V>\mathcal M/2\}}\subset D_R.
$$
Hence $\mathcal M\le4K^2\eta^2$ there. Taking $\delta$ sufficiently
small in \eqref{eq:4.45}--\eqref{eq:4.46}, we obtain on this set
$$
 \mathcal LV\ge |q|^2\left(c\delta\mathcal M-\frac C{R^2}
                                      -\frac{C\sqrt{\mathcal M}}{R}\right).
$$
If the expression in parentheses were positive, testing
the divergence inequality with $(V-\mathcal M/2)^+$ would yield
$$
 0<-\int_{\{V>\mathcal M/2\}}\psi^2|\nabla V|^2,
$$
a contradiction. This test is admissible by approximation in
$W^{1,p}$ since $V\in W^{1,p}_{\rm loc}$ and the test function
has compact support in $D_R$. Thus $\mathcal M\le C/R^2$, and the
conclusion follows since $\eta(s,0)\ge3/4$ for $|s|\le R^2/2$.
\end{proof}

\begin{Lem}\label{lem:4.10}
For every outer edge $PQ$,
\begin{equation}\label{eq:4.47}
 |F_{PQ}+B_{PQ}e_{PQ}|\le CT^{-1/2}B_{PQ},
\end{equation}
where $C$ is independent of $P$, $Q$ and $k$.
\end{Lem}

\begin{proof}
Orient $PQ$ from the negative center $P$ to the positive center
$Q$ and use the coordinates \eqref{eq:4.12} with $e=e_{PQ}$.
Fix $|\rho_0|\le A\sqrt{T\log T}$, with $A$ as in
Section~\ref{subsec:4.3}. Put
$$
 \tau_0=\tau(\rho_0),\quad U_0=U(\rho_0),\quad a=e^{-U_0},
 \qquad R=\frac{\epsilon T}{\sqrt T+|\rho_0|},
$$
where $\epsilon>0$ is fixed and sufficiently small.
We verify \eqref{eq:4.42} in $D_R$ with
$s=t-\tau_0$ and $y=\rho-\rho_0$.
For $S=P,Q$, set
$$
 r_S=|x-S|,\qquad r_S^0=R_S^0(U_0),\qquad
 d_S=\sqrt{(r_S^0)^2-|\rho_0|^2}.
$$
By \eqref{eq:2.16} and
\eqref{eq:4.11}--\eqref{eq:4.13}, $$cT\le d_S\le CT.$$
Since $r_S^2=(d_S-\sigma_S s)^2+|\rho|^2$, we obtain
$$
 \begin{aligned}
 r_S^2-(r_S^0-\sigma_S s)^2
 &=|\rho|^2-|\rho_0|^2+2\sigma_S s(r_S^0-d_S)\\
 &=O\left(R|\rho_0|+R^2+\frac{R^2|\rho_0|^2}{T}\right)=O(T).
 \end{aligned}
$$
Consequently, uniformly in $D_R$,
\begin{equation}\label{eq:4.48}
 r_S=r_S^0-\sigma_S s+O(1),\qquad cT\le r_S\le CT.
\end{equation}
Since
$$
 U_0=T+O(\log T),\qquad |s|\le R^2\le\epsilon^2T,
$$
\eqref{eq:2.16} and \eqref{eq:4.48} imply
$$
 r_P\le R_P^0(T)+\epsilon^2T+C\log T.
$$
Thus, for every center $P'\notin\{P,Q\}$,
Lemma~\ref{lem:3.2}(i)--(ii) yields
$$
 |x-P'|\ge |P-P'|-r_P
 \ge R_{P'}^0(T)-\epsilon^2T-C\log T\ge cT,
$$
where the last inequality follows from \eqref{eq:2.16}
for sufficiently small $\epsilon$ and large $k$.
It follows from \eqref{eq:3.25} and \eqref{eq:3.24} that
$|u|\le\delta_0$ and $-\Delta u=g(u)$ throughout $D_R$.

Consider any sequence of points $x=(t,\rho)$ in these domains
as $k\to\infty$. Put $z=(\tau(\rho),\rho)$. By \eqref{eq:4.14},
applied with $A+1$,
$$
 |\tau(\rho)-\tau_0|+|U(\rho)-U_0|
 \le C R(|\rho_0|+R)/T\le C.
$$
If $s$ stays bounded, then $t-\tau(\rho)$ stays bounded and
$e^{-U(\rho)}$ is comparable to $a$. Rescaling about
$z$ as in Lemmas~\ref{lem:4.6}
and~\ref{lem:4.7}(ii), we obtain along a subsequence
$$
 u_t\ge ca,\qquad |u|+|\nabla u|\le Ca,
$$
since $Y_t>0$ by Lemma~\ref{lem:4.7}(ii). These bounds and
$|\Phi_a(u)|\le |u|/a$ imply \eqref{eq:4.42} along this sequence.

Otherwise we may pass to a subsequence with $\sigma_S s\to+\infty$
for $S=P$ or $Q$. On the segment from $z$ to $x$,
the radial unit vector about $S$ tends uniformly to $-\sigma_S e$
since $d_S-|s|\ge cT$ and $|\rho|=o(T)$. Thus integrating
\eqref{eq:4.16} from $z$ to $x$ yields
$$
 \mu_{S,z}(x)=o(1)+(\sigma_S+o(1))(t-\tau(\rho))\to\infty.
$$
Write $W=W_S^0$. By Lemma~\ref{lem:4.5}(ii), \eqref{eq:2.10}
and \eqref{eq:4.1},
$$
 cW(r_S)\le\min\{\sigma_S u,u_t\},\qquad
 |u|+|\nabla u|\le CW(r_S).
$$
Since $r_S<r_S^0$ and $W(r_S^0)=a$, only the last bound
in \eqref{eq:4.42} remains to be proved.

For $r_S\le r\le r_S^0$, integration as in \eqref{eq:4.10}
and the bound \eqref{eq:2.10} yield
$$
 W'(r)^2+2G(\sigma_S W(r))
 =2(N-1)\int_r^\infty\frac{W'(\ell)^2}{\ell}\,d\ell
 \le \frac C T W(r)^2.
$$
Thus by \eqref{eq:2.3} and \eqref{eq:2.10},
$$
 \left|\frac{d}{dr}\Phi_a(\sigma_S W(r))+\sigma_S\right|
 \le C\left(\frac1T+\frac{a^2}{W(r)^2}\right)
 \le C\left(\frac1T+e^{-c(r_S^0-r)}\right).
$$
Integrating from $r_S$ to $r_S^0$ and using
$$
 r_S^0-r_S=O(T),\qquad W(r_S^0)=a,
$$
we obtain
$$
 \Phi_a(\sigma_S W(r_S))-\Phi_a(\sigma_S a)
 =\sigma_S(r_S^0-r_S)+O(1).
$$
Since $|\Phi_a(\sigma_S a)|\le1$, it follows from \eqref{eq:4.48} that
$$
 \Phi_a(\sigma_S W(r_S))=\sigma_S(r_S^0-r_S)+O(1)=s+O(1).
$$

To compare $\Phi_a(u)$ with $\Phi_a(\sigma_S W(r_S))$, we use
the bound $-2G(v)\ge lv^2$ from \eqref{eq:2.3}. Thus
$$
 0<\Phi_a'(v)=\frac{1}{\sqrt{a^2-2G(v)}}
 \le\frac{1}{\sqrt l\,|v|}
 \qquad(0<|v|\le\delta_0).
$$
Recall that
$$
 0<c\le\frac{\sigma_S u}{W(r_S)}\le C.
$$
Hence
$$
 \begin{aligned}
 \bigl|\Phi_a(u)-\Phi_a(\sigma_S W(r_S))\bigr|=\left|\int_{W(r_S)}^{\sigma_S u}
             \Phi_a'(\sigma_S v)\,dv\right|\le\frac{1}{\sqrt l}
          \left|\log\frac{\sigma_S u}{W(r_S)}\right|\le C.
 \end{aligned}
$$
Combining the two estimates, we conclude that $$|\Phi_a(u)-s|\le C.$$
Thus \eqref{eq:4.42} holds with a uniform $K$. Otherwise, a
sequence along which the required $K$ tends to infinity would
have a subsequence covered by one of the two cases above.

At $(0,\rho_0)$ we have $y=0$ and
$$|s|=|\tau_0|\le C\log T=o(R^2)$$ by \eqref{eq:4.13}.
Lemma~\ref{lem:4.9} therefore yields
$$
 |\nabla_\rho u(0,\rho_0)|\le
 C\left(\frac1{\sqrt T}+\frac{|\rho_0|}{T}\right)u_t(0,\rho_0).
$$
Since the normal to the interface is $e$, \eqref{eq:4.37}
and \eqref{eq:4.41} now imply
$$
 \begin{aligned}
 |F_{PQ}+B_{PQ}e|
 &\le \int_{\Sigma_{PQ}}
          |u_t\nabla_\rho u|(0,\rho)\,d\rho\\
 &\le Ce^{-2T_e}\int_{\R^{N-1}}
 \left(\frac1{\sqrt T}+\frac{|\rho|}{T}\right)e^{-c|\rho|^2/T}\,d\rho\\
 &\le CT^{(N-2)/2}e^{-2T_e}.
 \end{aligned}
$$
Together with \eqref{eq:4.39}, this proves \eqref{eq:4.47}.
\end{proof}

\section{Proof of Theorem~\ref{thm:1.1}}\label{sec:5}

We first use the interaction estimates of Section~\ref{sec:4}
to determine how to move the centers when the action is
stationary under variations at fixed centers. Combining these
two types of variations, we construct a deformation and use
the Brouwer degree to obtain a solution of \eqref{eq:1.1}.

\subsection{Variation of the centers}\label{subsec:5.1}

Throughout this section, a dot denotes differentiation with
respect to a variation parameter $s$ at $s=0$. For a $C^1$
curve $(u(s),\xi(s))$ in $X\times\R^{m+2}$ with
$(u(0),\xi(0))=(u,\xi)$, we write
$$
 (\dot u,\dot\xi):=\left.\frac{d}{ds}(u(s),\xi(s))\right|_{s=0}.
$$
In particular, for each center $P=P(\xi)$,
$$
 \dot P=\left.\frac{d}{ds}P(\xi(s))\right|_{s=0}
       =D_\xi P(\xi)\dot\xi.
$$

Let $u\in X$ and suppose that $(u,\xi)$ satisfies
\eqref{eq:3.4} and \eqref{eq:3.7}. For any prescribed
$\dot\xi\in\R^{m+2}$, we seek $\dot u\in X$ such that
$(\dot u,\dot\xi)$ is tangent to \eqref{eq:3.7}.
Since each center $P$ moves along a fixed ray, $e_P$ is
constant. Differentiating \eqref{eq:3.7} at $s=0$ and
integrating by parts, we obtain
$$
 \int(\dot u+\dot P\cdot\nabla u)\,\partial_{e_P}\eta_P=0
 \quad\text{for every }P.
$$
Since the supports of $\partial_{e_P}\eta_P$ are pairwise
disjoint, we may take
$$
 \dot u=-\sum_P
 \frac{\int(\dot P\cdot\nabla u)\,\partial_{e_P}\eta_P}
      {\int|\partial_{e_P}\eta_P|^2}\,\partial_{e_P}\eta_P.
$$
By symmetry, $\dot u\in X$.

Suppose now that $(u,\xi)$ satisfies the hypotheses of
Lemma~\ref{lem:3.4} and that $u$ solves the projected
equation \eqref{eq:3.24}. By \eqref{eq:4.37},
$$
 J'(u)\dot u
 =\sum_P\gamma_P\int\dot u\,\partial_{e_P}\eta_P
 =-\sum_P F_P\cdot\dot P.
$$
Using $p=(\ell_0,\ldots,\ell_m,b)$ as coordinates for the
centers, we define the linear form
\begin{equation}\label{eq:5.1}
 \mathcal W(dp):=-\frac1k\sum_P F_P\cdot dP
 =H_0\,d\ell_0+\sum_{i=1}^m H_i\,d\ell_i+H_*\,db.
\end{equation}
By \eqref{eq:3.3},
$$
 dR_i=\frac{d\ell_0}{2\sin(\pi/k)}+\sum_{h=1}^i d\ell_h
 \qquad(0\le i\le m),
$$
$$
 dP_{ij}=e_j\,dR_i,\qquad
 dP_{*j}=v_j\,dR_*,\qquad
 dR_*=\cos\frac{\pi}{k}\,dR_m+db.
$$
Thus $R_0,\ldots,R_m,R_*$ vary independently.
By symmetry, $F_P\in\R e_P$ and $F_P\cdot e_P$ is constant
on each orbit. It follows that
$$
 \mathcal W=0\quad\Longleftrightarrow\quad
 F_P=0\quad\text{for every }P.
$$
Moreover, by \eqref{eq:4.37} and Lemma~\ref{lem:3.3}(ii),
$$
 |F_P\cdot e_P|
 =|\gamma_P|\left|\int\partial_{e_P}u\,\partial_{e_P}\eta_P\right|
 \ge c|\gamma_P|.
$$
Hence if $\mathcal W=0$, all the multipliers $\gamma_P$
are zero and \eqref{eq:3.24} reduces to \eqref{eq:1.1}.

We next express the coefficients of $\mathcal W$ in terms
of the interactions between neighboring peaks. By symmetry,
we may write
$$
 (T_e,B_{PQ})=
 \begin{cases}
 (T_0^e,B_0)&\text{for an inner edge},\\[3pt]
 (T_i^e,B_i)&\text{for a radial edge }P_{i-1,j}P_{ij},\\[3pt]
 (T_*^e,B_*)&\text{for an outer edge}.
 \end{cases}
$$

\begin{Lem}\label{lem:5.1}
Suppose that $(u,\xi)$ satisfies the hypotheses of
Lemma~\ref{lem:3.4} and that $u$ solves \eqref{eq:3.24}.
For all sufficiently large $k$, the coefficients of
$\mathcal W$ in \eqref{eq:5.1} satisfy
\begin{align}
 H_0&=B_0-(1+o(1))B_*,\label{eq:5.2}\\[4pt]
 H_*&=-2B_*\frac{b}{d_*}+O\left(\frac{B_*}{\sqrt T}\right).
 \label{eq:5.3}
\end{align}
Moreover, for $1\le i\le m$,
\begin{equation}\label{eq:5.4}
 H_i-2H_0\sin\frac{\pi}{k}
 =B_i-2B_0\sin\frac{\pi}{k}+O(T^{-10}B_{\min}).
\end{equation}
\end{Lem}

\begin{proof}
Substituting the balancing formula \eqref{eq:4.38} into
\eqref{eq:5.1} and using $F_{QP}=-F_{PQ}$, we obtain
$$
 \mathcal W(dp)=\frac1k\sum_{PQ}F_{PQ}\cdot(dQ-dP)
 +O(k^2T^{-20}B_{\min}|dp|),
$$
where each edge is counted once. Indeed, there are $k(m+2)$
centers and $m\le Ck$. Using $|dP|\le Ck|dp|$ and
\eqref{eq:4.38}, we obtain
$$
 \left|\frac1k\sum_P E_P\cdot dP\right|
 \le\frac1k\sum_P |E_P|\,|dP|
 \le Ck^2T^{-20}B_{\min}|dp|.
$$

For inner and radial edges, Lemma~\ref{lem:4.8}(iii) yields
$$
 F_{PQ}\cdot(dQ-dP)=B_{PQ}\,d|Q-P|.
$$
Their total contribution is therefore
$$
 B_0\,d\ell_0+\sum_{i=1}^m B_i\,d\ell_i.
$$
In planar coordinates with first axis $-v_j$, the two vectors
from $P_{*j}$ to the adjacent vertices are $(b,\pm y)$.
For each outer edge $PQ$, since $d_*=\sqrt{b^2+y^2}$,
we have
$$
 e_{PQ}\cdot(dQ-dP)=\frac{y\,dy+b\,db}{d_*}.
$$
Summing over the $2k$ outer edges and using
Lemma~\ref{lem:4.10}, we obtain
$$
 \begin{aligned}
 \frac1k\sum_{PQ\text{ outer edge}}F_{PQ}\cdot(dQ-dP)
 =-2B_*\frac{y\,dy+b\,db}{d_*}+O\left(\frac{B_*}{\sqrt T}(|dy|+|db|)\right).
 \end{aligned}
$$
Since
$$
 2\,dy=d\ell_0+2\sin\frac{\pi}{k}\sum_{i=1}^m d\ell_i,
 \qquad \frac{y}{d_*}\to1,
$$
comparing the coefficients of $d\ell_0$ and $db$ in
\eqref{eq:5.1} yields \eqref{eq:5.2} and \eqref{eq:5.3},
respectively. Here we have used $B_{\min}\le B_*$ and
$k\le T$ for large $k$.

To prove \eqref{eq:5.4}, we choose a variation that leaves
both $y$ and $b$ fixed. For $1\le i\le m$, take
$$
 d\ell_i=1,\qquad d\ell_0=-2\sin\frac{\pi}{k},\qquad db=0,
$$
and $d\ell_h=0$ for $1\le h\le m$, $h\ne i$. Then $dy=0$,
so the outer edges contribute nothing. By \eqref{eq:5.1},
$$
 H_i-2H_0\sin\frac{\pi}{k}
 =B_i-2B_0\sin\frac{\pi}{k}+O(k^2T^{-20}B_{\min}).
$$
Since $k\le T$, this proves \eqref{eq:5.4}.
\end{proof}

We now use Lemma~\ref{lem:5.1} to choose a variation of the
centers that decreases the action. To this end, we specify
the constants in \eqref{eq:3.4} and Lemma~\ref{lem:3.1}.
By \eqref{eq:2.16}, there exist $c_R,C_R>0$ such that
$$
 c_R\le R_+'(T)\le C_R
$$
for all sufficiently large $T$. Choose
$$
 0<c_1<c_R/2,\qquad C_1>2C_R.
$$
With $c,C$ as in Lemma~\ref{lem:3.1}, choose
$$
 0<c_0<cc_1/4,\qquad C_0>CC_1+1.
$$

\begin{Lem}\label{lem:5.2}
Suppose that $(u,\xi)$ satisfies the hypotheses of
Lemma~\ref{lem:3.4} and that $u$ solves \eqref{eq:3.24}
but does not solve \eqref{eq:1.1}. Then, for all sufficiently
large $k$, there exists a direction
$(\dot u,\dot\xi)\in X\times\R^{m+2}$ tangent to
\eqref{eq:3.7} such that
$$
 J'(u)\dot u<0
$$
and $\dot\xi$ points strictly outwards on every face of
\eqref{eq:3.4} active at $\xi$.
\end{Lem}

\begin{proof}
Since $u$ does not solve \eqref{eq:1.1}, we have
$\mathcal W\ne0$. Choose $\dot\xi$ by setting
\begin{equation}\label{eq:5.5}
 \begin{aligned}
 \dot\ell_0&=-H_0,\qquad
 \dot\beta=-\frac{H_*}{\sqrt{\ell_0}\,(\log k)^{1/4}},\\[4pt]
 \dot t_i&=H_0-\frac{H_i}{2\sin(\pi/k)}\qquad(1\le i\le m).
 \end{aligned}
\end{equation}
Take $\dot u$ as at the beginning of this subsection, so that
$(\dot u,\dot\xi)$ is tangent to \eqref{eq:3.7}.
Differentiating $\ell_i=\ell_0+t_i$ and
$b=\sqrt{\ell_0}\,(\log k)^{1/4}\beta$ and using
\eqref{eq:5.5}, we obtain
$$
 \dot\ell_i=-\frac{H_i}{2\sin(\pi/k)},\qquad
 \dot b=-H_*-\frac{b}{2\ell_0}H_0.
$$
By \eqref{eq:3.24}, \eqref{eq:4.37} and \eqref{eq:5.1},
\begin{equation}\label{eq:5.6}
 \begin{aligned}
 \frac1k J'(u)\dot u
 &=-\frac1k\sum_P F_P\cdot\dot P=\mathcal W(\dot p)\\[3pt]
 &=-H_0^2-\frac{1}{2\sin(\pi/k)}\sum_{i=1}^m H_i^2
   -H_*^2-\frac{b}{2\ell_0}H_0H_*<0.
 \end{aligned}
\end{equation}
The strict inequality in \eqref{eq:5.6} follows from
$\mathcal W\ne0$, $|b|/\ell_0=o(1)$ and
$2|H_0H_*|\le H_0^2+H_*^2$.

It remains to check the direction of $\dot\xi$ on the
active faces of \eqref{eq:3.4}. We begin with $t_i$.
By \eqref{eq:4.11},
$$
 2R_+(T_0^e)=\ell_0=2R_+(T),\qquad
 2R_+(T_i^e)=\ell_0+t_i.
$$
Thus $T_0^e=T$ and, by the mean value theorem,
$$
 \frac{t_i}{C_R}\le 2(T_i^e-T)\le\frac{t_i}{c_R}.
$$
It follows from \eqref{eq:4.39} that
$$
 c e^{-t_i/c_R}\le\frac{B_i}{B_0}\le C e^{-t_i/C_R}.
$$
By the choice of $c_1$ and $C_1$,
$$
 \frac{B_i}{B_0}
 \begin{cases}
 \ge ck^{-1/2}&\text{if }t_i=c_1\log k,\\[3pt]
 \le Ck^{-2}&\text{if }t_i=C_1\log k.
 \end{cases}
$$
Since $2\sin(\pi/k)\sim2\pi/k$ and $B_{\min}\le B_0$,
\eqref{eq:5.4} and \eqref{eq:5.5} imply
$$
 \dot t_i=-\frac{H_i-2H_0\sin(\pi/k)}{2\sin(\pi/k)}
 \begin{cases}
  <0&\text{if }t_i=c_1\log k,\\[3pt]
  >0&\text{if }t_i=C_1\log k.
 \end{cases}
$$

We next consider the two faces corresponding to $\ell_0$.
By Lemma~\ref{lem:3.1} and \eqref{eq:3.4},
$$
 \frac{cc_1}{2}\log k
 \le \sin\frac{\pi}{k}\sum_{i=1}^m t_i
 \le \frac{CC_1}{2}\log k.
$$
By the choice of $c_0,C_0$, it follows from \eqref{eq:3.1}
and \eqref{eq:3.5} that
$$
 d_*-R_+(T)-R_-(T)
 \begin{cases}
 \ge c'\log k&\text{if }\ell_0=2R_+(T_1),\\[3pt]
 \le-c'\log k&\text{if }\ell_0=2R_+(T_2).
 \end{cases}
$$
By \eqref{eq:4.11},
$$
 R_+(T_*^e)+R_-(T_*^e)=d_*.
$$
Since $T_0^e=T$, the mean value theorem and \eqref{eq:2.16}
yield the bounds in the second column below. The last two
columns follow from \eqref{eq:4.39} and \eqref{eq:5.2}, respectively.
$$
 \begin{array}{c|ccc}
 \ell_0 & T_*^e-T_0^e & B_*/B_0 & H_0\\
 \hline
 2R_+(T_1)&\ge c''\log k&\to0&>0\\[3pt]
 2R_+(T_2)&\le-c''\log k&\to\infty&<0
 \end{array}
$$
Thus $\dot\ell_0=-H_0$ is negative on the lower face and
positive on the upper face.

Finally, on the faces $|\beta|=1$, we have
$$
 \frac{|b|}{d_*}=\frac{\sqrt{\ell_0}(\log k)^{1/4}}{d_*}
 \ge c\,\frac{(\log k)^{1/4}}{\sqrt T}.
$$
Hence the first term in \eqref{eq:5.3} determines the sign
of $H_*$. Since $b$ has the sign of $\beta$, \eqref{eq:5.5}
yields
$$
 \beta H_*<0,\qquad \beta\dot\beta>0.
$$
This completes the proof.
\end{proof}

\subsection{Deformation and conclusion of the proof}\label{subsec:5.2}

Fix a sufficiently large $k$ in the sequence of Lemma~\ref{lem:3.1}.
Choose an open box $U$ slightly larger than
the box in \eqref{eq:3.4} so that the balls $B_{2L}(P)$
remain pairwise disjoint for $\xi\in U$.
To vary the centers and the values of $\mathcal H_P$
simultaneously, set
$$
 \Psi:X\times U\to\R^{2(m+2)},\qquad
 \Psi(u,\xi)=\bigl(\xi,(\mathcal H_P(u))_P\bigr),
$$
where $P$ runs over the $m+2$ representatives in \eqref{eq:3.7}.
Let $\mathcal B\subset\R^{2(m+2)}$ be the closed box
defined by \eqref{eq:3.4} and \eqref{eq:3.12}, that is,
$$
 \begin{aligned}
 \mathcal B={}&[2R_+(T_1),2R_+(T_2)]\times[c_1\log k,C_1\log k]^m\\
 &{}\times[-1,1]\times[-\delta_k,\delta_k]^{m+2}.
 \end{aligned}
$$

Set
$$
 \mathcal C:=\bigl\{(u,\xi)\in\Psi^{-1}(\mathcal B):
 \eqref{eq:3.7}\text{ and }\eqref{eq:3.13}\text{ hold},\ \
 J(u)\le\mathcal E+\varepsilon_k\bigr\}.
$$
By Lemma~\ref{lem:3.5}, there is a continuous map
$$
 \Gamma:\mathcal B\to\mathcal C,\qquad
 \Gamma\bigl(\xi,(\alpha_P)_P\bigr)
 =\bigl(u(\xi,(\alpha_P)_P),\xi\bigr).
$$
Since $\mathcal H_P(u)=\alpha_P$ for every $P$, we have
$$
 \Psi\circ\Gamma=\operatorname{id}_{\mathcal B}.
$$
We use this identity to compute the Brouwer degree on
the interior $\mathcal B^\circ$ of $\mathcal B$.

\begin{Prop}\label{prop:5.3}
For every sufficiently large $k$ in the sequence of
Lemma~\ref{lem:3.1}, there exists $(u,\xi)\in\mathcal C$
such that $u$ solves \eqref{eq:1.1}.
\end{Prop}

\begin{proof}
Suppose, to the contrary, that no such pair exists.
Write $z=(u,\xi)$ and let $\mathcal N(b)$ be the set of
outward unit normals to the faces of $\mathcal B$ containing $b$.
At each $z\in\mathcal C$ we seek a direction $V=(v,\zeta)$
tangent to \eqref{eq:3.7} such that
$$
 J'(u)v<0,\qquad
 \nu\cdot D\Psi(z)V>0\quad\bigl(\nu\in\mathcal N(\Psi(z))\bigr).
$$

Suppose first that some $w\in X$ satisfies \eqref{eq:3.19} and
$$
 \begin{cases}
 J'(u)w<0,\\[3pt]
 \mathcal H_P(u)\mathcal H_P'(u)w>0\quad\text{if }|\mathcal H_P(u)|=\delta_k.
 \end{cases}
$$
Choose $\dot\xi$ pointing strictly outwards on every active
face of \eqref{eq:3.4} and take $\dot u$ as in
Section~\ref{subsec:5.1}. By continuity,
$$
 V=(w,0)+s(\dot u,\dot\xi)
$$
has the required properties for all sufficiently small $s>0$.

Otherwise, Lemma~\ref{lem:3.6} implies
$$
 |\mathcal H_P(u)|<\delta_k\qquad\text{for every }P.
$$
Considering $w$ and $-w$ at fixed centers, we obtain
$$
 J'(u)w=0\quad\text{for all }w\in X
 \text{ satisfying }\eqref{eq:3.19}.
$$
Thus $u$ solves \eqref{eq:3.24} but not \eqref{eq:1.1}.
Since only faces of \eqref{eq:3.4} can be active,
Lemma~\ref{lem:5.2} yields the desired direction.

To obtain a uniform decrease of the action, set
$$
 s(z):=\bigl\|J'(u)|_{Y(u,\xi)}\bigr\|,\qquad z\in\mathcal C.
$$
For each orbit, take one pair of the functionals defining
$Y(u,\xi)$. They depend continuously on $z$ and are linearly
independent by \eqref{eq:3.20}, tested on the sums of $\psi_P$
and $h_P$ over each orbit. This estimate holds throughout
$\mathcal C$ by Lemma~\ref{lem:3.4}. Hence the orthogonal
projection onto $Y(u,\xi)$ depends continuously on $z$, and
so does $s$.

After rescaling $V$ so that $\|V\|<1/2$, add $(w,0)$ with
$$
 w\in Y(u,\xi),\qquad \|w\|_X\le\tfrac12,\qquad
 J'(u)w=-\tfrac12s(z).
$$
Since $D\Psi(z)(w,0)=0$, the new direction retains the
strict outward inequalities and satisfies
\begin{equation}\label{eq:5.7}
 \|V\|<1,\qquad J'(u)v<-\tfrac12s(z).
\end{equation}

For $z=(u,\xi)\in X\times U$, we extend tangent directions
as in Section~\ref{subsec:5.1} by setting
$$
 \mathcal T_z(v,\zeta):=
 \left(v-\sum_P
 \frac{\int\bigl(v+(D_\xi P\,\zeta)\cdot\nabla u\bigr)h_P}
      {\int h_P^2}\,h_P,\ \zeta\right).
$$
By symmetry and the disjoint supports of the $h_P$, this is a
projection onto the kernel of the differential of
\eqref{eq:3.7}. It depends smoothly on $z$.

Near each $z\in\mathcal C$, the field $\mathcal T_{z'}V$
still satisfies \eqref{eq:5.7} for $z'\in\mathcal C$.
On a sufficiently small neighborhood, the field has norm
less than one and strictly decreases $J$. The outward
inequalities also persist on the boundary, since no new face
can become active near $\Psi(z)$. We choose these neighborhoods
at a uniformly positive distance from $X\times\partial U$.

A locally Lipschitz partition of unity combines these fields
with the zero field on $(X\times U)\setminus\mathcal C$.
The resulting tangent field $V=(v,\zeta)$ satisfies
\eqref{eq:5.7} on $\mathcal C$ and $J'(u)v\le0$ everywhere.
Whenever $\Psi(z)\in\partial\mathcal B$, either $V(z)=0$ or
$$
 \nu\cdot D\Psi(z)V(z)>0\qquad(\nu\in\mathcal N(\Psi(z))).
$$

We claim that there exists $\tau=\tau(k)>0$ such that
\begin{equation}\label{eq:5.8}
 J'(u)v\le-\tau\qquad\text{on }\mathcal C.
\end{equation}
Otherwise, there exist $z_i=(u_i,\xi_i)\in\mathcal C$ with
$J'(u_i)v(z_i)\to0$. By \eqref{eq:5.7},
$$
 \bigl\|J'(u_i)|_{Y_i}\bigr\|\to0,\qquad Y_i=Y(u_i,\xi_i).
$$
By the definition of $Y_i$ and the Riesz representation
theorem,
$$
 \min_{\lambda_P,\gamma_P\in\R}
 \left\|J'(u_i)-\sum_P\lambda_P\mathcal H_P'(u_i)
                    -\sum_P\gamma_P h_P\right\|_{X^*}
 =\bigl\|J'(u_i)|_{Y_i}\bigr\|=o_i(1).
$$
Averaging over $D_k\times O(N-2)$ as in the proof of
Lemma~\ref{lem:3.6}, we obtain
\begin{equation}\label{eq:5.9}
 J'(u_i)-\sum_P\lambda_{i,P}\mathcal H_P'(u_i)
 -\sum_P\gamma_{i,P}h_P=o_i(1)
 \quad\text{in }H^{-1}(\R^N),
\end{equation}
where the multipliers are constant on each orbit.
Here $P$ ranges over the centers determined by $\xi_i$.
Testing \eqref{eq:5.9} with $\psi_P$ and $h_P$ as in
Lemma~\ref{lem:3.6}, we deduce from \eqref{eq:3.20} that
$$
 \max_P\bigl(|\lambda_{i,P}|+|\gamma_{i,P}|\bigr)
 \le C\max_P\bigl(|J'(u_i)\psi_P|+|J'(u_i)h_P|\bigr)+o_i(1).
$$
With $\mathsf M$ as in the proof of Lemma~\ref{lem:3.6}, set
$$
 \mathsf A_i=I-\sum_P\lambda_{i,P}\mathsf M(\cdot-P).
$$
As in the proof of \eqref{eq:3.22}, Lemma~\ref{lem:3.4} and
the disjointness of the translated supports of $Z$ imply,
for $k$ large and then $i$ large,
$$
 \mathsf A_i\ge\tfrac12 I.
$$

For fixed $k$, \eqref{eq:3.13} and \eqref{eq:3.16} imply
$\sup_i\|u_i\|_{H^1}<\infty$. Passing to a subsequence and
indexing the centers as in \eqref{eq:3.3}, we have
$$
 \xi_i\to\xi,\qquad \lambda_{i,P}\to\lambda_P
 \quad\text{for every }P,
$$
$$
 u_i\rightharpoonup u\quad\text{in }H^1,\qquad
 u_i\to u\quad\text{in }L^2_{\rm loc}\text{ and a.e.}
$$
In particular, $\mathsf A_i$ converges uniformly.

Let $w_i=u_i-u$ and $h(s)=g(s)+ls$. For every fixed $R>0$,
$$
 \int_{B_R}|h(u_i)w_i|\to0.
$$
Indeed, for $N\ge3$, \eqref{eq:2.2} and \eqref{eq:2.3} imply
$$
 |h(s)|\le C_\delta|s|+\delta |s|^{2^*-1}
 \qquad(\delta>0).
$$
The assertion follows by H\"older's inequality and local
$L^2$ convergence, letting $\delta\to0$. For $N=2$,
$\sup_i\|h(u_i)\|_2<\infty$ by the estimate following
\eqref{eq:2.7}, so local $L^2$ convergence suffices.

The supports of $Z(\cdot-P)$ and $h_P$ lie in a fixed ball.
In particular,
$$
 \sum_P\lambda_{i,P}\int
     (\operatorname{div} Z)(x-P)g(u_i)w_i\,dx=o_i(1).
$$
Testing \eqref{eq:5.9} with $w_i$ and using weak convergence,
we obtain
$$
 \begin{aligned}
 \tfrac12\|\nabla w_i\|_2^2+l\|w_i\|_2^2
 &\le\int\mathsf A_i\nabla w_i\cdot\nabla w_i+l\|w_i\|_2^2\\
 &=\int h(u_i)w_i+o_i(1).
 \end{aligned}
$$

For $R$ sufficiently large, $\chi_0=1$ outside $B_R$ for
all $i$. By the bounds on $h$ above and H\"older's inequality,
$$
 \sup_i\int_{|x|>R}|h(u_i)u|=o_R(1).
$$
It remains to estimate $\int_{|x|>R}h(u_i)u_i$.
By \eqref{eq:2.3}, $h(s)s\le0$ for $|s|\le\delta_0$.
For $N\ge3$, \eqref{eq:2.6} therefore implies
$h(s)s\le C|s|^{2^*}$. Using \eqref{eq:3.13} and the
Sobolev inequality, we obtain
$$
 \begin{aligned}
 \int_{|x|>R}h(u_i)u_i
 &\le C\|\chi_0u_i\|_{2^*}^{2^*-2}
          \|u_i\|_{L^{2^*}(\R^N\setminus B_R)}^2\\
 &\le C\epsilon^{2^*-2}\|\nabla w_i\|_2^2+o_R(1).
 \end{aligned}
$$
For $N=2$, \eqref{eq:2.2} yields $h(s)s\le C|s|^4e^{s^2}$.
Since $\|\chi_0u_i\|_{H^1}\le\epsilon<1$, H\"older's inequality
and \eqref{eq:2.7} with $\alpha=2$ and $K=1$ yield
$$
 \begin{aligned}
 \int_{|x|>R}h(u_i)u_i
 &\le C\left(\int_{|x|>R}|u_i|^4\right)^{1/2}
       \left(\int |\chi_0u_i|^4e^{2(\chi_0u_i)^2}\right)^{1/2}\\
 &\le C\epsilon^2\|u_i\|_{L^4(\R^2\setminus B_R)}^2\\
 &\le C\epsilon^2\|w_i\|_{H^1}^2+o_R(1).
 \end{aligned}
$$
The constants multiplying the powers of $\epsilon$ are
independent of $k$. Taking the upper limit as $i\to\infty$
and then letting $R\to\infty$, we conclude that $u_i\to u$
in $H^1$ for $\epsilon$ sufficiently small. Hence
$z_i\to z=(u,\xi)\in\mathcal C$. By continuity,
$J'(u)v(z)=0$, contrary to \eqref{eq:5.7}.
This proves \eqref{eq:5.8}.

Since $V$ is locally Lipschitz, bounded and zero near
$X\times\partial U$, the initial value problem
$$
 \begin{cases}
 \dot u(t)=v(u(t),\xi(t)),\\[3pt]
 \dot\xi(t)=\zeta(u(t),\xi(t)),\\[3pt]
 (u(0),\xi(0))=(u_0,\xi_0)
 \end{cases}
$$
has a unique global solution for each $(u_0,\xi_0)\in X\times U$.
We define the associated flow by
$$
 \Phi_t:X\times U\to X\times U,\qquad
 \Phi_t(u_0,\xi_0):=(u(t),\xi(t))\quad(t\in\R).
$$

Set $P(t)=P(\xi(t))$. Since $e_P$ is fixed, tangency to
\eqref{eq:3.7} yields
$$
 \frac{d}{dt}\int u(t)\,\partial_{e_P}\eta_{P(t)}
 =\int\bigl(\dot u(t)+\dot P(t)\cdot\nabla u(t)\bigr)
       \partial_{e_P}\eta_{P(t)}=0.
$$
Hence, if $(u_0,\xi_0)\in\mathcal C$, then
$$
 \int u(t)\,\partial_{e_P}\eta_{P(t)}=0
 \qquad(t\ge0).
$$
Since $J'(u)v\le0$ everywhere, it follows from \eqref{eq:5.8}
that along every trajectory
\begin{equation}\label{eq:5.10}
 \frac{d}{dt}J(u(t))\le
 \begin{cases}
 -\tau&\text{if }(u(t),\xi(t))\in\mathcal C,\\[3pt]
 0&\text{otherwise}
 \end{cases}
 \qquad(t\ge0).
\end{equation}

Fix $b_*\in\mathcal B^\circ$ and set
$$
 H(t,b):=\Psi\bigl(\Phi_t(\Gamma(b))\bigr)
 \qquad(t\ge0,\ b\in\mathcal B).
$$
Whenever $H(t,b)\in\partial\mathcal B$, either the trajectory
is stationary or
$$
 \nu\cdot\partial_tH(t,b)>0
 \qquad\bigl(\nu\in\mathcal N(H(t,b))\bigr).
$$
Thus $H(\cdot,b)$ cannot enter $\mathcal B^\circ$ from the
boundary. Since $H(0,b)=b$, we have
$$
 b_*\notin H(t,\partial\mathcal B)\qquad(t\ge0).
$$
By homotopy invariance of the Brouwer degree
\cite[Chapter~1]{Deimling},
$$
 \deg(H(t,\cdot),\mathcal B^\circ,b_*)
 =\deg(\operatorname{id},\mathcal B^\circ,b_*)=1.
$$
Hence for every $t>0$ there exists $b_t\in\mathcal B^\circ$
such that
$$
 H(t,b_t)=b_*,\qquad H(s,b_t)\in\mathcal B^\circ
 \quad(0\le s\le t).
$$

Along $(u(s),\xi(s))=\Phi_s(\Gamma(b_t))$, \eqref{eq:3.7}
holds and $J$ is nonincreasing. If equality first held in
\eqref{eq:3.13}, the pair would still belong to $\mathcal C$,
contrary to Lemma~\ref{lem:3.4}. Thus
$$
 (u(s),\xi(s))\in\mathcal C\qquad(0\le s\le t).
$$
Integrating \eqref{eq:5.10} and using Lemma~\ref{lem:3.4}
and \eqref{eq:3.18}, we obtain
$$
 \begin{aligned}
 \mathcal E-C(k^2\delta_k^2+\varepsilon_k)
 &\le J(u(t))\le J(u(0))-\tau t\\
 &\le\mathcal E+\varepsilon_k-\tau t,
 \end{aligned}
$$
a contradiction for large $t$.
\end{proof}

We are now in a position to prove Theorem~\ref{thm:1.1}.

\begin{proof}[Proof of Theorem~\ref{thm:1.1}]
For each sufficiently large $k$ in Lemma~\ref{lem:3.1}, let
$(u_k,\xi_k)$ be a pair as in Proposition~\ref{prop:5.3}.
We retain the choice of signs made after Lemma~\ref{lem:3.1}
until the end of the proof.

By \eqref{eq:2.6}--\eqref{eq:2.7} and $u_k\in H^1(\R^N)$,
$G(u_k)\in L^1(\R^N)$. For fixed $k$, \eqref{eq:3.25} implies
\begin{equation}\label{eq:5.11}
 |u_k(x)|+|\nabla u_k(x)|
 \le C e^{-c\min_P|x-P|}\le C_k e^{-c|x|}.
\end{equation}

By compactness and strict positivity,
$$
 \min_{W\in\mathcal K_+\cup\mathcal K_-}
 \min_{\overline B_R} W>0\qquad(R>0).
$$
Hence \eqref{eq:3.26} implies that for each fixed $R>0$ and
all sufficiently large $k$,
\begin{equation}\label{eq:5.12}
 \inf_P\inf_{B_R(P)}\sigma_Pu_k\ge c_R>0.
\end{equation}
In particular, $u_k$ changes sign.

To determine the symmetry group of $u_k$, choose
$\delta>0$ smaller than the lower bound in
\eqref{eq:5.12} for $R=1$. By \eqref{eq:5.11}, we can fix $R>1$ so large that
$$
 |u_k(x)|\le\delta\qquad\text{if }\min_P|x-P|\ge R.
$$
Applying \eqref{eq:5.12} with this $R$, we obtain, for
all large $k$,
$$
 \bigcup_{j=0}^{k-1}B_1(P_{*j})
 \subset\{u_k<-\delta\}
 \subset\bigcup_{j=0}^{k-1}B_R(P_{*j}).
$$
Set $E_j=\{u_k<-\delta\}\cap B_R(P_{*j})$. By
Lemma~\ref{lem:3.2}, for all large $k$,
$$
 \operatorname{diam}E_j\le2R,\qquad
 \operatorname{dist}(E_j,E_h)>3R\quad(j\ne h).
$$
Let $T\in\operatorname{Isom}(\R^N)$ satisfy $u_k\circ T=u_k$.
Then
$$
 T\left(\bigcup_{j=0}^{k-1}E_j\right)
 =T(\{u_k<-\delta\})=\{u_k<-\delta\}
 =\bigcup_{j=0}^{k-1}E_j.
$$
Fix $j\in\{0,\ldots,k-1\}$. Since
$$
 \operatorname{diam}T(E_j)=\operatorname{diam}E_j\le2R,
$$
$T(E_j)$ cannot meet two distinct sets $E_h$ and $E_i$,
whose distance is greater than $3R$. As $B_1(P_{*j})\subset E_j$,
there is a unique index $h$ such that $T(E_j)\subseteq E_h$.

Since $u_k\circ T^{-1}=u_k$, the same argument applied to
$T^{-1}$ yields $T^{-1}(E_h)\subseteq E_i$ for some $i$.
Thus
$$
 E_j\subseteq T^{-1}(E_h)\subseteq E_i.
$$
The sets $E_0,\ldots,E_{k-1}$ are nonempty and pairwise
disjoint. Hence $i=j$, so $T^{-1}(E_h)=E_j$ and $T(E_j)=E_h$.
Set $\pi(j)=h$. Since $T$ maps disjoint sets to disjoint sets,
$\pi$ is injective and hence a permutation of $\{0,\ldots,k-1\}$.
We have therefore proved that
$$
 T(E_j)=E_{\pi(j)}\qquad(0\le j\le k-1).
$$
Let
$$
 b_j:=\frac{1}{|E_j|}\int_{E_j}x\,dx
 \qquad(0\le j\le k-1)
$$
denote the barycenter of $E_j$. Since $T$ is affine and
preserves Lebesgue measure, a change of variables yields
$$
 T(b_j)=\frac{1}{|E_j|}\int_{E_j}T(x)\,dx
       =\frac{1}{|E_{\pi(j)}|}\int_{E_{\pi(j)}}x\,dx
       =b_{\pi(j)}.
$$
By $D_k\times O(N-2)$-invariance,
$$
 b_j=r_kv_j,\qquad r_k=|P_{*j}|+O(R)>0.
$$
Thus the barycenters are the vertices of a regular $k$-gon
centered at the origin. Since $T$ permutes these vertices,
it fixes their mean, the origin, and preserves the plane
of the polygon.
Its restriction to this plane belongs to $D_k$, since the
directions $v_j$ bisect the angles between $e_j$ and $e_{j+1}$.
Since $u_k\in X$, we conclude that
$$
 \{T\in\operatorname{Isom}(\R^N):u_k\circ T=u_k\}
 =D_k\times O(N-2).
$$
This proves (i) and rules out radial symmetry about any point.

For (ii), Lemma~\ref{lem:3.4} and the definition of
$\mathcal C$ imply
$$
 J(u_k)=\frac{k}{N}\bigl((m+1)a_++a_-\bigr)
       +O(k^2\delta_k^2+\varepsilon_k).
$$
Since $m\ge ck$ and $a_+>0$, it follows that
$J(u_k)\to\infty$. Fix a positive solution $u_*$ of finite
action, for instance $W_+$ from Section~\ref{subsec:2.2}
with the original choice of signs. Take a subsequence such that
$$
 0<J(u_*)<J(u_{k_1})<J(u_{k_2})<\cdots.
$$
Thus the $u_{k_j}$ are bound states. They are geometrically
distinct since $J$ is invariant under Euclidean isometries.
This proves (ii).

For (iii), apply \eqref{eq:3.16} to $u_k^\pm$. Since
$(\chi_Pu_k)^\pm=\chi_Pu_k^\pm$, we obtain, using
\eqref{eq:3.9} as in the proof of Lemma~\ref{lem:3.4},
$$
 \begin{aligned}
 \left|A(u_k^\pm)-\sum_{\sigma_P=\pm1}a_P\right|
 &\le\sum_P\left(\big|A(v_P)-a_P\big|+A((\sigma_Pv_P)^-)\right)\\
 &\quad+C\|\chi_0u_k\|_{H^1}^2+Ck^2L^{-20}.
 \end{aligned}
$$
Thus \eqref{eq:3.14} and \eqref{eq:3.15} yield
$$
 A(u_k^+)=k(m+1)a_++o(1),\qquad A(u_k^-)=ka_-+o(1).
$$
As $m\to\infty$ and $a_\pm>0$, this proves (iii) for the
chosen signs.

If the signs were interchanged in Lemma~\ref{lem:3.1}, we set
$u_j=-u_{k_j}$. Otherwise, we set $u_j=u_{k_j}$. In the former
case the primitive of $-g(-s)$ is $G(-s)$, so the change of
sign preserves the action and the symmetry group and
interchanges $A(u_{k_j}^+)$ and $A(u_{k_j}^-)$. The proof is complete.
\end{proof}

\begingroup
\linespread{1.02}
\endgroup

\small
\begin{thebibliography}{99}
\setlength{\itemsep}{4pt plus 1pt minus 1pt}
\setlength{\parskip}{0pt}

\bibitem{AT}
Adachi, S., Tanaka, K. Trudinger type inequalities in $\R^N$ and their best exponents. Proc. Amer. Math. Soc. \textbf{128}, 2051--2057 (2000)

\bibitem{AMPW}
Ao, W., Musso, M., Pacard, F., Wei, J. Solutions without any symmetry for semilinear elliptic problems. J. Funct. Anal. \textbf{270}, 884--956 (2016)

\bibitem{AMW}
Ao, W., Musso, M., Wei, J. Nondegeneracy of nonradial sign-changing solutions to the nonlinear Schr\"odinger equation. Bull. Soc. Math. France \textbf{147}, 1--48 (2019)

\bibitem{BW2}
Bartsch, T., Willem, M. Infinitely many nonradial solutions of a Euclidean scalar field equation. J. Funct. Anal. \textbf{117}, 447--460 (1993)

\bibitem{BW1}
Bartsch, T., Willem, M. Infinitely many radial solutions of a semilinear elliptic problem on $\mathbb R^N$. Arch. Rational Mech. Anal. \textbf{124}, 261--276 (1993)

\bibitem{BGK}
Berestycki, H., Gallou\"et, T., Kavian, O. \'Equations de champs scalaires euclidiens non lin\'eaires dans le plan. C. R. Acad. Sci. Paris S\'er. I Math. \textbf{297}, 307--310 (1983)

\bibitem{BL1}
Berestycki, H., Lions, P.-L. Nonlinear scalar field equations, I. Existence of a ground state. Arch. Rational Mech. Anal. \textbf{82}, 313--345 (1983)

\bibitem{BL2}
Berestycki, H., Lions, P.-L. Nonlinear scalar field equations, II. Existence of infinitely many solutions. Arch. Rational Mech. Anal. \textbf{82}, 347--375 (1983)

\bibitem{BK}
Brezis, H., Kato, T. Remarks on the Schr\"odinger operator with singular complex potentials. J. Math. Pures Appl. \textbf{58}, 137--151 (1979)

\bibitem{BLieb}
Brezis, H., Lieb, E.H. A relation between pointwise convergence of functions and convergence of functionals. Proc. Amer. Math. Soc. \textbf{88}, 486--490 (1983)

\bibitem{BJM}
Byeon, J., Jeanjean, L., Mari\c{s}, M. Symmetry and monotonicity of least energy solutions. Calc. Var. Partial Differential Equations \textbf{36}, 481--492 (2009)

\bibitem{BT2014}
Byeon, J., Tanaka, K. Semiclassical standing waves with clustering peaks for nonlinear Schr\"odinger equations. Mem. Amer. Math. Soc. \textbf{229}, no.~1076 (2014)

\bibitem{CC2004}
Cabr\'e, X., Capella, A. On the stability of radial solutions of semilinear elliptic equations in all of $\R^n$. C. R. Math. Acad. Sci. Paris \textbf{338}, 769--774 (2004)

\bibitem{CMT}
Conti, M., Merizzi, L., Terracini, S. Radial solutions of superlinear equations on $\R^{N}$, Part I: a global variational approach. Arch. Ration. Mech. Anal. \textbf{153}, 291--316 (2000)

\bibitem{CGY}
Cort\'azar, C., Garc\'ia-Huidobro, M., Yarur, C.S. On the existence of sign changing bound state solutions of a quasilinear equation. J. Differential Equations \textbf{254}, 2603--2625 (2013)

\bibitem{DPG2013}
D\'avila, J., del Pino, M., Guerra, I. Non-uniqueness of positive ground states of non-linear Schr\"odinger equations. Proc. Lond. Math. Soc. (3) \textbf{106}, 318--344 (2013)

\bibitem{Deimling}
Deimling, K. Nonlinear Functional Analysis. Springer-Verlag, Berlin (1985)

\bibitem{EG}
Evans, L.C., Gariepy, R.F. Measure Theory and Fine Properties of Functions. Revised edition, CRC Press, Boca Raton (2015)

\bibitem{GNN}
Gidas, B., Ni, W.M., Nirenberg, L. Symmetry of positive solutions of nonlinear elliptic equations in $\mathbb{R}^n$. Adv. Math. Suppl. Stud. \textbf{7a}, 369--402 (1981)

\bibitem{GT}
Gilbarg, D., Trudinger, N.S. Elliptic Partial Differential Equations of Second Order. Classics in Mathematics, Springer, Berlin (2001)

\bibitem{G}
Grillakis, M. Existence of nodal solutions of semilinear equations in $\mathbb{R}^N$. J. Differential Equations \textbf{85}, 367--400 (1990)

\bibitem{HIT}
Hirata, J., Ikoma, N., Tanaka, K. Nonlinear scalar field equations in $\R^N$: Mountain pass and symmetric mountain pass approaches. Topol. Methods Nonlinear Anal. \textbf{35}, 253--276 (2010)

\bibitem{Ikoma}
Ikoma, N. Multiplicity of radial and nonradial solutions to equations with fractional operators. Commun. Pure Appl. Anal. \textbf{19}, 3501--3530 (2020)

\bibitem{JL}
Jeanjean, L., Lu, S.-S. Nonlinear scalar field equations with general nonlinearity. Nonlinear Anal. \textbf{190}, 111604 (2020)

\bibitem{JT}
Jeanjean, L., Tanaka, K. A remark on least energy solutions in $\R^N$. Proc. Amer. Math. Soc. \textbf{131}, 2399--2408 (2003)

\bibitem{JiLuo}
Ji, W., Luo, Y. Existence of infinitely many nonradial solutions for $-\Delta u=g(u)$ in $\R^5$. {arXiv:2612.03198} (2026)

\bibitem{Zero}
Jing, Y., Liu, Z. Nonlinear scalar field equations without
$\mathbb Z_2$ symmetry. Submitted for publication in August 2026.

\bibitem{JingLiu}
Jing, Y., Liu, Z. The Schr\"{o}dinger-Poisson equations under the effect of a general nonlinearity. J. Funct. Anal. \textbf{290}, 111396 (2026)

\bibitem{JK}
Jones, C., K\"{u}pper, T. On the infinitely many solutions of a semilinear elliptic equation. SIAM J. Math. Anal. \textbf{17}, 803--835 (1986)

\bibitem{Lions}
Lions, P.-L. Sym\'{e}trie et compacit\'{e} dans les espaces de Sobolev. J. Funct. Anal. \textbf{49}, 315--334 (1982)

\bibitem{CC}
Lions, P.-L. The concentration-compactness principle in the calculus of variations. The locally compact case, part 2. Ann. Inst. H. Poincar\'e Anal. Non Lin\'eaire \textbf{1}, 223--283 (1984)

\bibitem{LU}
Lorca, S., Ubilla, P. Symmetric and nonsymmetric solutions for an elliptic equation on $\R^N$. Nonlinear Anal. \textbf{58}, 961--968 (2004)

\bibitem{MTW}
McLeod, K., Troy, W.C., Weissler, F.B. Radial solutions of $\Delta u+f(u)=0$ with prescribed numbers of zeros. J. Differential Equations \textbf{83}, 368--378 (1990)

\bibitem{sharp}
Mederski, J. General class of optimal Sobolev inequalities and nonlinear scalar field equations. J. Differential Equations \textbf{281}, 411--441 (2021)

\bibitem{Med}
Mederski, J. Nonradial solutions of nonlinear scalar field equations. Nonlinearity \textbf{33}, 6349--6380 (2020)

\bibitem{Modica}
Modica, L. A gradient bound and a Liouville theorem for nonlinear Poisson equations. Comm. Pure Appl. Math. \textbf{38}, 679--684 (1985)

\bibitem{MPW}
Musso, M., Pacard, F., Wei, J. Finite-energy sign-changing solutions with dihedral symmetry for the stationary nonlinear Schr\"odinger equation. J. Eur. Math. Soc. \textbf{14}, 1923--1953 (2012)

\bibitem{Palais}
Palais, R.S. The principle of symmetric criticality. Comm. Math. Phys. \textbf{69}, 19--30 (1979)

\bibitem{PS}
Pucci, P., Serrin, J. The Maximum Principle. Birkh\"auser, Basel (2007)

\bibitem{Strauss}
Strauss, W. Existence of solitary waves in higher dimensions. Comm. Math. Phys. \textbf{55}, 149--162 (1977)

\bibitem{Willem}
Willem, M. Minimax Theorems. Progress in Nonlinear Differential Equations and Their Applications \textbf{24}, Birkh\"auser, Boston (1996)

\end{thebibliography}
\end{document}